\documentclass[11pt,a4paper]{article}
\usepackage[margin=1in]{geometry}
\usepackage{setspace}
\usepackage[T1]{fontenc}
\usepackage{lmodern,amsmath,amssymb,amsthm,mathtools,microtype}
\usepackage{mathrsfs,graphicx}
\usepackage{xcolor}
\usepackage{algorithm,algpseudocode}
\algrenewcommand\algorithmicrequire{\textbf{Input:}}
\usepackage[hidelinks,hypertexnames=false]{hyperref}
\newtheorem{theorem}{Theorem}
\newtheorem{corollary}[theorem]{Corollary}
\newtheorem{lemma}[theorem]{Lemma}
\newtheorem{counterexample}[theorem]{Counterexample}
\newtheorem{remark}{Remark}
\newtheorem{assumption}{Assumption}
\newcommand{\E}{\mathbb E}
\newcommand{\R}{\mathbb R}
\newcommand{\tr}{\operatorname{tr}}
\newcommand{\Bures}{\mathsf B}
\newcommand{\Reg}{\mathcal R}

\newcommand{\diag}{\operatorname{diag}}
\newcommand{\normM}[2]{\lVert #1\rVert_{#2}^{2}}
\title{Distributionally Robust Regret in Linear--Quadratic Control}
\author{
Lukas-Benedikt Fiechtner\textsuperscript{1}\qquad Jose Blanchet\textsuperscript{1,2}\\[0.6em]
{\small\textsuperscript{1}Institute for Computational and Mathematical Engineering}\\
{\small\textsuperscript{2}Department of Management Science and Engineering}\\
{\small Stanford University, Stanford, CA 94305, USA}
}
\date{}
\hypersetup{
  pdftitle={Distributionally Robust Regret in Linear-Quadratic Control},
  pdfauthor={Lukas-Benedikt Fiechtner and Jose Blanchet}
}
\begin{document}
\maketitle

\begin{abstract}
We study the finite-horizon linear-quadratic regulator (LQR) problem with known dynamics,
fully observed states, and disturbances drawn independently from one
unknown law shared across stages. Admissible laws have mean and covariance
in a Gelbrich ball around nominal moments.
We evaluate a policy by its worst-case ex-ante regret, defined as
the supremum over admissible laws of the difference between its expected
total cost and that of the optimal causal controller that knows the law.
We seek to minimize this worst-case regret over causal policies, which is known as distributionally robust regret optimization (DRRO).
Using the performance-difference lemma and a policy
reparameterization, we recast DRRO
as a sequential minimax estimation problem
with targets and quadratic loss weights determined by the LQR. To make this estimation
problem tractable, we restrict to affine policies, which allow us to
reformulate it as a concave maximization over moment matrices. The problem can be formulated as a semidefinite program (SDP)
and solved by a more efficient Frank--Wolfe algorithm. The optimal
affine policy has a distinctive structure: it combines the optimal
LQR policy for the nominal law with a linear correction based on the
empirical mean of past disturbances.
While a counterexample shows that affine policies can fail to be regret-optimal among all causal policies,
the optimal regrets over affine and all causal policies share the large-horizon expansion
\(c_\delta(\log T-\log\log T)+\kappa_\delta+o(1)\) and so their absolute difference vanishes. We also show that the optimal affine policy
approaches the law-aware causal oracle as the horizon grows and that this is not true for a policy minimizing worst-case expected cost.
Experiments show that DRRO reduces worst-case regret relative
to distributionally robust optimization (DRO) with a modest increase in worst-case expected cost.
\end{abstract}

\section{Introduction}\label{sec:introduction}

We study the finite-horizon linear-quadratic regulator (LQR) problem with
known system matrices, fully observed states, and disturbances drawn
independently from one unknown law shared across stages.
The admissible laws in the \emph{common stage-law uncertainty set} have
finite second moments, with means and covariances in a Gelbrich ball around
nominal moments.
For each admissible law, the \emph{ex-ante regret} of a policy is its expected
total cost minus the expected total cost of the \emph{oracle policy} that knows the law.
Maximizing regret over the admissible laws defines a policy's worst-case
regret, which we seek to minimize over causal policies, a problem known as
\emph{distributionally robust regret optimization} (DRRO).

The regret criterion aims to reduce the conservatism of distributionally
robust optimization (DRO), which minimizes worst-case expected cost and is
a standard approach to optimization under distributional uncertainty.
DRO may sacrifice substantial upside under favorable laws for only a small
cost reduction under a worst-case law that remains costly under any policy.
Regret instead compares the policy with the optimum
under each law, so missed opportunities under favorable laws also enter
the objective.

The common stage-law uncertainty set we use addresses a separate source of
conservatism that can arise from assumptions commonly imposed in the
literature for computational tractability: In robust Markov decision processes, rectangularity
conditions are often imposed to enable dynamic programming by permitting
independent choices of transition rows across states and, in some
formulations, across actions
\cite{iyengar2005,wiesemann2013,li2025rectangularity}.
For linear-quadratic control, Kim and Yang~\cite{kim2023wasserstein}
allow nature to select a state-dependent disturbance law at each stage
and obtain a Riccati recursion with a soft Wasserstein penalty.
However, when distributional uncertainty reflects estimation error or a persistent distributional
shift, a single unknown disturbance law can be more realistic than one
that adapts adversarially to time, state, or action.
Committing to one law also lets the controller learn about it from past
disturbances because they are sampled from the same unknown but fixed law.
The usual robust Bellman recursion need not apply under this commitment,
as illustrated by Wang et al.~\cite{wang2025foundation}, who also study
learning with a fixed unknown transition kernel.

Other distributionally robust linear-quadratic models already address some
of the conservatism associated with rectangularity by having nature choose
one joint disturbance law for the full horizon in response to the
controller's policy, rather than separate laws for each combination of
time, state, and action.
Ta\c{s}kesen et al.~\cite{taskesen2023} and Sch\"obi et al.~\cite{schoebi2026}
prove optimality of linear policies for partially observed models with independent,
zero-mean noises whose laws lie in separate \(2\)-Wasserstein balls centered
at nominal Gaussian laws, with the latter also imposing stationary noise laws.
Ta\c{s}kesen et al.~\cite{taskesen2025} prove optimality of affine policies while allowing
nonzero means, but require
vanishing cross second moments between distinct noise terms.
Independent draws from a common law with a nonzero mean violate that
restriction. Nyl\"of et al.~\cite{nylof2026} prove optimality of affine policies while
allowing nonzero means and temporal
correlation within a Wasserstein ball around an elliptical law for the
entire disturbance trajectory.
These models minimize worst-case expected cost,
whereas we minimize worst-case regret under a common stage law with an
unknown, potentially nonzero mean.
Kharitenko et al.~\cite{kharitenko2026} also study Wasserstein DRO with
independent draws from one unknown law, developing convex relaxations for
the resulting optimization problem without analyzing causal learning
policies.

Worst-case regret can be difficult to optimize because the adversary's law
determines both the policy cost and the oracle cost being subtracted.
Even evaluating Wasserstein
distributionally robust regret for a fixed decision is NP-hard in general
for losses that are max-affine jointly in the decision and the randomness
\cite{fiechtner2025}. In our LQR setting with the common stage-law uncertainty set,
the performance-difference
lemma~\cite{kakade2002} simplifies the regret of a fixed policy and forms
the basis of our tractable reformulation over affine policies.
Writing a causal policy as the \emph{nominal policy}, which is optimal for
the nominal law and defined later in \eqref{eq:common-nominal}, plus a residual
depending on past disturbances allows us to express regret as a sum of weighted
squared estimation errors, as shown later in \eqref{eq:prediction}.
Additionally, this representation allows us to interpret worst-case regret
minimization as a sequential minimax estimation problem in which the estimation targets are linear functions of the
difference between the unknown and nominal means and the weights
are determined by the LQR problem.

The minimax estimation problem still requires optimization over all
admissible measurable residuals. To obtain a tractable formulation, we
restrict the residual terms in the policy parametrization to linear
functions of past disturbances centered at the nominal mean. The
resulting affine policies have regret that depends
only on the disturbance mean and covariance. Under a common law, equally
weighting past observations cannot increase regret, so the history enters
an optimal affine policy through the empirical disturbance mean.
Exploiting the common stage-law structure, we use an exact lift and
Sion's minimax theorem to eliminate the policy coefficients and obtain an
equivalent concave maximization over a convex set of moment matrices.
An optimal affine policy can be recovered explicitly from the maximizing matrices
(Theorem~\ref{thm:common-drro-reduction}).
This differs from the SDP derived for the same problem
in our earlier paper~\cite[Theorem~1]{fiechtner2026common}, which instead dualizes the inner
worst-case maximization and therefore retains the policy coefficients as
optimization variables.
We also solve the DRO problem within
the affine policy class under the same common stage-law uncertainty set.

\begin{samepage}
The oracle policy and the optimal affine DRRO and DRO policies have the
following forms for \(1\le t<T\), evaluated at the same state \(x\):
\[
\begin{aligned}
 u_t^*(x)&=K_tx+H_t\mu,\\
 u_t^{\mathrm{DRRO}}(x)&=K_tx+H_t\hat\mu
       +\Lambda_t^{\mathrm{DRRO}}(\bar w_{0:t-1}-\hat\mu),\\
 u_t^{\mathrm{DRO}}(x)&=K_tx+H_t\theta
       +\Lambda_t^{\mathrm{DRO}}(\bar w_{0:t-1}-\theta).
\end{aligned}
\]
The gains \(K_t,H_t\) depend only on the known dynamics and cost matrices
and can be precomputed from a Riccati recursion. Here \(\mu\) and \(\hat\mu\) are the true and
nominal means, and \(\bar w_{0:t-1}=\frac{1}{t}\sum_{s<t}w_s\) is the
empirical disturbance mean. DRRO adds an empirical-mean correction to the
nominal policy, whereas DRO corrects the LQR policy computed for an
optimized mean \(\theta\). The correction gains and \(\theta\) are
recovered from the respective convex programs.
\end{samepage}

To compute the DRRO correction gains \(\Lambda_t^{\mathrm{DRRO}}\), we
reformulate the concave moment maximization as an equivalent semidefinite
program (SDP), whose size does not depend on the control dimension once
the Riccati coefficients have been computed
(Theorem~\ref{thm:common-drro-sdp}).
For larger problems, we develop a Frank--Wolfe method whose linearization
oracle extends that of Shafieezadeh-Abadeh et
al.~\cite{shafieezadeh2018kalman} from covariance uncertainty to a coupled
mean and covariance budget.
Each linearization oracle reduces to a scalar convex minimization solved
by certified bisection. We give a
stopping criterion that certifies the recovered policy's worst-case
regret and an explicit bound on the total computational cost
(Theorem~\ref{thm:fw-convergence}).

A natural question is whether the restriction to linear residuals is
without loss of optimality. By symmetry of the uncertainty set, linear
residuals are optimal within the quadratic class
(Corollary~\ref{cor:polynomial-residuals}).
However, policies with linear residuals need not be optimal among all
causal policies.
Indeed, drawing on the connection to statistical decision theory established by
the sequential minimax estimation formulation, we construct a control
problem that mirrors an estimation problem and show that an odd cubic
correction achieves strictly smaller worst-case regret than every affine controller
(Counterexample~\ref{thm:drro-example}). Optimality of affine policies can also fail for DRO under
our common stage-law uncertainty set (Counterexample~\ref{thm:dro-example}).

To determine whether the finite-horizon advantage of nonlinear policies
persists, we compare the optimal worst-case regrets over affine policies
and over all admissible causal policies. Under suitable assumptions, we
derive an upper bound on the optimal worst-case regret over affine
policies and a lower bound on the worst-case regret of every causal
policy. The bounds show that both optimal regrets have the expansion
\(c_\delta(\log T-\log\log T)+\kappa_\delta+o(1)\),
where \(c_\delta\) and \(\kappa_\delta\) are defined in
\eqref{eq:asymptotic-covariance-support}--\eqref{eq:asymptotic-constant}
(Theorems~\ref{thm:asymptotic-affine}--\ref{thm:asymptotic-causal}).
Their absolute difference is therefore \(o(1)\), which is a significantly stronger conclusion than agreement
only in the leading growth rate. The causal lower bound uses a
horizon-dependent prior supported on Gaussian laws whose moment pairs
remain inside the Gelbrich ball. Shrinking the prior on the mean while
adjusting the covariance to respect the shared budget permits a sharp
Bayes risk bound through the multivariate van Trees
inequality~\cite{gassiat2024}.

Under suitable assumptions, the empirical-mean correction allows DRRO to
recover the oracle policy as observations accumulate.
For stage \(t\) and horizon \(T\), the action difference
\(u_{t,T}^{\mathrm{DRRO}}(x)-u_{t,T}^*(x)\) at the same state \(x\) is the sum of the
sampling error \(\Lambda_{t,T}^{\mathrm{DRRO}}(\bar w_{0:t-1}-\mu)\) and
the bias \((\Lambda_{t,T}^{\mathrm{DRRO}}-H_{t,T})(\mu-\hat\mu)\).
Provided that the gains remain bounded, the sampling error
vanishes by the law of large numbers.
Theorem~\ref{thm:coefficient-convergence} establishes uniform boundedness on the gains
and additionally shows that \(\Lambda_{t,T}^{\mathrm{DRRO}}-H_{t,T}\to0\) along
\(t=\lfloor\rho T\rfloor\), for any fixed \(0<\rho<1\), as \(T\to\infty\),
so that the bias vanishes as well. Thus, at the same state, the DRRO policy
converges to the oracle policy almost surely and in mean squared error
under every fixed admissible law.
The empirical-mean controller uses the nominal policy at \(t=0\) and
\(u_{t,T}^{\mathrm{emp}}(x)=K_{t,T}x+H_{t,T}\bar w_{0:t-1}\) for
\(1\le t<T\). It also approaches the oracle as observations accumulate.
Nevertheless, optimizing the correction gains
reduces worst-case regret by \(c_\delta\log\log T+O(1)\) relative to this
controller (Theorem~\ref{thm:asymptotic-empirical}).
For DRO, the analogous bias is
\((\Lambda_{t,T}^{\mathrm{DRO}}-H_{t,T})(\mu-\theta)\), which need not vanish.
Indeed, Counterexample~\ref{thm:dro-coefficient-nonconvergence} gives an example
in which the DRO policy ignores observations, while DRRO learns the oracle
policy. In this example, both policies have linearly growing worst-case
expected cost with the same leading coefficient, but DRO incurs linear
worst-case regret whereas DRRO incurs only logarithmic worst-case regret.

The common stage-law formulation in this paper builds on our earlier
work~\cite{fiechtner2026common}, which provided an affine DRRO SDP,
the empirical-mean correction structure, a DRO counterpart, and
worst-case laws, and which we later extended to drifting stage-law
uncertainty~\cite{fiechtner2026acc}.
In \cite{fiechtner2026common}, we also gave numerical
evidence that the DRRO correction gains converge to their oracle values.
Here, we prove this convergence along with the additional results discussed above.
In summary, our contributions are as follows:
\begin{itemize}
\item We eliminate the policy coefficients to reformulate affine DRRO as a
single concave maximization over lifted moment matrices, with an equivalent
SDP whose size is independent of the control dimension, unlike the earlier
conference formulation~\cite{fiechtner2026common}.
We obtain an analogous moment reduction and SDP for affine DRO.
We further improve computational efficiency for larger problems through a
certified Frank--Wolfe algorithm that computes an approximately optimal
affine DRRO policy with explicit complexity guarantees.
\item We show that linear residuals are optimal within the admissible
quadratic class, but construct explicit cubic policies demonstrating that
optimality of affine policies can fail for both DRRO and DRO at finite horizons.
\item We derive matching affine upper and causal lower bounds that determine
the regret expansion up to an \(o(1)\) remainder and establish a vanishing absolute
gap between affine and unrestricted causal policies. We also show that the
affine DRRO policy improves worst-case regret over the empirical-mean
controller by order \(\log\log T\).
\item We prove that the DRRO policy converges to the oracle policy and
construct a counterexample in which DRO ignores observations. In that
example, DRRO reduces worst-case regret from linear to logarithmic growth
while retaining the same leading worst-case expected cost as DRO.
\item We present portfolio liquidation experiments that, in addition to
revisiting the qualitative policy comparisons of \cite{fiechtner2026common}, compare the runtime scaling of
Frank--Wolfe with our reduced SDP~\eqref{eq:common-drro-sdp} and that from \cite{fiechtner2026common}.
A log-utility investment example
illustrates the regret approach beyond the LQ setting, using a separate
mean--variance uncertainty set.
\end{itemize}

For completeness, we also recall results from Fiechtner and
Blanchet~\cite{fiechtner2026common}, including the characterization of
worst-case moment pairs and laws for affine policies in
Section~\ref{sec:worst-case-moments}.

Finally, we compare our criterion with other regret formulations in the
control literature. A first branch studies regret from not knowing the
realized disturbance or target sequence in advance, rather than from not
knowing its law~\cite{foster2020,abbasi2014,agarwal_online_2019}.
Foster and Simchowitz~\cite{foster2020} study LQR with
known system matrices and bounded disturbances that may be chosen
adversarially. Their comparator is chosen in hindsight to minimize cost
for the full disturbance sequence within a prescribed class of strongly
stable, time-invariant linear state-feedback policies with bounded gains.
Their algorithm Riccatitron achieves \(O((\log T)^3)\) regret using
history-dependent controls that are not restricted to this comparator class.
Agarwal et al.~\cite{agarwal_online_2019} study the same dynamics with
general convex stage costs and the same type of comparator, obtaining
regret of order \(\sqrt T\) up to logarithmic factors.
Abbasi-Yadkori et al.~\cite{abbasi2014} study a tracking problem with known
deterministic linear dynamics and bounded adversarial targets. Their
comparator is chosen in hindsight for the full target sequence from a
prescribed class of time-invariant affine state-feedback policies with
bounded gains and offsets and a stability constraint. Their FTL-MDP
algorithm uses a time-invariant feedback matrix and adapts its offset
using past targets, achieving \(O((\log T)^2)\) regret under their assumptions.
The online controllers can adapt to
observations, but the models do not assume independent samples from one
fixed law. We instead minimize worst-case expected regret over
admissible common stage laws. The oracle knows the true law and minimizes
expected cost over all causal policies, but is not given the realized
disturbance sequence in advance and observes it only causally. Because the disturbances are
independent draws from the same law throughout the horizon, our controller
can also learn about that law from past observations.
A different notion of regret, closer to ours, is ex-post regret, defined as the
difference between the cost incurred under each realization of uncertainty
and the cost of a benchmark that can use future information.
Distributionally robust formulations then minimize the worst-case expected difference over
the admissible laws~\cite{altaha2023,hajar_wasserstein_2023,kargin2024,bitar2024,yan2025,altaha2026}. The closest formulations to ours are
those of Gurevich et al.~\cite{gurevich2022} and Carruth et
al.~\cite{carruth2025}, who study regret under an unknown model parameter.
Gurevich et al. study partially observed continuous-time LQ
control with an unrestricted unknown constant additive drift. For additive regret, their minimax
controller is the limit of Bayesian LQG controllers as the prior
covariance diverges. Finite worst-case additive regret requires an initial
uncontrolled observation period excluded from the cost. Carruth et al.
consider a fully observed scalar system with a bounded unknown coefficient
multiplying the state and known Brownian noise. Conditional on existence
and regularity assumptions for the associated Bellman equation, they
identify a minimax controller as a Bayesian optimal controller for a
finitely supported prior. Both works restrict uncertainty to parameters of
specified stochastic models. Our uncertainty set instead contains all
common disturbance laws satisfying the moment constraints.
Finally, our notion of ex-ante regret has also been studied in static
decision problems~\cite{perakis2008,chen2021,agarwal2022,cho2024}.

The rest of the paper is structured as follows.
Section~\ref{sec:model} defines the model. Section~\ref{sec:regret-minimax}
develops the regret representations and minimax formulations, and
Section~\ref{sec:asymptotic-regret} establishes the asymptotic and learning
results. Section~\ref{sec:frank-wolfe} presents the algorithm and its
guarantees, and Section~\ref{sec:experiments} reports the experiments.
The appendices contain proofs and additional results on DRO and optimal
liquidation.

\section{Model}\label{sec:model}

Consider a finite horizon \(T\), deterministic initial state \(x_0\in\R^n\), controls
\(u_t\in\R^m\), and disturbances \(w_t\in\R^d\).
For state and control trajectories \(\boldsymbol x=(x_0,\ldots,x_T)\)
and \(\boldsymbol u=(u_0,\ldots,u_{T-1})\), the linear dynamics and
quadratic objective are
\begin{equation*}
\begin{aligned}
 x_{t+1}&=A_tx_t+B_tu_t+\Xi_tw_t,\\
 L(\boldsymbol x,\boldsymbol u)&=\sum_{t=0}^{T-1}
 (x_t^\top Q_tx_t+2x_t^\top D_tu_t+u_t^\top R_tu_t)
 +x_T^\top Q_Tx_T
\end{aligned}
\end{equation*}
where \(A_t\in\R^{n\times n}\), \(B_t\in\R^{n\times m}\),
\(\Xi_t\in\R^{n\times d}\), \(Q_t,Q_T\in\mathbb S^n\),
\(D_t\in\R^{n\times m}\), and \(R_t\in\mathbb S^m\).
We assume that the states are observed, and each
\(\Xi_t\) has full column rank, so that past disturbances can be reconstructed.
A fictitious adversary selects one common stage law \(\mathbb P\),
from which the disturbances are drawn independently:
\[
 (w_0,\ldots,w_{T-1})\sim\mathbb P^{\otimes T}.
\]
However, the laws from which nature can choose are restricted to the following uncertainty set: 
Let \(\mathcal P_2(\R^d)\) denote laws with finite second moments, and fix
a \emph{nominal law} \(\hat{\mathbb P}\) with moments \((\hat\mu,\hat\Sigma)\).
For moment pairs \((\mu_1,\Sigma_1),(\mu_2,\Sigma_2)\in\R^d\times\mathbb S_+^d\),
define the \emph{Gelbrich distance} by
\[
 \mathsf G^2\bigl((\mu_1,\Sigma_1),(\mu_2,\Sigma_2)\bigr)
 =\|\mu_1-\mu_2\|^2+\Bures^2(\Sigma_1,\Sigma_2)
\]
where $\Bures^2(\Sigma_1,\Sigma_2)=\tr\bigl(\Sigma_1+\Sigma_2-2(\Sigma_2^{1/2}\Sigma_1\Sigma_2^{1/2})^{1/2}\bigr)$ denotes the squared \emph{Bures distance}. For laws
\(\mathbb P,\mathbb Q\in\mathcal P_2(\R^d)\), write \(\mathsf G(\mathbb P,\mathbb Q)\) for the
Gelbrich distance between their moment pairs. The Gelbrich distance
lower-bounds the \(2\)-Wasserstein distance, with equality for elliptical
laws sharing a common density generator, including Gaussian laws
\cite[Theorem~4]{kuhn2019}.
For \(\delta\ge0\), define the Gelbrich moment set
\begin{equation*}
 \mathcal U_\delta
 :=\left\{(\mu,\Sigma)\in\R^d\times\mathbb S_+^d:
 \mathsf G^2\bigl((\mu,\Sigma),(\hat\mu,\hat\Sigma)\bigr)
 \le\delta^2\right\}.
\end{equation*}
Writing \((\mu_{\mathbb P},\Sigma_{\mathbb P})\) for the mean and covariance
of a law \(\mathbb P\), the common stage-law uncertainty set from which nature can choose is
\begin{equation}\label{eq:ambiguity}
 \mathcal P
 :=\left\{\mathbb P\in\mathcal P_2(\R^d):
       (\mu_{\mathbb P},\Sigma_{\mathbb P})\in\mathcal U_\delta\right\}.
\end{equation}
A causal policy \(\pi\) chooses \(u_t\) measurably from
\((w_0,\ldots,w_{t-1})\). Let \(\Pi_{\mathrm c}\) contain the causal policies
whose controls are square-integrable under every admissible law and define
\begin{equation*}
 J(\pi;\mathbb P)
 :=\E_{\mathbb P^{\otimes T}}^{\pi}L(\boldsymbol x,\boldsymbol u),\qquad
 J^*(\mathbb P)
 :=\inf_{\pi\in\Pi_{\mathrm c}}J(\pi;\mathbb P).
\end{equation*}
The \emph{regret} of \(\pi\) under the stage law \(\mathbb P\) is
\[
 \Reg(\pi;\mathbb P):=J(\pi;\mathbb P)-J^*(\mathbb P).
\]
It measures the excess expected cost relative to an optimal controller
tailored to \(\mathbb P\). The benchmark knows \(\mathbb P\), while both
controllers observe disturbances only causally.
The DRRO problem is
\begin{equation}\tag{DRRO}\label{eq:drro-objective}
 V_T:=\inf_{\pi\in\Pi_{\mathrm c}}
       \sup_{\mathbb P\in\mathcal P}
       \Reg(\pi;\mathbb P).
\end{equation}
We write $ \Reg_{\mathrm{wc}}(\pi;\mathcal P) :=\sup_{\mathbb P\in\mathcal P} \Reg(\pi;\mathbb P)$ for the \emph{worst-case regret} of \(\pi\) over \(\mathcal P\).

\section{Regret Representations and Minimax Analysis}\label{sec:regret-minimax}
In this section we first make use of the performance-difference lemma from reinforcement learning to reformulate the worst-case regret problem
as a sequential minimax estimation problem in subsection \ref{sec:regret_representation}.
In subsection \ref{sec:linear_policies} we then restrict to linear feedback policies and explain how
the problem can be further reformulated into a maximization problem of a concave function and then into an equivalent semidefinite program.
Finally, in subsection \ref{sec:worst-case-moments} we derive representations for the worst-case moment pairs
for affine feedback policies. 

\subsection{Regret Representations}
\label{sec:regret_representation}

We start by computing the comparator \(J^*(\mathbb P)\) in the regret definition for a measure $\mathbb P$
with mean $\mu$ and covariance matrix $\Sigma$.
This amounts to solving a standard linear quadratic control problem with disturbances
of known mean \(\mu\) and covariance matrix \(\Sigma\).
The problem can be solved by dynamic programming using a quadratic value function ansatz.
Usually, the ansatz is written as a quadratic function of only the state.
Here we also make the quadratic dependence on \(\mu\) and the linear dependence
on \(\Sigma\) explicit:

\begin{equation}\label{eq:common-value}
 V_t(x)=x^\top S_tx+2x^\top P_t\mu+\mu^\top N_t\mu
            +\tr(\Gamma_t\Sigma).
\end{equation}

Dynamic programming then shows that \(S_t\in\mathbb S^n\), \(P_t\in\R^{n\times d}\), and
\(N_t,\Gamma_t\in\mathbb S^d\) satisfy the backward recursion
\begin{equation}\label{eq:common-bellman-coefficients}
\begin{aligned}
 S_t&=Q_t+A_t^\top S_{t+1}A_t-C_t^\top M_t^{-1}C_t,\\
 P_t&=(A_t+B_tK_t)^\top(S_{t+1}\Xi_t+P_{t+1}),\\
 N_t&=N_{t+1}+\Xi_t^\top S_{t+1}\Xi_t
       +\Xi_t^\top P_{t+1}+P_{t+1}^\top\Xi_t
       -H_t^\top M_tH_t,\\
 \Gamma_t&=\Gamma_{t+1}+\Xi_t^\top S_{t+1}\Xi_t,
\end{aligned}
\end{equation}
with \(S_T=Q_T\), \(P_T=0\), \(N_T=0\), and \(\Gamma_T=0\), where
\begin{equation}\label{eq:common-lqr-gains}
\begin{aligned}
 M_t&=R_t+B_t^\top S_{t+1}B_t,&
 C_t&=B_t^\top S_{t+1}A_t+D_t^\top,\\
 K_t&=-M_t^{-1}C_t,&
 H_t&=-M_t^{-1}B_t^\top(S_{t+1}\Xi_t+P_{t+1}).
\end{aligned}
\end{equation}
We impose the following assumption to ensure that the backward recursions
are well defined and yield an optimal controller with a unique minimizing
control at every stage.
\begin{assumption}[Positive Definiteness of the Control Weights]\label{ass:positive-control-weights}
For every \(0\le t<T\), \(M_t\succ0\).
\end{assumption}

Assumption~\ref{ass:positive-control-weights} therefore allows indefinite costs and state-control
cross terms as long as $M_t\succ0$.
A sufficient condition is
\(Q_T\succeq0\), together with \(R_t\succ0\) and
\(Q_t-D_tR_t^{-1}D_t^\top\succeq0\) for every \(t<T\).
The optimal policy for the fixed law is the \emph{oracle policy}
\begin{equation}\label{eq:common-optimal-policy}
 u_t^*=K_tx_t+H_t\mu.
\end{equation}
Furthermore, \(J^*(\mathbb P)=V_0(x_0)\), which depends only on the common law's
mean and covariance by \eqref{eq:common-value} and so we write \(J^*(\mu,\Sigma)\).

Applying the finite-horizon, undiscounted analogue of the
\emph{performance-difference lemma} in \cite[Lemma~6.1]{kakade2002}
to our setting and completing the square using the Bellman coefficients
\(K_t\), \(H_t\), and \(M_t\), we obtain, for every
\(\pi\in\Pi_{\mathrm c}\),
\begin{equation*}
 \Reg(\pi;\mathbb P)
 =\E_{\mathbb P^{\otimes T}}^\pi\left[\sum_{t=0}^{T-1}
       \normM{u_t-K_tx_t-H_t\mu}{M_t}\right].
\end{equation*}
This suggests parametrizing policies as
\begin{equation}\label{eq:residual-policy}
 u_t=K_tx_t+H_t\hat\mu+a_t(h_t),\qquad
 h_t=(w_0-\hat\mu,\ldots,w_{t-1}-\hat\mu)
\end{equation}
where each \(a_t\) is measurable and square-integrable under every admissible
law, and \(h_0\) is empty, so \(a_0\) is constant. Setting \(z=\mu-\hat\mu\) then gives
\begin{equation}\label{eq:prediction}
 \Reg(\pi;\mathbb P)
 =\E_{\mathbb P^{\otimes T}}\left[\sum_t
       \normM{a_t(h_t)-H_tz}{M_t}\right].
\end{equation}
With the centered moment set
\(
 \mathcal U_\delta^0
 :=\left\{(z,\Sigma)\in\R^d\times\mathbb S_+^d:
       \|z\|^2+\Bures^2(\Sigma,\hat\Sigma)\le\delta^2\right\}
\),
the DRRO problem \eqref{eq:drro-objective} is therefore equivalent to
\begin{equation*}
 \inf_{a_0,\ldots,a_{T-1}}
   \sup_{(z,\Sigma)\in\mathcal U_\delta^0}
   \sup_{\substack{\mathbb P\in\mathcal P_2(\R^d)\\
          \mu_{\mathbb P}=\hat\mu+z,\;\Sigma_{\mathbb P}=\Sigma}}
   \E_{\mathbb P^{\otimes T}}\left[\sum_{t=0}^{T-1}
          \normM{a_t(h_t)-H_tz}{M_t}\right].
\end{equation*}
The infimum is over the admissible residual
functions in \eqref{eq:residual-policy}.
Thus DRRO is a minimax sequential estimation problem based on the growing
history of centered disturbances. The LQR coefficients determine both the
estimation target \(H_tz\) and the quadratic error geometry \(M_t\).

\begin{remark}[Baseline and Oracle Policies]\label{rem:baseline-policies}
For comparison with DRRO we consider three baseline policies. The \emph{nominal policy} replaces the
unknown mean in the optimal policy
\eqref{eq:common-optimal-policy} by the nominal mean \(\hat\mu\) at
every stage:
\begin{equation}\label{eq:common-nominal}
 u_t^{\mathrm{nom}}=K_tx_t+H_t\hat\mu.
\end{equation}
The \emph{empirical-mean controller} \(\pi^{\mathrm{emp}}\) uses the
nominal mean initially and then estimates the unknown mean from past
observations:
\begin{equation}\label{eq:common-empirical}
 u_0=K_0x_0+H_0\hat\mu,\qquad
 u_t=K_tx_t+\frac{1}{t}H_t\sum_{s<t}w_s,\quad 1\le t<T.
\end{equation}
The \emph{DRO policy} minimizes the worst-case expected cost,
\(\mathcal C_{\mathrm{wc}}(\pi;\mathcal P)
:=\sup_{\mathbb P\in\mathcal P}J(\pi;\mathbb P)\). We solve for the optimal DRO policy over the affine
policy class specified later in Section~\ref{sec:linear_policies}.
\end{remark}

\subsection{Linear Policies}\label{sec:linear_policies}

In our search for a policy minimizing worst-case regret, we can use the symmetry
of the uncertainty set to restrict attention to odd residual functions \(a_t\).

\begin{theorem}\label{thm:odd}
For the uncertainty set \(\mathcal P\) in \eqref{eq:ambiguity},
replacing the residual functions by $a_t^{\mathrm{odd}}(h)=\frac{a_t(h)-a_t(-h)}{2}$
cannot increase worst-case regret.
\end{theorem}

The proof is given in Appendix~\ref{app:proof-odd}. The theorem directly implies the 
following optimality result for linear policies in the quadratic class.

\begin{corollary}[Linear Policies Suffice for Quadratic Residuals]\label{cor:polynomial-residuals}
When optimizing over polynomial residual functions \(a_t\), it suffices to
consider sums of monomials of odd total degree.
In particular, for residuals of total degree at most two, it suffices to
consider policies of the form
\begin{equation*}
 u_t=K_tx_t+H_t\hat\mu+
                  \sum_{s<t}F_{ts}(w_s-\hat\mu).
\end{equation*}
\end{corollary}
Let \(\Pi_{\mathrm{lin}}\) denote this policy class, parameterized by
\(F=(F_{ts})_{0\le s<t<T}\), with \(F_{ts}\in\R^{m\times d}\).
For \(\pi\in\Pi_{\mathrm{lin}}\), regret depends on the disturbance law only
through its mean \(\mu\) and covariance \(\Sigma\) and on the policy only
through \(F\) and so we write \(\Reg(F;\mu,\Sigma)\) for this regret. 
The minimax regret over linear policies can be written as:
\[
 V_T^{\mathrm{lin}}
 :=\inf_F
   \max_{(\mu,\Sigma)\in\mathcal U_\delta}\Reg(F;\mu,\Sigma).
\]

The following theorem shows how to reformulate this problem into a maximization
problem of a concave function. Its proof is given in Appendix~\ref{app:proof-common-drro-reduction}.

\begin{theorem}\label{thm:common-drro-reduction}
Suppose \(\hat\Sigma\succ0\) and \(\delta\ge0\).
Define the lifted version of the centered Gelbrich moment set
\(\mathcal U_\delta^0\) by
\begin{equation}\label{eq:lifted-moment-set}
 \mathcal U_\delta^{\mathrm{lift}}
 :=\left\{(Z,\Sigma)\in\mathbb S_+^d\times\mathbb S_+^d:
       \tr Z+\Bures^2(\Sigma,\hat\Sigma)\le\delta^2\right\}
\end{equation}
For \(\Lambda_t\in\R^{m\times d}\), \(1\le t<T\), define
\[
 \mathcal L_T(\Lambda;Z,\Sigma)
 :=\tr(H_0^\top M_0H_0Z) +\sum_{t=1}^{T-1}\tr\!\left[
 M_t(\Lambda_t-H_t)Z(\Lambda_t-H_t)^\top
 +\frac1t M_t\Lambda_t\Sigma\Lambda_t^\top\right].
\]
The minimax regret over \(\Pi_{\mathrm{lin}}\) satisfies
\begin{equation}\label{eq:common-drro-minimax}
 V_T^{\mathrm{lin}}=\min_\Lambda\max_{(Z,\Sigma)\in\mathcal U_\delta^{\mathrm{lift}}}
       \mathcal L_T(\Lambda;Z,\Sigma) =\max_{(Z,\Sigma)\in\mathcal U_\delta^{\mathrm{lift}}}\min_\Lambda
       \mathcal L_T(\Lambda;Z,\Sigma)
 =\max_{(Z,\Sigma)\in\mathcal U_\delta^{\mathrm{lift}}}\mathcal F_T(Z,\Sigma),
\end{equation}
where
\begin{equation}\label{eq:common-drro-concave-objective}
 \mathcal F_T(Z,\Sigma)
 =\tr(H_0^\top M_0H_0Z)
 +\sum_{t=1}^{T-1}\tr\!\left[
 H_t^\top M_tH_t\bigl(Z-Z(Z+\Sigma/t)^\dagger Z\bigr)\right],
\end{equation}
and \(\dagger\) denotes the Moore--Penrose inverse.
The function \(\mathcal F_T\) is concave and a maximizing pair
\((Z_*,\Sigma_*)\) can be chosen with
\(\Sigma_*\succeq\underline\sigma I_d\), where
\(\underline\sigma:=\lambda_{\min}(\hat\Sigma)>0\).
For any such pair, the optimal $\Lambda_t^\ast$ are
\(\Lambda_t^*=H_tZ_*(Z_*+\Sigma_*/t)^{-1}\),
and an optimal policy is
\begin{equation}\label{eq:common-controller}
\begin{aligned}
 u_0&=K_0x_0+H_0\hat\mu,\\
 u_t&=K_tx_t+H_t\hat\mu+\Lambda_t^*(\bar w_{0:t-1}-\hat\mu),
 \qquad(1\le t<T)
\end{aligned}
\end{equation}
where \(\bar w_{0:t-1}=\frac1t\sum_{s<t}w_s\).
\end{theorem}

The minimax value identities \eqref{eq:common-drro-minimax} and existence of
maximizing moment matrices remain valid for \(\hat\Sigma\succeq0\).
For singular \(\hat\Sigma\), the minimizing gains \(\Lambda\) at an optimal
moment pair need not be unique, and a minimizer need not be minimax optimal.

\begin{remark}[Nominal Policy and Empirical-Mean Correction]\label{rem:nominal-empirical}
Equation~\eqref{eq:common-controller} expresses the DRRO policy as the nominal
policy~\eqref{eq:common-nominal} plus the correction
\(\Lambda_{t,T}^*(\bar w_{0:t-1}-\hat\mu)\), where we index the gains and
actions by both the stage \(t\) and the horizon \(T\).
Subtracting the oracle action~\eqref{eq:common-optimal-policy} at the same
state gives
\[
 u_{t,T}-u_{t,T}^*
 =\underbrace{\Lambda_{t,T}^*(\bar w_{0:t-1}-\mu)}_{\text{sampling error}}
 +\underbrace{(\Lambda_{t,T}^*-H_{t,T})(\mu-\hat\mu)}_{\text{bias}}.
\]
If the gains \(\Lambda_{t,T}^*\) are uniformly bounded, the sampling error
converges to zero almost surely by the law of large numbers as \(t\to\infty\),
under every fixed admissible stage law.
If, in addition, \(\|\Lambda_{t,T}^*-H_{t,T}\|\to0\) along
\(t=\lfloor\rho T\rfloor\), for fixed \(0<\rho<1\), then the DRRO policy
converges to the oracle policy at the same state almost surely and in mean
square as \(T\to\infty\).
Theorem~\ref{thm:coefficient-convergence} in
Section~\ref{sec:asymptotic-regret} proves uniform boundedness and convergence
of the gains under suitable assumptions.
\end{remark}

The following theorem shows how to solve the maximization of $\mathcal F_T$ via a semidefinite program whose
formulation is different from the SDP in \cite{fiechtner2026common}. As in \cite{fiechtner2026common}, though, its coefficients depend on the
matrices \(M_t\) and \(H_t\), which are computed beforehand from the Riccati
recursions \eqref{eq:common-bellman-coefficients}--\eqref{eq:common-lqr-gains}. Section~\ref{sec:frank-wolfe} develops a more efficient Frank--Wolfe method.
The proof is given in Appendix~\ref{app:proof-common-drro-sdp}.

\begin{theorem}[Common Stage-Law DRRO SDP]\label{thm:common-drro-sdp}
Suppose \(\hat\Sigma\succ0\) and \(\delta\ge0\).
The minimax regret \(V_T^{\mathrm{lin}}\) equals the optimal value of
the following SDP over \(Z,\Sigma,X_t\in\mathbb S^d\) and
\(\mathsf C\in\R^{d\times d}\):
\begin{equation}\label{eq:common-drro-sdp}
\begin{aligned}
 \max_{Z,\Sigma,\mathsf C,X_t}\quad&
 \tr(H_0^\top M_0H_0Z)
 +\sum_{t=1}^{T-1}\tr(H_t^\top M_tH_tX_t)\\
 \text{s.t.}\quad&Z\succeq0,\quad
                  \Sigma\succeq\underline\sigma I_d,\quad
                  X_t\succeq0\quad(1\le t<T),\\
 &\tr Z+\tr\Sigma+\tr\hat\Sigma-2\tr\mathsf C\le\delta^2,\\
 &\begin{pmatrix}\Sigma&\mathsf C\\
                  \mathsf C^\top&\hat\Sigma\end{pmatrix}\succeq0,\\
 &\begin{pmatrix}Z-X_t&Z\\Z&Z+\Sigma/t\end{pmatrix}\succeq0,
 \qquad1\le t<T,
\end{aligned}
\end{equation}
For any optimal solution with moment
matrices \((Z_*,\Sigma_*)\), the gains
\[
 \Lambda_t^*=H_tZ_*(Z_*+\Sigma_*/t)^{-1},\qquad1\le t<T,
\]
give an optimal policy in \(\Pi_{\mathrm{lin}}\) via
\eqref{eq:common-controller}.
\end{theorem}

\begin{remark}[SDP Complexity]
The SDP in \cite[Theorem~1]{fiechtner2026common} has
\(1+(T-1)md+(2T-1)\frac{d(d+1)}{2}\) independent scalar variables
and one semidefinite block of size \(d\times d\), one of size
\(2d\times2d\), and \(2(T-1)\) blocks of size \((m+d)\times(m+d)\).
The SDP \eqref{eq:common-drro-sdp} has
\((T+1)\frac{d(d+1)}{2}+d^2\) independent scalar variables,
\(T\) semidefinite blocks of size \(2d\times2d\), \(T+1\) of size \(d\times d\),
and one scalar inequality.
For \(T\ge2\), the same dense interior-point analysis as
\cite[Section~3.4]{fiechtner2026common}, starting from suitably centered,
strictly feasible primal and dual points, gives the arithmetic bounds
\[
\begin{aligned}
 \text{SDP in \cite{fiechtner2026common}:}\quad&
 O\!\left(T^{7/2}d^2(m+d)^{9/2}\log(1/\varepsilon)\right),\\
 \text{SDP in this paper:}\quad&
 O\!\left(T^{7/2}d^{13/2}\log(1/\varepsilon)\right)
\end{aligned}
\]
for reducing the duality gap by a factor \(\varepsilon\in(0,1)\).
The new formulation removes the control dimension \(m\) from the SDP
solve, with the same dependence on \(T\). Both bounds exclude the cost of
solving the Riccati recursion
\eqref{eq:common-bellman-coefficients}--\eqref{eq:common-lqr-gains} to compute
\(M_t\) and \(H_t\), and of constructing the SDP coefficient matrices.
\end{remark}

One might ask whether linear policies are globally optimal. Optimality results
for linear and affine policies in distributionally robust LQG control
\cite{taskesen2023,taskesen2025,nylof2026,schoebi2026} make this plausible.
However, the following counterexample shows that linear policies need not minimize
worst-case regret among all causal policies, even though they are optimal within
the class of quadratic residual functions. The proof is given in Appendix~\ref{app:proof-drro-example}.

\begin{counterexample}[Suboptimality of Linear Policies in DRRO]\label{thm:drro-example}
Consider \(T=4\), scalar dynamics \(x_{t+1}=u_t+w_t\) with \(x_0=0\),
cost \(L=\sum_{t=0}^3u_t^2+x_4^2\), and
\(\hat\mu=0\), \(\hat\Sigma=\hat\sigma^2=1\), and \(\delta=1\) in \eqref{eq:ambiguity}.
The minimax regret over affine disturbance-feedback policies is \(3/16\),
attained by
\[
 u_0=u_1=u_2=0,\qquad u_3=-\frac{w_0+w_1+w_2}{12}.
\]
The admissible nonlinear policy
\begin{equation}\label{eq:drro-cubic-policy}
 u_0=u_1=u_2=0,\qquad
 u_3=-\frac{w_0+w_1+w_2}{12}+\frac{w_0w_1w_2}{96}
\end{equation}
has worst-case regret at most \(35/192<3/16\).
\end{counterexample}

Although Counterexample~\ref{thm:drro-example} shows that linear policies can be
suboptimal, we show later in Theorem~\ref{thm:asymptotic-causal} that,
under its assumptions, the gap between the minimax regret over linear
policies and over all causal policies converges to zero as \(T\to\infty\).

\begin{remark}\label{rem:affine-dro}
Appendix~\ref{app:dro} derives an SDP for computing the DRO policy
defined in Remark~\ref{rem:baseline-policies} over the common stage-law
uncertainty set \(\mathcal P\), restricted to the class
\(\Pi_{\mathrm{aff}}\) of policies
\begin{equation}\label{eq:affine-residual}
 u_t=K_tx_t+H_t\hat\mu+g_t+
                  \sum_{s<t}F_{ts}(w_s-\hat\mu),
\end{equation}
parameterized by \(g=(g_t)_{0\le t<T}\) and \(F\), where
\(g_t\in\R^m\).
If \(\Gamma_0\succeq0\), a DRO policy has the form
\begin{equation}\label{eq:affine-dro-controller}
 u_0=K_0x_0+H_0\theta,\qquad
 u_t=K_tx_t+H_t\theta+\Lambda_t(\bar w_{0:t-1}-\theta),\quad 1\le t<T.
\end{equation}
The center \(\theta=\hat\mu+z_*\) and gains \(\Lambda\) are recovered from
an optimizer of \eqref{eq:common-dro-sdp} as specified in
Theorem~\ref{thm:common-dro-reduction} while the matrices \(K_t,H_t,P_0,N_0\) come from the Bellman recursion
\eqref{eq:common-bellman-coefficients}--\eqref{eq:common-lqr-gains}.
The controller can thus be interpreted as the LQR policy computed
for mean \(\theta\) plus an empirical-mean correction whose matrix $\Lambda^{\mathrm{DRO}}$
is usually different from the one in DRRO.
Counterexample~\ref{thm:dro-example} in Appendix~\ref{app:dro} further shows that affine policies need not
be optimal among all admissible policies. This contrasts with the optimality
results for affine policies in distributionally robust LQG control
\cite{taskesen2023,taskesen2025,nylof2026,schoebi2026}.
This difference arises because the common stage-law uncertainty set allows
an unknown, potentially nonzero mean that is shared across time and can
therefore be learned from past disturbances.
\end{remark}

\subsection{Worst-Case Moments and Laws}\label{sec:worst-case-moments}

We characterize worst-case regret laws for a fixed policy in
\eqref{eq:residual-policy} with affine residuals
\begin{equation}\label{eq:wc-affine-residual}
 a_t(h_t)=g_t+\sum_{s<t}F_{ts}(w_s-\hat\mu),
 \qquad g_t\in\R^m,\quad F_{ts}\in\R^{m\times d}.
\end{equation}
Although \(g_t=0\) suffices for DRRO, we include a constant term here because, for instance,
the DRO policy described in Remark~\ref{rem:affine-dro} and derived in
Appendix~\ref{app:dro} need not have \(g_t=0\).

\begin{theorem}[Worst-Case Regret Laws]\label{thm:wc-regret-laws}
Suppose \(\hat\Sigma\succ0\) and \(\delta>0\), and fix a policy \(\pi\)
with residuals \eqref{eq:wc-affine-residual}.
Set \(\Lambda_0=0\) and \(\Lambda_t=\sum_{s<t}F_{ts}\) for \(t\ge1\), and define
\begin{equation}\label{eq:wc-regret-coefficients}
\begin{aligned}
 \kappa&=\sum_{t=0}^{T-1}g_t^\top M_tg_t,
 &c&=\sum_{t=0}^{T-1}(\Lambda_t-H_t)^\top M_tg_t,\\
 \mathcal A&=\sum_{t=1}^{T-1}\sum_{s<t}F_{ts}^\top M_tF_{ts},
 &\mathcal B&=\sum_{t=0}^{T-1}(\Lambda_t-H_t)^\top M_t(\Lambda_t-H_t).
\end{aligned}
\end{equation}
For any law \(\mathbb P\in\mathcal P\) with mean \(\mu\) and covariance
\(\Sigma\), regret satisfies
\begin{equation}\label{eq:wc-fixed-regret}
 \Reg(g,F;\mu,\Sigma)
 =\kappa+2c^\top z+z^\top\mathcal Bz+\tr(\mathcal A\Sigma).
\end{equation}
If \(\mathcal A=\mathcal B=0\), then
\(\Reg_{\mathrm{wc}}(\pi;\mathcal P)=\kappa\) and every law in
\(\mathcal P\) is worst-case. Otherwise,
\begin{equation}\label{eq:wc-scalar-dual}
 \Reg_{\mathrm{wc}}(\pi;\mathcal P)=\min_{\gamma\in\mathcal D}\psi(\gamma),
\end{equation}
where
\begin{equation}\label{eq:wc-dual-domain}
 \mathcal D=\left\{\gamma\in\R:
 \gamma I_d\succ\mathcal A,\quad\gamma I_d\succeq\mathcal B,\quad
 c\in\operatorname{range}(\gamma I_d-\mathcal B)\right\},
\end{equation}
\begin{equation}\label{eq:wc-dual-objective}
 \psi(\gamma)=\kappa+\gamma(\delta^2-\tr\hat\Sigma)
 +c^\top(\gamma I_d-\mathcal B)^\dagger c
 +\gamma^2\tr\!\bigl((\gamma I_d-\mathcal A)^{-1}\hat\Sigma\bigr).
\end{equation}
For \(\gamma\in\mathcal D\), define
\begin{equation}\label{eq:wc-moment-maps}
 z_\gamma=(\gamma I_d-\mathcal B)^\dagger c,\qquad
 \Sigma_\gamma=\gamma^2(\gamma I_d-\mathcal A)^{-1}\hat\Sigma
                         (\gamma I_d-\mathcal A)^{-1}.
\end{equation}
For any minimizer \(\gamma_*\) in \eqref{eq:wc-scalar-dual}, a law in \(\mathcal P\) is worst-case
if and only if its covariance is \(\Sigma_{\gamma_*}\) and its mean is
\(\hat\mu+z_{\gamma_*}+v\) for a vector \(v\) satisfying
\begin{equation}\label{eq:wc-mean-recovery}
 v\in\ker(\gamma_*I_d-\mathcal B),\qquad
 \|v\|^2=\delta^2-\|z_{\gamma_*}\|^2
                  -\Bures^2(\Sigma_{\gamma_*},\hat\Sigma).
\end{equation}
\end{theorem}

The proof is given in Appendix~\ref{app:proof-wc-regret-laws}.

\begin{remark}
For \(\hat\Sigma\succ0\) and \(\delta>0\),
\cite[Theorem~3]{fiechtner2026common} shows that every policy minimizing
worst-case regret over \(\Pi_{\mathrm{lin}}\) admits at least two distinct
worst-case moment pairs. For any such policy with \(\mathcal A\ne0\) or
\(\mathcal B\ne0\), the dual minimizer satisfies
\(\gamma_*=\lambda_{\max}(\mathcal B)>\lambda_{\max}(\mathcal A)\),
so it lies at the left endpoint of \(\mathcal D\).
\end{remark}

\section{Asymptotic Regret}\label{sec:asymptotic-regret}

Having characterized the policy that minimizes worst-case regret within the
linear class for each finite horizon, we now examine its behavior as the
horizon grows. The sampling-error and bias
decomposition in Remark~\ref{rem:nominal-empirical} suggests that the DRRO
controller may approach the oracle policy as observations accumulate, provided
its correction gains remain bounded and the bias term vanishes. However,
the empirical-mean controller \eqref{eq:common-empirical} also provides a
natural way to approach the oracle policy, raising the question of how the optimized
correction improves cumulative regret when both controllers have the same
limiting behavior.
Because the empirical-mean controller belongs to the linear class, the DRRO
controller has no larger worst-case regret at any finite horizon. By restricting
the possible disturbance laws to a ball around the nominal law, the DRRO
controller can shrink the empirical mean toward the nominal mean, with the
amount of shrinkage adapted to the uncertainty radius and the available
observations. Such regularization can yield substantial gains over the naive empirical-mean controller
when few observations are available and the empirical mean is still noisy.
To quantify this advantage for large horizons, we first show in
Theorem~\ref{thm:asymptotic-empirical} that the empirical-mean controller has
worst-case regret \(c_\delta(\log T+\gamma_{\mathrm E})+o(1)\),
where \(\gamma_{\mathrm E}\approx0.577216\) is the Euler--Mascheroni constant
and \(c_\delta\) is defined in \eqref{eq:asymptotic-covariance-support}.
We then show in Theorem~\ref{thm:asymptotic-affine} an upper bound on
\(V_T^{\mathrm{lin}}\) and in Theorem~\ref{thm:asymptotic-causal} a matching
lower bound on \(V_T\). Both bounds have the expansion
\(c_\delta(\log T-\log\log T)+\kappa_\delta+o(1)\)
and therefore establish this expansion for both \(V_T\) and
\(V_T^{\mathrm{lin}}\), with an \(o(1)\) difference between the two values.
The constant \(\kappa_\delta\) is defined in \eqref{eq:asymptotic-constant}.
The comparison with the empirical-mean controller therefore reveals a regret
gap of \(c_\delta\log\log T+c_\delta\gamma_{\mathrm E}
-\kappa_\delta+o(1)\) that grows when \(c_\delta>0\), even as both
controllers approach the oracle policy.
Theorem~\ref{thm:coefficient-convergence} then shows that the DRRO policy
converges to the oracle policy at the same state and Counterexample~\ref{thm:dro-coefficient-nonconvergence} shows
that this is not the case for DRO.

We make the horizon dependence explicit by writing
\(K_{t,T},H_{t,T},M_{t,T}\) for the Riccati coefficients and setting
\(W_{t,T}:=H_{t,T}^\top M_{t,T}H_{t,T}\).
We also impose the following assumption.

\begin{assumption}[Geometric Convergence of the Control Weights]\label{ass:asymptotic-weight-convergence}
There exist a matrix \(W_\infty\succeq0\) and constants \(C_W<\infty\),
\(q\in(0,1)\), independent of \(T\), such that
\begin{equation}\label{eq:asymptotic-weight-convergence}
 \|W_{t,T}-W_\infty\|_{\mathrm{op}}
 \le C_W q^{T-1-t},\qquad 0\le t<T.
\end{equation}
\end{assumption}

For time-invariant data \(A_t=A\), \(B_t=B\), \(\Xi_t=\Xi\),
\(Q_t=Q\), \(D_t=D\), and \(R_t=R\succ0\), with a fixed
\(Q_T\succeq0\), set \(\widetilde A:=A-BR^{-1}D^\top\) and
\(\widetilde Q:=Q-DR^{-1}D^\top\).
Assumption~\ref{ass:asymptotic-weight-convergence} holds if
\(\widetilde Q\succeq0\), \((\widetilde A,B)\) is controllable, and
\((\widetilde Q^{1/2},\widetilde A)\) is observable.
Appendix~\ref{app:proof-asymptotic-weight-convergence} recalls the definitions
of controllability and observability and proves the sufficient condition.

The expansions below use the following quantities. For
\(\hat\Sigma\succ0\) and \(\delta>0\), define
\begin{equation}\label{eq:asymptotic-covariance-support}
 c_\delta:=\sup_{\Sigma\succeq0,\ \Bures^2(\Sigma,\hat\Sigma)\le\delta^2}
                         \tr(W_\infty\Sigma).
\end{equation}
When \(W_\infty\ne0\), Theorem~\ref{thm:bures-linear-max} in
Appendix~\ref{app:bures} shows that the supremum is attained uniquely at
\[
 \Sigma_\delta:=\gamma_\delta^2
 (\gamma_\delta I_d-W_\infty)^{-1}\hat\Sigma
 (\gamma_\delta I_d-W_\infty)^{-1},
\]
where
\(\gamma_\delta>\lambda_{\max}(W_\infty)\) is the unique solution of
\(\tr\!\left[\hat\Sigma W_\infty^2
(\gamma_\delta I_d-W_\infty)^{-2}\right]=\delta^2\).
Set
\begin{equation}\label{eq:asymptotic-constant}
 \mathsf W_\delta:=\Sigma_\delta^{1/2}W_\infty\Sigma_\delta^{1/2},\qquad
 \kappa_\delta:=\sup_{\Omega\succ0}
 \left\{\tr(\mathsf W_\delta\log\Omega)
                  -\gamma_\delta\tr(\Sigma_\delta\Omega)\right\},
\end{equation}
where \(\log\Omega\) is the matrix logarithm. Equivalently,
\[
 \kappa_\delta
 =\max_{\substack{v_1,\ldots,v_d\in\R^d\\v_i^\top v_j=\mathbf1_{\{i=j\}}}}
 \sum_{i=1}^d(v_i^\top\mathsf W_\delta v_i)
 \log\frac{v_i^\top\mathsf W_\delta v_i}
               {\gamma_\delta v_i^\top\Sigma_\delta v_i}-c_\delta,
\]
with \(0\log0=0\).
If \(W_\infty\ne0\) and \(W_\infty\hat\Sigma=\hat\Sigma W_\infty\), then
\(\kappa_\delta=\tr\!\left[\Sigma_\delta W_\infty
\log(W_\infty/\gamma_\delta)\right]-c_\delta\), where
\(W_\infty\log(W_\infty/\gamma_\delta)\) is defined by continuity at zero
eigenvalues.
For \(W_\infty=0\), set \(\kappa_\delta:=0\).

\begin{theorem}[Empirical-Mean Regret Expansion]\label{thm:asymptotic-empirical}
Suppose \(\hat\Sigma\succ0\), \(\delta>0\), and
Assumption~\ref{ass:asymptotic-weight-convergence} holds. Then
\(\Reg_{\mathrm{wc}}(\pi^{\mathrm{emp}};\mathcal P)
=c_\delta(\log T+\gamma_{\mathrm E})+o(1)\).
\end{theorem}

The proof is given in Appendix~\ref{app:proof-asymptotic-empirical}.
Optimizing the learning correction $\Lambda_t$ in the DRRO controller 
improves this expansion by a second-order term, as the following upper bound shows.

\begin{theorem}[Affine Regret Expansion]\label{thm:asymptotic-affine}
Suppose \(\hat\Sigma\succ0\), \(\delta>0\), and
Assumption~\ref{ass:asymptotic-weight-convergence} holds. Then
\begin{equation}\label{eq:asymptotic-affine-expansion}
 V_T^{\mathrm{lin}}
 \le c_\delta(\log T-\log\log T)+\kappa_\delta+o(1).
\end{equation}
\end{theorem}

The proof is given in Appendix~\ref{app:proof-asymptotic-affine}.

\begin{remark}[Asymptotic Worst-Case Moments]\label{rem:asymptotic-worst-case-moments}
Under the assumptions of Theorem~\ref{thm:asymptotic-affine} with
\mbox{\(W_\infty\ne0\)}, let \((\mu_T^{\mathrm{wc}},\Sigma_T^{\mathrm{wc}})\)
be a worst-case moment pair for the optimal linear DRRO policy.
The proof in Appendix~\ref{app:proof-asymptotic-affine} also implies
\(\mu_T^{\mathrm{wc}}\to\hat\mu\) and
\(\Sigma_T^{\mathrm{wc}}\to\Sigma_\delta\).
With further arguments, which we omit, the convergence can be strengthened to
\(\|\mu_T^{\mathrm{wc}}-\hat\mu\|=O((\log T)^{-1/2})\) and
\(\Bures(\Sigma_T^{\mathrm{wc}},\Sigma_\delta)=O((\log T)^{-1})\).
Thus the adversary allocates asymptotically all of its ambiguity budget
to covariance perturbations.
\end{remark}

To determine whether the linear restriction incurs an asymptotic loss, we
compare the upper bound with a lower bound that holds over all causal
policies.

\begin{theorem}[Matching Causal Lower Bound]\label{thm:asymptotic-causal}
Suppose \(\hat\Sigma\succ0\), \(\delta>0\), and
Assumption~\ref{ass:asymptotic-weight-convergence} holds. Then
\(V_T\ge c_\delta(\log T-\log\log T)+\kappa_\delta+o(1)\).
Consequently,
\(V_T=c_\delta(\log T-\log\log T)+\kappa_\delta+o(1)\)
and \(V_T^{\mathrm{lin}}-V_T=o(1)\).
\end{theorem}

The proof is given in Appendix~\ref{app:proof-asymptotic-causal}.
It relies on a Bayes risk lower bound under a specially constructed prior
over admissible Gaussian laws and the multivariate van Trees inequality.
Together with Theorem~\ref{thm:asymptotic-empirical}, the matching expansion
shows that the empirical-mean controller incurs excess worst-case regret
\(\Reg_{\mathrm{wc}}(\pi^{\mathrm{emp}};\mathcal P)-V_T^{\mathrm{lin}}
=c_\delta\log\log T+c_\delta\gamma_{\mathrm E}
-\kappa_\delta+o(1)\).
To complement the cumulative regret comparison, recall from
Remark~\ref{rem:nominal-empirical} that bounded gains make the sampling
error vanish, while \(\Lambda_{t,T}^*-H_{t,T}\to0\) removes the bias in
the action difference. We now establish this coefficient convergence,
together with boundedness of the gains under the following assumption.

\begin{assumption}[Uniform Positive Definiteness of the Control Weights]\label{ass:uniform-control-weight-lower-bound}
There exists a constant \(\underline m>0\), independent of \(t,T\), such
that \(M_{t,T}\succeq\underline m I_m\) for all \(0\le t<T\).
\end{assumption}

The sufficient conditions for time-invariant data stated after
Assumption~\ref{ass:asymptotic-weight-convergence} also imply
Assumption~\ref{ass:uniform-control-weight-lower-bound}; see
Appendix~\ref{app:proof-asymptotic-weight-convergence}.

\begin{theorem}[Coefficient Convergence]\label{thm:coefficient-convergence}
Suppose \(\hat\Sigma\succ0\), \(\delta>0\), and
Assumptions~\ref{ass:asymptotic-weight-convergence}
and~\ref{ass:uniform-control-weight-lower-bound} hold.
Let \(\Lambda_{t,T}^*\) be the optimal gains recovered by
Theorem~\ref{thm:common-drro-reduction}.
The gains \(\Lambda_{t,T}^*\) are uniformly bounded, and for every fixed
\(\rho\in(0,1)\), with \(t_T=\lfloor\rho T\rfloor\),
\(\|\Lambda_{t_T,T}^*-H_{t_T,T}\|_{\mathrm{op}}\to0\).
Under every fixed admissible stage law, the corresponding DRRO and oracle
actions evaluated at the same state satisfy
\(u_{t_T,T}^{\mathrm{DRRO}}(x)-u_{t_T,T}^*(x)\to0\)
almost surely and in mean square.
\end{theorem}

The proof is given in Appendix~\ref{app:proof-coefficient-convergence}.
For comparison, minimizing worst-case expected cost as in DRO can produce a controller
that never learns as the following counterexample shows.

\begin{counterexample}[Learning under DRRO and DRO]\label{thm:dro-coefficient-nonconvergence}
Consider the scalar model with \(x_0=0\), \(A_t=D_t=0\),
\(B_t=\Xi_t=1\), \(Q_t=Q_T=R_t=1\), nominal moments
\((\hat\mu,\hat\Sigma)=(0,1)\), and radius \(\delta=1\).
For every horizon \(T\), the policy \(\pi^{\mathrm{DRO}}\) with
\(u_{t,T}^{\mathrm{DRO}}=0\) minimizes
\(\sup_{\mathbb P\in\mathcal P}J(\pi;\mathbb P)\) over
\(\Pi_{\mathrm c}\).
The oracle policy is \(u_{t,T}^*=-\frac{\mu}{2}\) and so
\(\lvert u_{t,T}^{\mathrm{DRO}}-u_{t,T}^*\rvert=\frac{|\mu|}{2}\)
at every stage.

By contrast, let \((Z_{*,T},\Sigma_{*,T})\) solve the moment maximization in
\eqref{eq:common-drro-minimax}, chosen with \(\Sigma_{*,T}\ge1\).
The DRRO policy is \(\pi^{\mathrm{DRRO}}\) with
\(u_{0,T}^{\mathrm{DRRO}}=0\) and
\(u_{t,T}^{\mathrm{DRRO}}=-\frac{tZ_{*,T}}
{2(tZ_{*,T}+\Sigma_{*,T})}\bar w_{0:t-1}\) for \(1\le t<T\).
For every fixed \(\rho\in(0,1)\) and every fixed admissible law,
\(u_{\lfloor\rho T\rfloor,T}^{\mathrm{DRRO}}\to-\frac{\mu}{2}\)
almost surely as \(T\to\infty\).
The worst-case regrets and expected costs satisfy
\[
\begin{array}{lcc}
 &\pi^{\mathrm{DRO}}&\pi^{\mathrm{DRRO}}\\
\hline
 \Reg_{\mathrm{wc}}(\pi;\mathcal P)
 &\frac{T}{2}
 &2(\log T-\log\log T)-2\log2-2+o(1)\\[4pt]
 \mathcal C_{\mathrm{wc}}(\pi;\mathcal P)
 &4T
 &4T+2(\log T-\log\log T)-2\log2-2+o(1).
\end{array}
\]
\end{counterexample}

DRO and DRRO have the same leading worst-case expected cost \(4T\), but
DRRO reduces worst-case regret from linear to logarithmic growth as DRO
does not asymptotically recover the oracle policy. 
The proof is given in Appendix~\ref{app:proof-dro-coefficient-nonconvergence}.

\section{Frank--Wolfe Algorithm}\label{sec:frank-wolfe}

The SDP \eqref{eq:common-drro-sdp} already allows us to compute an optimal affine policy.
In this section, we develop a cheaper Frank--Wolfe algorithm for solving
\(\max_{(Z,\Sigma)\in\mathcal U_\delta^{\mathrm{lift}}}\mathcal F_T(Z,\Sigma)\)
from \eqref{eq:common-drro-minimax} and constructing an optimal affine policy
from a maximizing pair.
Throughout this section, suppose \(\hat\Sigma\succ0\) and \(\delta>0\).

The Frank--Wolfe algorithm works by iteratively linearizing the objective,
maximizing the linearization over the uncertainty set, and taking a step
towards a maximizer. We start from \((Z_0,\Sigma_0)=(0,\hat\Sigma)\) and
at iteration \(k\) use the linearization
\begin{equation}\label{eq:fw-linearization}
\begin{aligned}
 \ell_k(Z,\Sigma)
 &:=\mathcal F_T(Z_k,\Sigma_k)
 +\tr\!\left(\nabla_Z\mathcal F_T(Z_k,\Sigma_k)(Z-Z_k)\right) +\tr\!\left(\nabla_\Sigma\mathcal F_T(Z_k,\Sigma_k)(\Sigma-\Sigma_k)\right)
\end{aligned}
\end{equation}
Approximately maximizing \(\ell_k\) over \(\mathcal U_\delta^{\mathrm{lift}}\), as
described later in Subsection~\ref{sec:fw-oracle}, gives a feasible pair
\((Z_{\bar\nu},\Sigma_{\bar\nu})\) for an approximate dual multiplier
\(\bar\nu\). The next iterate is
\begin{equation*}
 Z_{k+1}=(1-\eta_k)Z_k+\eta_kZ_{\bar\nu},\qquad
 \Sigma_{k+1}=(1-\eta_k)\Sigma_k+\eta_k\Sigma_{\bar\nu},
\end{equation*}
with step size \(\eta_k=\frac{2}{k+2}\) \cite[Algorithm~1]{jaggi2013}.
We describe the steps in detail in the following subsections.
In Subsection~\ref{sec:fw-linearization}, we derive the gradients and show
how to compute them efficiently. We then solve the linearized problem
in Subsection~\ref{sec:fw-oracle} and analyze
convergence in Subsection~\ref{sec:fw-iterations}.

\subsection{Linearization of the Objective}\label{sec:fw-linearization}

For \(\Sigma\succ0\), the gradients of \(\mathcal F_T\) are
\begin{align}
 \nabla_Z\mathcal F_T(Z,\Sigma)
 &=H_0^\top M_0H_0+\sum_{t=1}^{T-1}\bigl(I_d-(Z+\Sigma/t)^{-1}Z\bigr)H_t^\top M_tH_t\bigl(I_d-Z(Z+\Sigma/t)^{-1}\bigr),\notag\\
 \nabla_\Sigma\mathcal F_T(Z,\Sigma)
 &=\sum_{t=1}^{T-1}\frac1t(Z+\Sigma/t)^{-1}ZH_t^\top M_tH_tZ(Z+\Sigma/t)^{-1}.\label{eq:fw-covariance-gradient}
\end{align}
At an iterate \((Z_k,\Sigma_k)\), introduce the shorthands
\[
 F_k:=\mathcal F_T(Z_k,\Sigma_k),\qquad
 U_k:=\nabla_Z\mathcal F_T(Z_k,\Sigma_k),\qquad
 W_k:=\nabla_\Sigma\mathcal F_T(Z_k,\Sigma_k).
\]
Since \(\mathcal F_T\) is positively homogeneous of degree one,
\(F_k=\tr(U_kZ_k)+\tr(W_k\Sigma_k)\), so
\eqref{eq:fw-linearization} reduces to
\(\ell_k(Z,\Sigma)=\tr(U_kZ)+\tr(W_k\Sigma)\).
Thus the linearization problem at iteration \(k\) is
\begin{equation}\label{eq:fw-oracle}
 p_k:=\max_{(Z,\Sigma)\in\mathcal U_\delta^{\mathrm{lift}}}
       \{\tr(U_kZ)+\tr(W_k\Sigma)\}.
\end{equation}

We compute \(U_k\) and \(W_k\) using a shared decomposition, which avoids
computing \((Z+\Sigma/t)^{-1}\) separately for each
\(t=1,\ldots,T-1\). At each Frank--Wolfe iteration, compute
\begin{equation}\label{eq:fw-shared-factorization}
 \Sigma=\mathsf L\mathsf L^\top,\qquad
 \mathsf L^{-1}Z\mathsf L^{-\top}=OEO^\top,\qquad
 \mathsf P:=\mathsf L O,
\end{equation}
where \(\mathsf L\) is a Cholesky factor, \(O\) is orthogonal, and
\(E=\diag(e_1,\ldots,e_d)\succeq0\).
Thus \(\Sigma=\mathsf P\mathsf P^\top\) and
\(Z=\mathsf P E\mathsf P^\top\).
Then \((Z+\Sigma/t)^{-1}=t\mathsf P^{-\top}(I_d+tE)^{-1}\mathsf P^{-1}\) and
\(Z(Z+\Sigma/t)^{-1}=t\mathsf P E(I_d+tE)^{-1}\mathsf P^{-1}\) for \(1\le t<T\).
This gives
\begin{equation*}
\begin{aligned}
 \mathcal F_T(Z,\Sigma)
 &=\sum_{t=0}^{T-1}\tr\bigl(\mathsf P^\top H_t^\top M_tH_t\mathsf P E(I_d+tE)^{-1}\bigr),\\
 \nabla_Z\mathcal F_T(Z,\Sigma)
 &=\mathsf P^{-\top}\left(\sum_{t=0}^{T-1}
       (I_d+tE)^{-1}\mathsf P^\top H_t^\top M_tH_t\mathsf P(I_d+tE)^{-1}\right)\mathsf P^{-1},\\
 \nabla_\Sigma\mathcal F_T(Z,\Sigma)
 &=\mathsf P^{-\top}\left(\sum_{t=1}^{T-1}
       tE(I_d+tE)^{-1}\mathsf P^\top H_t^\top M_tH_t\mathsf P(I_d+tE)^{-1}E\right)\mathsf P^{-1}.
\end{aligned}
\end{equation*}
Since \(\mathsf P^{-1}=O^\top\mathsf L^{-1}\), products involving
\(\mathsf P^{-1}\) and \(\mathsf P^{-\top}\) are evaluated using triangular
solves with \(\mathsf L\) or \(\mathsf L^\top\) and multiplications by
\(O\) or \(O^\top\).

\subsection{Maximization of the Linearized Objective}\label{sec:fw-oracle}

The following theorem solves the maximization problem for the linearized
objective in \eqref{eq:fw-oracle}.
We suppress the iteration index and write
\(U=U_k\succeq0\), \(W=W_k\succeq0\), and \(p=p_k\).
Let \(v\) be a unit top eigenvector of \(U\).

\begin{theorem}[Maximization of the Linearized Objective]\label{thm:fw-oracle}
Suppose \(\hat\Sigma\succ0\) and \(\delta>0\). If \(W\ne0\), then
\begin{equation}\label{eq:fw-scalar-dual}
 p=\min_{\substack{\nu\ge\lambda_{\max}(U)\\
                         \nu>\lambda_{\max}(W)}}\varphi(\nu),
\end{equation}
where \(\varphi\) is strictly convex on the domain
\(\nu>\lambda_{\max}(W)\) and is given by
\begin{equation}\label{eq:fw-scalar-function}
 \varphi(\nu):=\nu(\delta^2-\tr\hat\Sigma)
       +\nu^2\tr\bigl(\hat\Sigma(\nu I_d-W)^{-1}\bigr).
\end{equation}
The scalar dual problem~\eqref{eq:fw-scalar-dual} has a unique optimal solution
\(\nu_*\). An optimal pair for the primal problem is \((Z_{\nu_*},\Sigma_{\nu_*})\), where, for
\(\nu\ge\nu_*\),
\begin{align}
 Z_\nu&:=\varphi'(\nu)vv^\top\succeq0,\label{eq:fw-oracle-mean}\\
 \Sigma_\nu&:=\nu^2(\nu I_d-W)^{-1}\hat\Sigma
                  (\nu I_d-W)^{-1}.\label{eq:fw-oracle-covariance}
\end{align}
Write \(W=\sum_{i=1}^d w_iv_iv_i^\top\), where \(v_1,\ldots,v_d\) form
an orthonormal eigenbasis and \(w_1=\lambda_{\max}(W)>0\).
The derivative is
\begin{equation}\label{eq:fw-root-equation}
 \varphi'(\nu)=\delta^2-
       \sum_{i=1}^d\frac{w_i^2}{(\nu-w_i)^2}v_i^\top\hat\Sigma v_i.
\end{equation}
The optimizer \(\nu_*\) lies in the clipped interval
\begin{equation}\label{eq:fw-root-bracket}
 \max\left\{\lambda_{\max}(U),
 w_1\left(1+\frac{\sqrt{v_1^\top\hat\Sigma v_1}}{\delta}\right)\right\}
 \le\nu_*\le
 \max\left\{\lambda_{\max}(U),
 w_1\left(1+\frac{\sqrt{\tr\hat\Sigma}}{\delta}\right)\right\}.
\end{equation}
If \(\varphi'\) is nonnegative at the left endpoint, that endpoint is
\(\nu_*\). Otherwise, \(\nu_*\) is the unique zero of \(\varphi'\)
in the interval.
If \(W=0\), minimizing \(\varphi(\nu)=\nu\delta^2\) over
\(\nu\ge\lambda_{\max}(U)\) gives \(\nu_*:=\lambda_{\max}(U)\).
An optimal primal pair is given by
\begin{equation}\label{eq:fw-zero-covariance-gradient}
 \Sigma_\nu:=\hat\Sigma,\qquad Z_\nu:=\delta^2vv^\top,
 \quad\nu\ge\lambda_{\max}(U),\qquad
 p=\delta^2\lambda_{\max}(U).
\end{equation}
When also \(U=0\), \(\nu_*=0\) and any unit \(v\) may be used.
\end{theorem}

The proof is given in Appendix~\ref{app:proof-fw-oracle}.

\begin{remark}[Clipping of the Scalar Multiplier]
Frank--Wolfe methods for Wasserstein distributionally robust Kalman
filtering \cite{shafieezadeh2018kalman}, minimum mean square error
estimation \cite{nguyen2023mmse}, and linear quadratic control
\cite{taskesen2023} solve covariance oracles of the form
\(
 \max_{\Sigma\succeq0}
 \left\{\tr(W\Sigma):\Bures^2(\Sigma,\hat\Sigma)\le\delta^2\right\}.
\)
We reuse their analysis of this covariance maximization.
In our setting, the mean term \(\tr(UZ)\) survives in \eqref{eq:fw-oracle},
so maximization over \(Z\succeq0\) additionally imposes
\(\nu\ge\lambda_{\max}(U)\), clipping the covariance-only multiplier
as shown in Appendix~\ref{app:proof-fw-oracle}.
\end{remark}

In practice, the minimization of \(\varphi(\nu)\) for \(W\ne0\) is solved
only approximately via bisection.
The following lemma gives a stopping criterion that guarantees an error
of at most \(\rho>0\) and a bisection count uniform over all gradient pairs
arising from feasible Frank--Wolfe iterates.

\begin{lemma}[Certified Bisection]\label{lem:fw-oracle-bisection}
Under the assumptions of Theorem~\ref{thm:fw-oracle}, fix
\((Z_k,\Sigma_k)\in\mathcal U_\delta^{\mathrm{lift}}\) with
\(\Sigma_k\succeq\underline\sigma I_d\), and let \(U=U_k\), \(W=W_k\)
be its gradients. Suppose \(W\ne0\).
If \(\varphi'\) is nonnegative at the left endpoint of
\eqref{eq:fw-root-bracket}, choosing that endpoint gives
an exact oracle solution without bisection.
Otherwise, bisection on the interval~\eqref{eq:fw-root-bracket} keeps the
right half when \(\varphi'\) is negative at the midpoint and the left half
otherwise.
After \(N\) halvings, let \(\bar\nu_N\) be the upper endpoint.
Then \(\bar\nu_N\) is dual feasible, and the pair
\((Z_{\bar\nu_N},\Sigma_{\bar\nu_N})\) belongs to
\(\mathcal U_\delta^{\mathrm{lift}}\) and satisfies
\(\Sigma_{\bar\nu_N}\succeq\underline\sigma I_d\).
The corresponding lower and upper bounds on \(p\) are the primal value
\(\underline p_N:=\tr(UZ_{\bar\nu_N})+\tr(W\Sigma_{\bar\nu_N})\) and the dual
value \(\overline p_N:=\varphi(\bar\nu_N)\), respectively.
They satisfy \(\underline p_N\le p\le\overline p_N\), and their exact difference can be compactly expressed as
\begin{equation}\label{eq:fw-oracle-gap}
 0\le\overline p_N-\underline p_N
 =\bigl(\bar\nu_N-\lambda_{\max}(U)\bigr)\varphi'(\bar\nu_N).
\end{equation}
With
\[
 D_{\mathrm{bis}}:=\frac{\delta^5\sqrt{\tr\hat\Sigma}}{\underline\sigma^2}
 \left(1+2\frac{\delta+\sqrt{\tr\hat\Sigma}}{\sqrt{\underline\sigma}}\right)
 \sum_{t=1}^{T-1}t\,\tr(H_t^\top M_tH_t),
\]
\begin{equation}\label{eq:fw-bisection-gap-bound}
 0\le\overline p_N-\underline p_N
 \le D_{\mathrm{bis}}\,2^{-N}.
\end{equation}
For every \(\rho>0\), stopping at the first \(N\ge0\) such that
\(\overline p_N-\underline p_N\le\rho\) guarantees
\(0\le p-\underline p_N\le\rho\) after a number \(N_{\mathrm{bis}}\)
of halvings satisfying
\begin{equation}\label{eq:fw-bisection-count}
 N_{\mathrm{bis}}\le
 \max\left\{0,
 \left\lceil\log_2\!\left(
 \frac{D_{\mathrm{bis}}}{\rho}
 \right)\right\rceil\right\}
\end{equation}
The bound holds uniformly over all feasible outer iterates satisfying
the covariance lower bound.
If \(W=0\), \eqref{eq:fw-zero-covariance-gradient} gives an exact oracle
solution without bisection.
\end{lemma}

The proof is given in Appendix~\ref{app:proof-fw-oracle-bisection}.

\subsection{Iterations, Stopping, and Complexity}\label{sec:fw-iterations}

We now analyze the complexity of the full Frank--Wolfe algorithm as shown in Algorithm~\ref{alg:fw}.

\begin{theorem}[Convergence and Policy Guarantee]\label{thm:fw-convergence}
Set \(\overline\sigma:=(\sqrt{\tr\hat\Sigma}+\delta)^2\) and define
\begin{equation}\label{eq:fw-curvature-bound}
 \mathcal C:=\frac{2\overline\sigma}{\underline\sigma^2}
       \sum_{t=1}^{T-1}t\,\tr(H_t^\top M_tH_t)
       \left(\delta^2+\frac{\overline\sigma-\underline\sigma}{t}\right)^2.
\end{equation}

Fix \(\varepsilon>0\) and initialize \((Z_0,\Sigma_0)=(0,\hat\Sigma)\).
At iteration \(k\), solve the linearization problem \eqref{eq:fw-oracle}
by bisection to tolerance \(\rho_k:=\min\{\mathcal C/(k+2),\varepsilon/2\}\)
using the stopping condition from Lemma~\ref{lem:fw-oracle-bisection},
and let \(\overline p_k\) denote
the returned dual upper bound. Use the updates
\[
 Z_{k+1}=(1-\eta_k)Z_k+\eta_kZ_{\bar\nu},\qquad
 \Sigma_{k+1}=(1-\eta_k)\Sigma_k+\eta_k\Sigma_{\bar\nu},
\]
with \(\eta_k=2/(k+2)\), and stop when
\begin{equation}\label{eq:fw-stopping-criterion}
 \overline p_k-F_k\le\varepsilon.
\end{equation}
The method stops after at most
\(\max\{2,\lceil27\mathcal C/\varepsilon\rceil-2\}\) Frank--Wolfe updates.
The policy \(\pi_k\) of the form \eqref{eq:common-controller} with
\(\Lambda_t=\Lambda_t^{(k)}:=H_tZ_k(Z_k+\Sigma_k/t)^{-1}\)
satisfies \(\Reg_{\mathrm{wc}}(\pi_k;\mathcal P)\le V_T^{\mathrm{lin}}+\varepsilon\).
The factorization \eqref{eq:fw-shared-factorization} gives
\(\Lambda_t^{(k)}=tH_t\mathsf P_kE_k(I_d+tE_k)^{-1}\mathsf P_k^{-1}\)
without separate matrix inversions for each \(t\).
\end{theorem}

The proof is given in Appendix~\ref{app:proof-fw-convergence}.

\begin{algorithm}[!t]
\caption{Frank--Wolfe for Common Stage-Law DRRO}\label{alg:fw}
\begin{algorithmic}[1]
\Require \(\delta>0\), \(\varepsilon>0\), \(\hat\Sigma\succ0\),
         matrices \(H_t\), and precomputed products \(H_t^\top M_tH_t\).
\State Compute \(\mathcal C\) from \eqref{eq:fw-curvature-bound}.
\State \(Z_0\gets0\), \(\Sigma_0\gets\hat\Sigma\).
\For{\(k=0,1,\ldots\)}
 \State \(\rho_k\gets\min\{\mathcal C/(k+2),\varepsilon/2\}\).
 \State Factor \(\Sigma_k=\mathsf L_k\mathsf L_k^\top\) and diagonalize
        \(\mathsf L_k^{-1}Z_k\mathsf L_k^{-\top}=O_kE_kO_k^\top\).
 \State \(\mathsf P_k\gets\mathsf L_kO_k\).
 \State \(U_k\gets\mathsf P_k^{-\top}\left(\sum_{t=0}^{T-1}
        (I_d+tE_k)^{-1}\mathsf P_k^\top H_t^\top M_tH_t\mathsf P_k
        (I_d+tE_k)^{-1}\right)\mathsf P_k^{-1}\).
 \State \(W_k\gets\mathsf P_k^{-\top}\left(\sum_{t=1}^{T-1}
        tE_k(I_d+tE_k)^{-1}\mathsf P_k^\top H_t^\top M_tH_t\mathsf P_k
        (I_d+tE_k)^{-1}E_k\right)\mathsf P_k^{-1}\).
 \State \(F_k\gets\tr(U_kZ_k)+\tr(W_k\Sigma_k)\).
 \State Compute a unit top eigenvector \(v_k\) of \(U_k\).
 \If{\(W_k=0\)}
  \State \(\bar\nu\gets\lambda_{\max}(U_k)\),
         \(Z_{\bar\nu}\gets\delta^2v_kv_k^\top\),
         \(\Sigma_{\bar\nu}\gets\hat\Sigma\),
         \(\overline p_k\gets\delta^2\lambda_{\max}(U_k)\).
 \Else
  \State Diagonalize \(W_k=\sum_{i=1}^d w_{i,k}v_{i,k}v_{i,k}^\top\),
         with \(w_{1,k}=\lambda_{\max}(W_k)\).
  \State Precompute \(v_{i,k}^\top\hat\Sigma v_{i,k}\) for \(1\le i\le d\).
  \State \(\varphi(\nu)\gets\nu\delta^2+
         \sum_{i=1}^d\frac{\nu w_{i,k}}{\nu-w_{i,k}}
         v_{i,k}^\top\hat\Sigma v_{i,k}\).
  \State \(\varphi'(\nu)\gets\delta^2-
         \sum_{i=1}^d\frac{w_{i,k}^2}{(\nu-w_{i,k})^2}
         v_{i,k}^\top\hat\Sigma v_{i,k}\).
  \If{\(\varphi'\ge0\) at the left endpoint of \eqref{eq:fw-root-bracket}}
   \State \(\bar\nu\gets\) the left endpoint.
  \Else
   \State Bisect \eqref{eq:fw-root-bracket} using \(\varphi'\), retaining
          its upper endpoint \(\bar\nu\).
   \State At each bracket, including the initial one, stop when
          \((\bar\nu-\lambda_{\max}(U_k))\varphi'(\bar\nu)\le\rho_k\).
  \EndIf
  \State \(Z_{\bar\nu}\gets\varphi'(\bar\nu)v_kv_k^\top\).
  \State \(\Sigma_{\bar\nu}\gets\bar\nu^2(\bar\nu I_d-W_k)^{-1}
         \hat\Sigma(\bar\nu I_d-W_k)^{-1}\),
         \(\overline p_k\gets\varphi(\bar\nu)\).
 \EndIf
 \If{\(\overline p_k-F_k\le\varepsilon\)}
  \State \(\Lambda_t^{(k)}\gets tH_t\mathsf P_kE_k(I_d+tE_k)^{-1}
         \mathsf P_k^{-1}\) for \(1\le t<T\).
  \State \Return \(\Lambda^{(k)}\), \([F_k,\overline p_k]\), and
         \(\overline p_k-F_k\).
 \EndIf
 \State \(\eta_k\gets2/(k+2)\).
 \State \(Z_{k+1}\gets(1-\eta_k)Z_k+\eta_kZ_{\bar\nu}\).
 \State \(\Sigma_{k+1}\gets(1-\eta_k)\Sigma_k+\eta_k\Sigma_{\bar\nu}\).
\EndFor
\end{algorithmic}
\end{algorithm}

\begin{remark}[Frank--Wolfe Complexity]
Given \(M_t,H_t\), computing the matrices \(H_t^\top M_tH_t\) costs
\(O(Tmd(m+d))\) arithmetic operations once. Iteration \(k\) of Algorithm~\ref{alg:fw} requires
\(O(Td^3+dN_{\mathrm{bis},k})\) operations for the shared factorization,
gradients, eigendecompositions, \(N_{\mathrm{bis},k}\) bisection steps,
and Frank--Wolfe update. Recovering the policy from the final moment pair
costs \(O(Tmd^2)\).
For \(\mathcal C>0\), Theorem~\ref{thm:fw-convergence} shows that the linearized
maximization problem~\eqref{eq:fw-oracle} is solved at most \(K+1\) times,
including the final stopping check, where
\(K:=\max\{2,\lceil27\mathcal C/\varepsilon\rceil-2\}\).
Substituting \(\rho_k\) into \eqref{eq:fw-bisection-count} gives, for
\(0\le k\le K\),
\[
\begin{aligned}
 N_{\mathrm{bis},k}&\le
 \max\left\{0,\left\lceil\log_2\!\left(
 D_{\mathrm{bis}}\max\left\{\frac{K+2}{\mathcal C},\frac{2}{\varepsilon}\right\}
 \right)\right\rceil\right\}=O\!\left(\log\!\left(2+D_{\mathrm{bis}}
 \left(\frac{1}{\mathcal C}+\frac{1}{\varepsilon}\right)\right)\right).
\end{aligned}
\]
The total arithmetic cost is therefore
\[
 O\!\left(
 Tmd(m+d)+\left(1+\frac{\mathcal C}{\varepsilon}\right)\left[Td^3+
 d\log\!\left(2+
 D_{\mathrm{bis}}\left(\frac{1}{\mathcal C}+\frac{1}{\varepsilon}\right)\right)\right]
 \right).
\]
If \(\mathcal C=0\), the objective is linear, no bisection is needed,
and the total cost is \(O(Tmd(m+d)+Td^3)\).
The above complexity analysis excludes the Riccati recursions used to compute \(M_t,H_t\).
The Frank--Wolfe method guarantees an absolute policy suboptimality of at
most \(\varepsilon\).
By comparison, solving the SDP~\eqref{eq:common-drro-sdp} with a dense
interior-point method requires \(O(T^{7/2}d^{13/2}\log(1/\varepsilon))\)
arithmetic operations to reduce the duality gap by a factor \(\varepsilon\).
For an initial SDP gap
\(\Delta_0>\varepsilon\), reaching an absolute gap of at most \(\varepsilon\)
requires a reduction factor \(\varepsilon/\Delta_0\), giving the bound
\(O(T^{7/2}d^{13/2}\log(\Delta_0/\varepsilon))\).
\end{remark}

\begin{remark}[Certified Policy Accuracy]
We bound the total number of arithmetic operations needed to compute an
\(\varepsilon\)-optimal policy in the linear class.
The methods in~\cite{shafieezadeh2018kalman,nguyen2023mmse,taskesen2023}
give convergence rates for their covariance optimization problems and use
a gap to decide when to stop, but do not state a bound on the total work
needed to guarantee a given accuracy for the resulting estimator or controller.
\end{remark}

\section{Experiments}\label{sec:experiments}

We now illustrate the benefits of the optimal affine DRRO policy relative to the
DRO, nominal, and empirical-mean policies in two
experimental settings: optimal liquidation and utility maximization.

\newcommand{\LiquidationDRRONominalCostScalar}{0.2236}
\newcommand{\LiquidationDRROWorstCostScalar}{0.4904}
\newcommand{\LiquidationDRROWorstRegretScalar}{0.4382}
\newcommand{\LiquidationDRONominalCostScalar}{0.1166}
\newcommand{\LiquidationDROWorstCostScalar}{0.1166}
\newcommand{\LiquidationDROWorstRegretScalar}{1.5417}
\newcommand{\LiquidationEmpiricalNominalCostScalar}{0.5250}
\newcommand{\LiquidationEmpiricalWorstCostScalar}{1.5018}
\newcommand{\LiquidationEmpiricalWorstRegretScalar}{1.3864}
\newcommand{\LiquidationNominalNominalCostScalar}{0.1125}
\newcommand{\LiquidationNominalWorstCostScalar}{0.2642}
\newcommand{\LiquidationNominalWorstRegretScalar}{1.3859}
\newcommand{\LiquidationDRORegretReductionScalar}{71.6}
\newcommand{\LiquidationEmpiricalRegretReductionScalar}{68.4}
\newcommand{\LiquidationNominalRegretReductionScalar}{68.4}
\newcommand{\LiquidationDROGridWinsPercent}{61}
\newcommand{\LiquidationEmpiricalGridWinsPercent}{94}
\newcommand{\LiquidationNominalGridWinsPercent}{62}

\newcommand{\ScalingAccuracy}{0.01}
\newcommand{\ScalingRepeats}{3}
\newcommand{\ScalingHardware}{macOS on arm64 with 8 CPU cores}

\newcommand{\AsymptoticWeight}{8.68056}
\newcommand{\AsymptoticLeading}{0.42014}
\newcommand{\AsymptoticConstant}{-0.75140}
\newcommand{\AsymptoticLargestRegret}{4.19692}
\newcommand{\AsymptoticLargestEmpirical}{6.16062}
\newcommand{\AsymptoticLargestGap}{1.96370}
\newcommand{\AsymptoticLargestHorizon}{1,310,720}

\newcommand{\UtilityWorstRegret}{1.680}
\newcommand{\UtilityNominalWorstRegret}{2.067}
\newcommand{\UtilityRegretReduction}{18.7}
\newcommand{\UtilityDRRONominalRegret}{0.027}
\newcommand{\UtilityNominalPolicyNominalRegret}{0.000}

\subsection{Optimal Liquidation}\label{sec:liquidation}

In an optimal liquidation problem, a trader seeks to liquidate a given
position over a prescribed time horizon while maximizing expected
proceeds and accounting for inventory risk. Prices are affected by
instantaneous and permanent market impact as well as random fluctuations.
We consider ambiguity in the common distribution of the random price
fluctuations, with uncertainty about their mean and covariance.

\subsubsection{Model and Applicability}

We present here in more detail the liquidation model used in the conference
version of this work~\cite{fiechtner2026common}.
For \(d\) assets, let \(q_t,s_t,u_t,s_t^{\mathrm{exe}}\in\mathbb R^d\)
denote the inventory, midprice, trade, and execution price vectors at
time \(t\), respectively. They are related as follows:
\begin{subequations}\label{eq:liquidation-dynamics}
 \begin{align}
 q_{t+1}&=q_t-u_t,\qquad q_T=0,\label{eq:liquidation-inventory}\\
 s_{t+1}&=s_t-Gu_t+w_t,\label{eq:liquidation-midprice}\\
 s_t^{\mathrm{exe}}&=s_t-Ru_t.\label{eq:liquidation-execution-price}
 \end{align}
\end{subequations}
Here \(w_t\in\mathbb R^d\) is the price disturbance, and
\(G,R\in\mathbb S^d\) describe permanent and instantaneous impact,
respectively. We assume \(G\succeq0\) and \(R\succ0\).
The terminal inventory must satisfy the hard constraint \(q_T=0\).
We allow both buying and selling during liquidation, and the trader may
temporarily hold short positions.
The trader maximizes expected
proceeds minus a penalty for holding inventory,
\(\lambda\sum_{t=0}^{T-1}q_t^\top\hat\Sigma q_t\), where
\(\lambda>0\).
Writing \(p_t=s_t-s_0\) and subtracting the constant proceeds \(s_0^\top q_0\)
gives the equivalent expected-cost minimization with
\begin{equation}\label{eq:liquidation-cost}
 L=\sum_{t=0}^{T-1}
 \bigl(\lambda q_t^\top\hat\Sigma q_t+u_t^\top Ru_t-p_t^\top u_t\bigr).
\end{equation}
Substituting \(u_{T-1}=q_{T-1}\), which is implied by the terminal constraint, into~\eqref{eq:liquidation-cost} eliminates
the last trade and gives an LQ problem with \(T-1\) stages and no terminal
constraint. With \(x_t=(q_t^\top,p_t^\top)^\top\in\mathbb R^{2d}\), the
matrices are
\begin{subequations}\label{eq:liquidation-lq}
\begin{equation}
 A_t=I_{2d},\enspace B_t=\begin{pmatrix}-I_d\\-G\end{pmatrix},\enspace
 \Xi_t=\begin{pmatrix}0\\I_d\end{pmatrix},\enspace
 Q_t=\diag(\lambda\hat\Sigma,0),\enspace
 D_t=\begin{pmatrix}0\\-I_d/2\end{pmatrix},\enspace R_t=R,
\end{equation}
with terminal matrix
\begin{equation}
 Q_{T-1}=\begin{pmatrix}
 \lambda\hat\Sigma+R&-I_d/2\\-I_d/2&0
 \end{pmatrix}.
\end{equation}
\end{subequations}
Although the terminal matrix is indefinite,
Appendix~\ref{app:liquidation-well-posedness} shows that
\(R-G/2\succ0\) guarantees
Assumption~\ref{ass:uniform-control-weight-lower-bound} and hence
Assumption~\ref{ass:positive-control-weights}, and that the additional
condition \(\hat\Sigma\succ0\) guarantees
Assumption~\ref{ass:asymptotic-weight-convergence}.
We take independent disturbances with one common
stage law in \(\mathcal P\), so the observation and disturbance
assumptions of Section~\ref{sec:model} hold. Note that the
inventory penalty uses \(\hat\Sigma\) even when the true disturbance
covariance differs from its nominal value.

\subsubsection{Policy Behavior and Performance}

We now compare the DRO policy \eqref{eq:affine-dro-controller} with
the DRRO policy \eqref{eq:common-controller}, the nominal policy
\eqref{eq:common-nominal}, and the empirical-mean controller
\eqref{eq:common-empirical} in a single-asset problem with \(d=1\) and
\(\hat\Sigma=\hat\sigma^2\), which allows us to visualize
inventory trajectories and the full moment set.
Inventories and trades are measured in millions of shares, prices in
dollars per share, and costs in millions of dollars. The parameters are chosen as follows: \(T=20\),
\(q_0=1\), \(s_0=100\), \(G=0.08\), \(R=0.15\),
\(\lambda=2\), \(\hat\mu=0\), \(\hat\sigma=0.12\), and
\(\delta=0.10\). The moment set is the disk
\(\{(\mu,\sigma)\in\R\times[0,\infty):
(\mu-\hat\mu)^2+(\sigma-\hat\sigma)^2\le\delta^2\}\).
Since \(R-G/2>0\) and \(\hat\sigma>0\),
Assumptions~\ref{ass:positive-control-weights}--\ref{ass:uniform-control-weight-lower-bound}
hold by Appendix~\ref{app:liquidation-well-posedness}.

\begin{figure}[p]
 \centering
 \includegraphics[width=\linewidth]{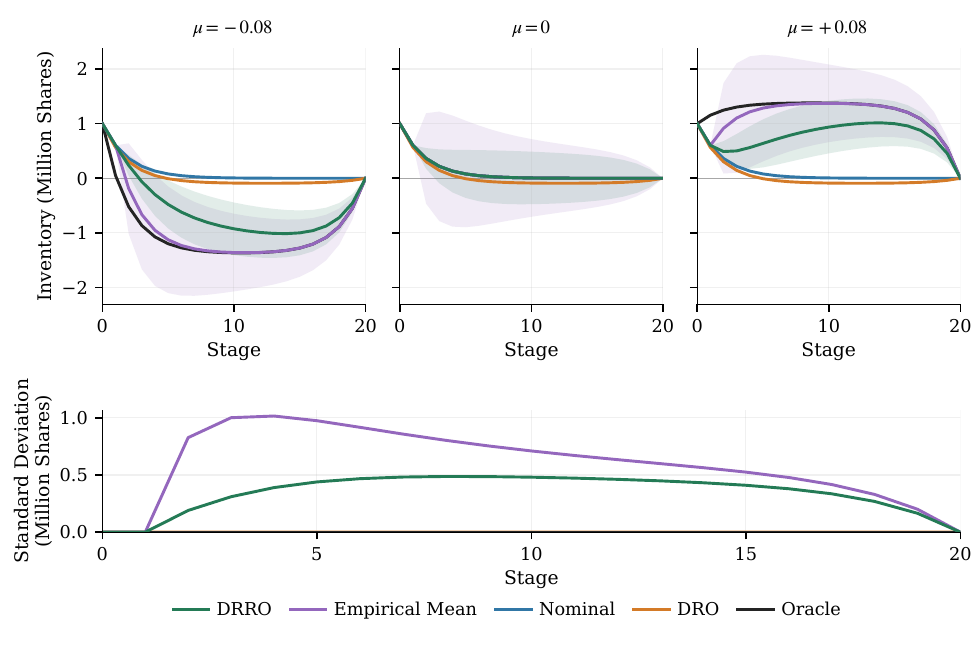}
 \caption{Mean inventory and one-standard-deviation bands under three
 disturbance means, with \(\sigma=0.12\). The lower panel shows inventory
 standard deviation, which is common to all three means.}
 \label{fig:liquidation-inventory}
 \bigskip
 \includegraphics[width=\linewidth]{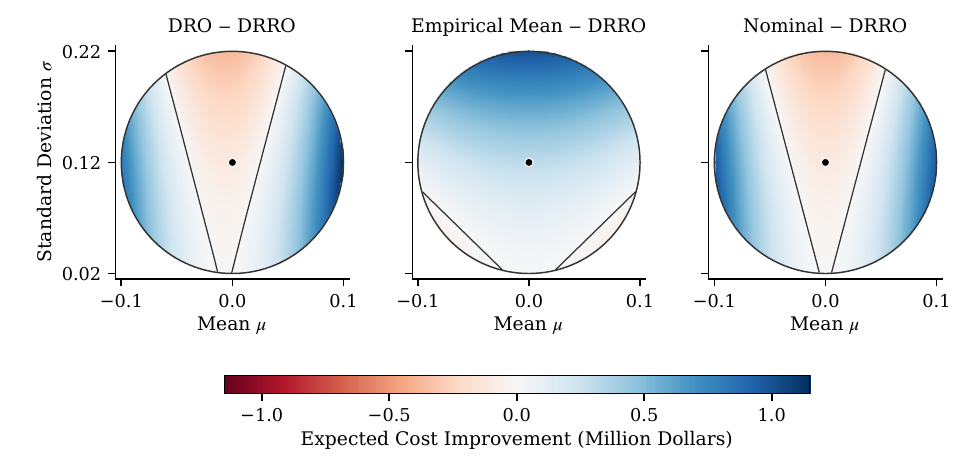}
 \caption{Expected-cost improvement from DRRO over DRO, empirical-mean
 control, and nominal control throughout the Gelbrich moment disk.}
 \label{fig:liquidation-heatmaps}
\end{figure}

Figure~\ref{fig:liquidation-inventory}
compares inventory under
\(\mu=-0.08,0,0.08\), with \(\sigma=0.12\). The upper row shows
the mean inventory trajectories for each value of \(\mu\), with shaded
regions indicating mean inventory plus or minus one standard deviation. The fraction
of realizations within these bands depends on the disturbance law and can
be different for laws sharing the same given mean and standard deviation.
The lower panel shows the
inventory standard deviations, which are independent of \(\mu\) and therefore
plotted only once.
For this liquidation example, nominal, oracle, and DRO inventories are deterministic;
see Appendix~\ref{app:liquidation-dro} for a proof that the DRO policy is deterministic.
On the other hand, DRRO and the empirical-mean controller
adapt their trades to observed disturbances, bringing expected inventory
closer to the oracle inventory for nonzero disturbance means as observations become
available. The empirical-mean controller follows the oracle policy more closely
in expectation but produces a substantially wider spread than DRRO,
whose optimized correction reduces sensitivity to sampling noise at the cost of
responding less strongly to the estimated drift.

Figure~\ref{fig:liquidation-heatmaps} evaluates the same policies
throughout the moment disk. Each panel subtracts the DRRO expected cost
from the expected cost of the indicated comparator, so positive values
favor DRRO. Because both costs use the same law and therefore the same
oracle value, the plotted differences are also regret differences.
In each comparison, DRRO achieves a lower expected cost over more than
half of the moment disk, and its largest gains substantially exceed its
largest losses.

Table~\ref{tab:liquidation-performance} reports nominal expected cost,
worst-case expected cost, and worst-case regret for the single-asset
example.
For each policy, we maximize expected cost and regret separately over the
admissible laws. Compared with DRO, DRRO's absolute reduction in worst-case
regret is substantially larger than its increase in worst-case expected
cost. This is qualitatively consistent with the larger gains than
losses in Figure~\ref{fig:liquidation-heatmaps}, which compares policies
at common moment pairs.

\begin{table}[tbp]
 \centering
 \caption{Liquidation performance. Costs and regrets are in millions
 of dollars. Lower values are better.}
 \label{tab:liquidation-performance}
 \small
\begin{tabular}{lrrr}
\hline
Policy & Nominal Cost & Worst Cost & Worst Regret\\
\hline
Nominal & \textbf{0.1125} & 0.2642 & 1.3859\\
DRO & 0.1166 & \textbf{0.1166} & 1.5417\\
Empirical Mean & 0.5250 & 1.5018 & 1.3864\\
DRRO & 0.2236 & 0.4904 & \textbf{0.4382}\\
\hline
\end{tabular}

\end{table}

\begin{figure}[tbp]
 \centering
 \includegraphics[width=\linewidth]{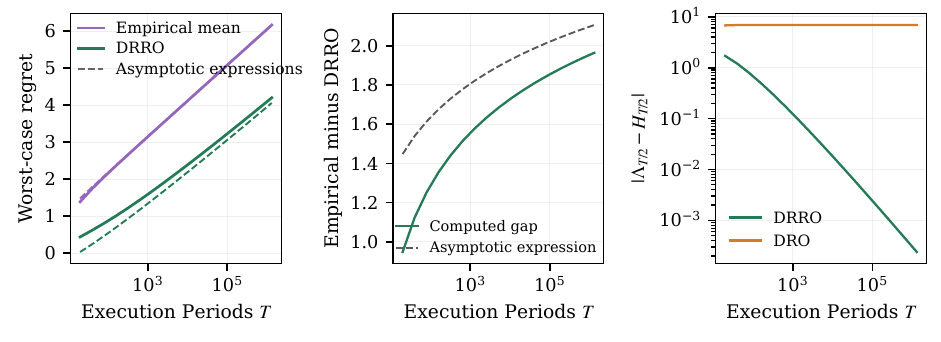}
 \caption{Worst-case regret, the empirical-mean excess regret, and
 correction-coefficient gaps as the liquidation horizon
 increases with fixed per-period parameters and uncertainty radius.}
 \label{fig:liquidation-asymptotics}
\end{figure}

We now visualize the asymptotic performance characterized in
Section~\ref{sec:asymptotic-regret} by increasing the horizon,
with all per-period parameters and the uncertainty radius fixed.
The left panel of Figure~\ref{fig:liquidation-asymptotics} shows the
worst-case regrets of DRRO and empirical-mean control, together with the
expansions in Theorems~\ref{thm:asymptotic-empirical}
and~\ref{thm:asymptotic-affine}. The dashed curves omit the \(o(1)\)
terms and use the reduced horizon \(T-1\). The middle panel shows the
worst-case regret of empirical-mean control minus that of DRRO,
together with the approximation
\(c_\delta\log\log(T-1)+c_\delta\gamma_{\mathrm E}-\kappa_\delta\).
The right panel shows \(\lvert\Lambda_{T/2}-H_{T/2}\rvert\) for DRRO and DRO.
The DRRO gap approaches zero, whereas the DRO gap remains bounded away
from zero. As proved in Appendix~\ref{app:liquidation-dro},
\(\Lambda_t=0\) for DRO, so the policy does not react to observed disturbances.
The DRO gap therefore equals \(\lvert H_{T/2}\rvert\), whose rapid
convergence to a nonzero limit explains the nearly flat curve.

\subsubsection{Computational Scaling}\label{sec:solver-comparison}

\begin{figure}[tbp]
 \centering
 \includegraphics[width=\linewidth]{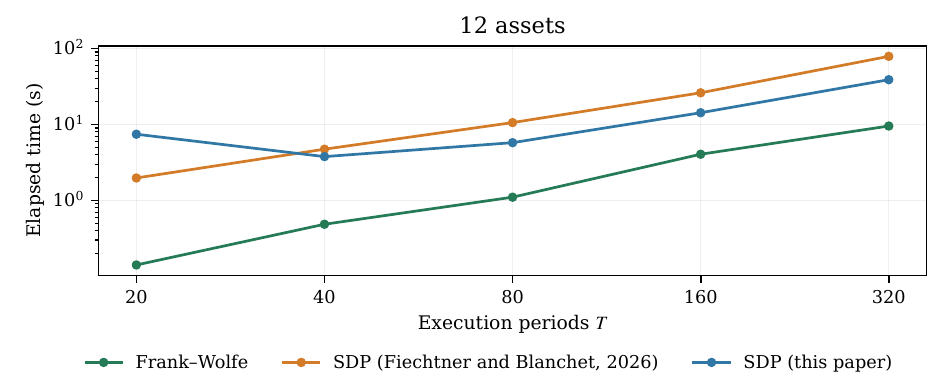}
 \caption{Runtime comparison at absolute stopping tolerance
 \(\ScalingAccuracy\), excluding shared preprocessing, for 12 assets
 and increasing horizons. Points show medians over three runs.}
 \label{fig:liquidation-scaling}
\end{figure}

We compare the runtimes of the Frank--Wolfe algorithm and the SDPs in
\cite[Theorem~1]{fiechtner2026common} and
Theorem~\ref{thm:common-drro-sdp}. For this comparison, we consider a
\(d\)-asset liquidation model with dynamics~\eqref{eq:liquidation-dynamics}
and tridiagonal \(G\) satisfying
\(G_{ii}=0.08\) and \(G_{i,i+1}=G_{i+1,i}=0.02\).
We use \(R=0.15I_d\), \(\hat\mu=0_d\),
\(\hat\Sigma_{ij}=0.12^2(1/2)^{|i-j|}\), and
\(q_0=(1,0,\ldots,0)^\top\). The inventory penalty is
\(\lambda q_t^\top\hat\Sigma q_t\), and the remaining parameters are
unchanged.
We use an absolute stopping tolerance of \(\ScalingAccuracy\) for the
Frank--Wolfe gap in Theorem~\ref{thm:fw-convergence} and the primal--dual
gaps of the SDPs, which are solved in CVXPY with the Clarabel solver. Shared
preprocessing, including the Riccati recursions, is excluded from the
timings. Figure~\ref{fig:liquidation-scaling} shows runtimes as \(T\)
increases with \(d=12\). We report medians of
\ScalingRepeats\ fresh solves of each instance after one warm-up on
\ScalingHardware, using one linear-algebra thread.

Frank--Wolfe is fastest across the tested settings. The SDP in this paper
is faster than the SDP in \cite[Theorem~1]{fiechtner2026common} except
at the shortest horizon.
The SDP improvement is consistent with the smaller formulation discussed
in Section~\ref{sec:linear_policies}, although both SDP bounds have the
same asymptotic order here because \(m=d\).

\subsection{Utility Maximization}\label{sec:utility-maximization}

We consider the classical continuous-time portfolio model of
Merton~\cite{merton1969}, with terminal log utility and no consumption or
transaction costs. Let \(r\in\R\) be a known constant interest rate,
\(B_t\) standard Brownian motion, and \(\mu\in\R\) and \(\sigma>0\)
unknown constants over \([0,T]\). The riskless account \(b_t\) and risky
asset price \(\mathsf S_t\) have dynamics
\[
 \frac{db_t}{b_t}=r\,dt,\qquad
 \frac{d\mathsf S_t}{\mathsf S_t}
 =\left(r+\mu+\frac{\sigma^2}{2}\right)dt+\sigma\,dB_t,
 \qquad b_0=1,\quad \mathsf S_0>0,
\]
with deterministic initial prices. The discounted log price
\(Y_t:=\log(\mathsf S_t/b_t)\) therefore satisfies
\(dY_t=\mu\,dt+\sigma\,dB_t\).

A control \(\pi_t\in\R\) specifies the fraction of wealth invested in
the risky asset, with \(1-\pi_t\) invested in the riskless account.
The control \(\pi\) is admissible for \((\mu,\sigma^2)\) if it is
predictable with respect to the observed price history and satisfies
\(\E_{\mu,\sigma^2}\int_0^T\pi_t^2\,dt<\infty\).
For a self-financing strategy, the discounted wealth \(X_t^\pi\), defined
as portfolio wealth divided by \(b_t\), satisfies
\[
 \frac{dX_t^\pi}{X_t^\pi}
 =\pi_t\left(\frac{d\mathsf S_t}{\mathsf S_t}-\frac{db_t}{b_t}\right)
 =\pi_t\left(\mu+\frac{\sigma^2}{2}\right)dt
  +\pi_t\sigma\,dB_t,\qquad X_0^\pi=1.
\]
Borrowing and short selling are allowed. The known-law problem over
admissible controls is \(\sup_\pi\E_{\mu,\sigma^2}[\log X_T^\pi]\).
For known \(\mu\) and \(\sigma\), the optimal fraction of wealth invested
in the risky asset is constant over time and given by
\(\pi^*=\frac{1}{2}+\mu/\sigma^2\)
\cite{merton1969}.
It\^o's formula and completion of the square give the regret
\begin{equation}\label{eq:utility-regret}
 \Reg(\pi;\mu,\sigma^2)
 :=\E_{\mu,\sigma^2}[\log X_T^{\pi^*}]
   -\E_{\mu,\sigma^2}[\log X_T^\pi]
 =\frac{1}{2}\E_{\mu,\sigma^2}\int_0^T
   \sigma^2\left(\pi_t-\frac{1}{2}-\frac{\mu}{\sigma^2}\right)^2dt.
\end{equation}
\begin{samepage}
For an uncertainty set
\(\mathcal U\subset\R\times(0,\infty)\) of constant parameter pairs,
the continuous-time regret problem is
\[
 \inf_\pi\sup_{(\mu,\sigma^2)\in\mathcal U}
 \Reg(\pi;\mu,\sigma^2),
\]
where \(\pi\) ranges over controls admissible for every
\((\mu,\sigma^2)\in\mathcal U\).
\end{samepage}

To obtain a finite-dimensional policy problem, set \(h=T/N\), observe
\(\Delta Y_k=Y_{(k+1)h}-Y_{kh}\), and require \(\pi_t=\pi_k\) on
\([kh,(k+1)h)\), with \(\pi_k\) selected using only preceding sampled
returns. Maintaining the prescribed fraction of current wealth generally
requires continuous rebalancing as prices fluctuate within each interval.
Under ideal continuous price observation, the quadratic variation
\([Y]_t=\sigma^2t\) would reveal the constant variance for any \(t>0\).
We thus assume continuous rebalancing within each interval, but choose the
investment fraction using only returns observed at the sampling times. Under each fixed
parameter pair, the increments are independent with law
\(\mathcal N(h\mu,h\sigma^2)\).
For affine causal fractions
\(\pi_k=g_k+\sum_{j<k}F_{kj}\Delta Y_j\), the regret is
\begin{equation}\label{eq:utility-affine-regret}
 \Reg(g,F;\mu,\sigma^2)
 =\frac{h}{2}\sum_{k=0}^{N-1}\left[
 \sigma^2\left(g_k+h\mu\sum_{j<k}F_{kj}
                -\frac{1}{2}-\frac{\mu}{\sigma^2}\right)^2
 +h\sigma^4\sum_{j<k}F_{kj}^2\right].
\end{equation}

Unlike the fixed control weights in \eqref{eq:prediction}, the variance
in \eqref{eq:utility-regret} determines both the oracle target and the
quadratic loss weight. It also determines the observation noise, producing
the \(\sigma^4\) term in \eqref{eq:utility-affine-regret}. The LQ
reformulations and asymptotic results therefore do not directly apply.
Instead, we take the Cartesian product
\(\mathcal U=[\mu_-,\mu_+]\times[\sigma_-^2,\sigma_+^2]\),
with \(\sigma_-^2>0\).
For fixed policy coefficients, \eqref{eq:utility-affine-regret} is convex
in each of \(\mu\) and \(\sigma^2\) when the other is held fixed.
The regret is therefore maximized at one of the four corners of
\(\mathcal U\). The resulting
affine-policy problem is
\[
 \min_{g,F,\tau}\ \tau\quad\text{subject to}\quad
 \begin{cases}
 \Reg(g,F;\mu,\sigma^2)\le\tau,
 & (\mu,\sigma^2)\in\{\mu_-,\mu_+\}\times\{\sigma_-^2,\sigma_+^2\},\\
 F_{kj}=0,&j\ge k.
 \end{cases}
\]
Each corner constraint is convex quadratic in \((g,F)\) and admits a
second-order-cone representation, which we use for numerical solution. This gives an exact solution within the affine
sampled-information policy class.

\begin{figure}[t]
 \centering
 \includegraphics[width=\linewidth]{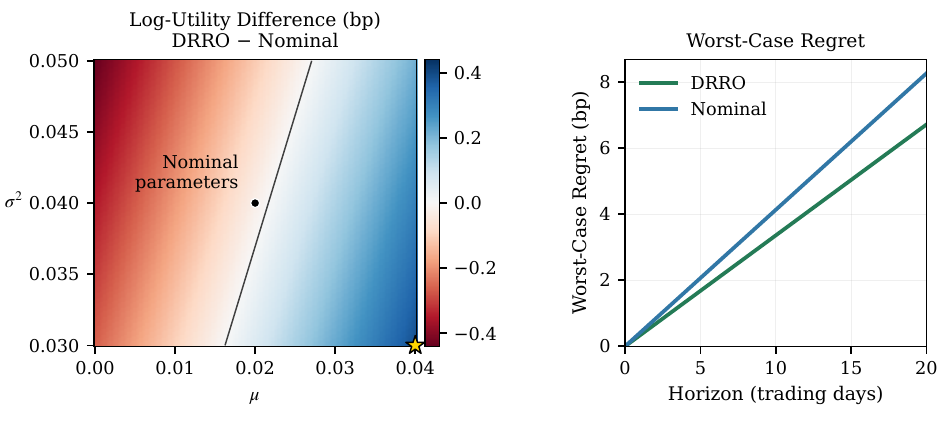}
 \caption{Log-utility investment under constant unknown mean and variance.
 Left: five-day expected terminal log utility of DRRO minus nominal, with the
 nominal parameters marked by a dot and the nominal strategy's
 worst-case regret law marked by a star. Blue means DRRO performs better.
 Right: each policy's worst-case
 regret for horizons up to 20 trading days, with the time between investment decisions fixed and the DRRO
 policy optimized for each horizon. Utility differences and regret are in basis points
 of log utility, where one basis point equals \(10^{-4}\) log-utility units.
 All expectations are computed analytically.}
 \label{fig:utility}
\end{figure}

We use a horizon of five trading days (\(T=5/252\) years), with
\(N=33\) approximately hourly allocation decisions on a trading-time
clock with \(6.5\) hours per day and no overnight price changes.
The drift \(\mu\) and variance rate \(\sigma^2\) are annualized, with
\((\mu_-,\mu_+)=(0,0.04)\),
\((\sigma_-^2,\sigma_+^2)=(0.03,0.05)\), and nominal parameters
\((\hat\mu,\hat\sigma^2)=(0.02,0.04)\).
The nominal fraction is \(\frac{1}{2}+\hat\mu/\hat\sigma^2=1\).
Figure~\ref{fig:utility} compares the DRRO and nominal strategies.
The left panel shows five-day expected log-utility improvements over the rectangle,
which equal reductions in regret under each fixed law. Blue means DRRO
performs better. Each policy gives higher five-day expected utility over
roughly half of the uncertainty set. The right panel
shows each policy's worst-case regret for horizons up to 20 trading days, with the
uncertainty set and the time between investment decisions fixed. The DRRO policy is
optimized for each horizon, and the worst-case law is chosen separately
for each policy and horizon. DRRO has lower worst-case regret by construction.

\section{Conclusion}\label{sec:conclusion}

In our LQR model, minimizing worst-case regret is a sequential minimax
estimation problem for the part of the oracle action that depends on the
unknown disturbance mean. Restricting to affine policies gives a tractable
optimization over moment matrices and a policy that corrects the nominal
LQR controller using the empirical disturbance mean. Nonlinear policies can
perform better at finite horizons, but under the stated assumptions the
optimal worst-case regrets over affine and all causal policies differ by
\(o(1)\) as the horizon grows.

The DRRO and empirical-mean policies can both converge to the oracle policy
at the same state while their worst-case regrets differ by order
\(\log\log T\). In our counterexample, the DRO policy ignores observations
and incurs linear worst-case regret, whereas DRRO approaches the oracle
policy and incurs logarithmic regret with the same leading worst-case
expected cost.

Possible directions for future work are extending the
sharp regret bounds and guarantees of convergence to the oracle policy to the drifting stage-law model
from Fiechtner and Blanchet~\cite{fiechtner2026acc} and to models with partial
observations, and studying control beyond the linear-quadratic setting.

\begingroup
\interlinepenalty=10000
\bibliographystyle{unsrturl}
\bibliography{references}
\endgroup
\appendix
\section{Bures Distance and Covariance Optimization}\label{app:bures}

We collect several standard results from the literature on the Bures distance
and covariance optimization that are used throughout the proofs.

\begin{lemma}[Factor and Semidefinite Representations]
For \(\Sigma_1,\Sigma_2\in\mathbb S_+^d\),
\begin{align}
 \Bures^2(\Sigma_1,\Sigma_2)
 &=\min_{Y:\,YY^\top=\Sigma_1}
       \|Y-\Sigma_2^{1/2}\|_{\mathrm F}^2,
       \label{eq:bures-factor}\\
 &=\tr\Sigma_1+\tr\Sigma_2
   -2\max_{\mathsf C\in\R^{d\times d}}
       \left\{\tr\mathsf C:
       \begin{pmatrix}\Sigma_1&\mathsf C\\
          \mathsf C^\top&\Sigma_2\end{pmatrix}\succeq0\right\}.
       \label{eq:bures-block}
\end{align}
Both extrema are attained.
\end{lemma}

\begin{proof}
The factor identity is \cite[Theorem~1]{bhatia2019}.
The block identity is \cite[Proposition~2(1)]{malago2018}.
\end{proof}

\begin{lemma}[Continuity, Convexity, and Compactness]\label{lem:bures-geometry}
The squared Bures distance is continuous and jointly convex on
\(\mathbb S_+^d\times\mathbb S_+^d\), and
\begin{equation}\label{eq:bures-trace-bound}
 \left|\sqrt{\tr\Sigma_1}-\sqrt{\tr\Sigma_2}\right|
 \le\Bures(\Sigma_1,\Sigma_2).
\end{equation}
Consequently, for fixed \(\hat\Sigma\succeq0\) and \(\delta\ge0\),
the ball \(\{\Sigma\succeq0:\Bures^2(\Sigma,\hat\Sigma)\le\delta^2\}\)
is convex and compact. Every covariance in the ball satisfies
\(\tr\Sigma\le(\sqrt{\tr\hat\Sigma}+\delta)^2\).
\end{lemma}

\begin{proof}
Continuity follows from continuity of the matrix square root.
Representation~\eqref{eq:bures-block} makes the epigraph a projection
of a convex set, proving joint convexity.
The reverse triangle inequality applied to
\eqref{eq:bures-factor} proves \eqref{eq:bures-trace-bound}.
The trace bound makes the covariance ball bounded, and continuity
makes it closed.
\end{proof}

\begin{theorem}[Linear Maximization over a Bures Ball {\cite{shafieezadeh2018kalman}}]\label{thm:bures-linear-max}
Suppose \(\hat\Sigma\succ0\) and \(A\in\mathbb S_+^d\).
For \(\nu\ge0\), the problem
\begin{equation}\label{eq:bures-penalized}
 \sup_{\Sigma\succeq0}
 \{\tr(A\Sigma)-\nu\Bures^2(\Sigma,\hat\Sigma)\}
\end{equation}
has optimal value zero with maximizer \(\hat\Sigma\) when \(A=0\).
The maximizer is unique if \(\nu>0\), and every \(\Sigma\succeq0\)
is optimal if \(\nu=0\).
When \(A\ne0\), the optimal value is finite if and only if
\(\nu>\lambda_{\max}(A)\). In that case, the unique maximizer is
\begin{equation}\label{eq:bures-covariance-response}
 \Sigma_\nu:=\nu^2(\nu I_d-A)^{-1}\hat\Sigma(\nu I_d-A)^{-1},
\end{equation}
and the optimal value is
\(\nu^2\tr\bigl(\hat\Sigma(\nu I_d-A)^{-1}\bigr)-\nu\tr\hat\Sigma\).
Moreover,
\begin{equation}\label{eq:bures-response-radius}
 \Bures^2(\Sigma_\nu,\hat\Sigma)
 =\tr\bigl(\hat\Sigma A^2(\nu I_d-A)^{-2}\bigr),\qquad
 \Sigma_\nu\succeq\lambda_{\min}(\hat\Sigma)I_d.
\end{equation}
For \(\delta\ge0\), the problem
\[
 \max_{\substack{\Sigma\succeq0\\
                  \Bures^2(\Sigma,\hat\Sigma)\le\delta^2}}
       \tr(A\Sigma)
\]
has optimal value zero when \(A=0\), and every feasible covariance is
optimal. If \(\delta=0\), the sole feasible covariance is \(\hat\Sigma\),
with optimal value \(\tr(A\hat\Sigma)\).
When \(A\ne0\) and \(\delta>0\), the optimal value equals
\begin{equation}\label{eq:bures-linear-dual}
 \min_{\nu>\lambda_{\max}(A)}
 \left\{\nu(\delta^2-\tr\hat\Sigma)
       +\nu^2\tr\bigl(\hat\Sigma(\nu I_d-A)^{-1}\bigr)\right\}.
\end{equation}
There is a unique \(\nu_\delta>\lambda_{\max}(A)\) satisfying the
necessary and sufficient first-order optimality condition for
\eqref{eq:bures-linear-dual},
\begin{equation}\label{eq:bures-multiplier-root}
 \tr\bigl(\hat\Sigma A^2(\nu_\delta I_d-A)^{-2}\bigr)=\delta^2.
\end{equation}
The maximum is attained uniquely at \(\Sigma_{\nu_\delta}\), its covariance
budget is active, and \(\nu_\delta\) is the unique dual minimizer.
For every \(\Sigma\succeq0\),
\begin{equation}\label{eq:bures-support-bound}
 \tr(A\Sigma)\le\tr(A\Sigma_{\nu_\delta})
 +\nu_\delta\bigl(\Bures^2(\Sigma,\hat\Sigma)-\delta^2\bigr).
\end{equation}
\end{theorem}

\begin{proof}
The result follows from
\cite[Supplement, Lemmas~A.1--A.2 and Section~A.3]{shafieezadeh2018kalman}.
\end{proof}

\begin{remark}[Computation of the Multiplier]
Suppose \(A\ne0\) and \(\delta>0\), and write
\(A=\sum_{i=1}^d a_iv_iv_i^\top\) in an orthonormal eigenbasis.
For \(\nu>\lambda_{\max}(A)\), the objective in
\eqref{eq:bures-linear-dual} and its derivative are, respectively,
\[
 \nu\delta^2+\sum_{i=1}^d\frac{\nu a_i}{\nu-a_i}v_i^\top\hat\Sigma v_i,
 \qquad
 \delta^2-\sum_{i=1}^d\frac{a_i^2}{(\nu-a_i)^2}v_i^\top\hat\Sigma v_i.
\]
After computing the eigenbasis and the weights
\(v_i^\top\hat\Sigma v_i\), each evaluation costs \(O(d)\) operations.
The derivative increases strictly from \(-\infty\) to \(\delta^2\), so
\(\nu_\delta\) can be computed by bisection.
\end{remark}

\section{Proofs for Section~\ref{sec:regret-minimax}}\label{app:regret-proofs}

\subsection{Proof of Theorem~\ref{thm:odd}}\label{app:proof-odd}

\begin{proof}
Reflection \(w\mapsto2\hat\mu-w\) negates \(z\) and preserves the covariance,
so a feasible common stage law \(\mathbb P\) is mapped to a feasible law
\(\mathbb P^r\). Convexity of squared error gives
\[
 \E_{\mathbb P^{\otimes T}}\left[\sum_t
       \normM{a_t^{\mathrm{odd}}(h_t)-H_tz}{M_t}\right]
 \le\tfrac12\bigl(\Reg(\pi;\mathbb P)+\Reg(\pi;\mathbb P^r)\bigr)
 \le\Reg_{\mathrm{wc}}(\pi;\mathcal P).
\]
Reflection and averaging preserve causality and admissibility and taking the
supremum then proves the regret bound.
\end{proof}

\subsection{Proof of Theorem~\ref{thm:common-drro-reduction}}\label{app:proof-common-drro-reduction}

\begin{proof}
For a policy in \(\Pi_{\mathrm{lin}}\), set
\(\Lambda_t=\sum_{s<t}F_{ts}\), including \(\Lambda_0=0\).
The performance-difference lemma \eqref{eq:prediction} and independence of the disturbances give
\begin{equation}\label{eq:linear-regret-proof}
 \Reg(F;\mu,\Sigma)
 =\sum_{t=0}^{T-1}\normM{(\Lambda_t-H_t)z}{M_t}
 +\sum_{t=1}^{T-1}\sum_{s<t}
       \tr(M_tF_{ts}\Sigma F_{ts}^\top).
\end{equation}
The first sum in \eqref{eq:linear-regret-proof} is the mean contribution,
and the second sum is the covariance contribution.
For \(t\ge1\),
\[
 \sum_{s<t}F_{ts}^\top M_tF_{ts}
 -\frac1t\Lambda_t^\top M_t\Lambda_t
 =\sum_{s<t}\left(F_{ts}-\frac{\Lambda_t}{t}\right)^\top
 M_t\left(F_{ts}-\frac{\Lambda_t}{t}\right)\succeq0.
\]
Replacing each \(F_{ts}\) by \(\Lambda_t/t\) therefore leaves the mean
contribution unchanged and cannot increase regret under any feasible law.
It therefore suffices to minimize over policies \(\pi_\Lambda\) of the form
\begin{equation}\label{eq:reduced-policy-proof}
\begin{aligned}
 u_0&=K_0x_0+H_0\hat\mu,\\
 u_t&=K_tx_t+H_t\hat\mu+
       \Lambda_t(\bar w_{0:t-1}-\hat\mu),\qquad 1\le t<T.
\end{aligned}
\end{equation}
With \(F_{ts}=\Lambda_t/t\), their regret is
\begin{equation}\label{eq:reduced-regret-proof}
\begin{aligned}
 \Reg(F;\mu,\Sigma)
 &=\normM{H_0z}{M_0}
   +\sum_{t=1}^{T-1}\left[
       \normM{(\Lambda_t-H_t)z}{M_t}
       +\frac1t\tr(M_t\Lambda_t\Sigma\Lambda_t^\top)\right] =\mathcal L_T(\Lambda;zz^\top,\Sigma).
\end{aligned}
\end{equation}
Define
\[
 \mathcal B(\Lambda)
 :=H_0^\top M_0H_0+
 \sum_{t=1}^{T-1}(\Lambda_t-H_t)^\top M_t(\Lambda_t-H_t)\succeq0.
\]
For fixed \(\Sigma\), put
\(r=\delta^2-\Bures^2(\Sigma,\hat\Sigma)\ge0\).
Then
\begin{equation}\label{eq:quadratic-mean-relaxation}
 \max_{\|z\|^2\le r}z^\top\mathcal B(\Lambda)z
 =r\lambda_{\max}(\mathcal B(\Lambda))
 =\max_{\substack{Z\succeq0\\\tr Z\le r}}
       \tr(\mathcal B(\Lambda)Z).
\end{equation}
To see the second equality, first note that
\(\tr(\mathcal B(\Lambda)Z)
\le\lambda_{\max}(\mathcal B(\Lambda))\tr Z
\le r\lambda_{\max}(\mathcal B(\Lambda))\)
for every feasible \(Z\), giving the upper bound on the matrix maximum.
For the reverse inequality, choose a unit eigenvector \(v\) corresponding
to the largest eigenvalue of \(\mathcal B(\Lambda)\).
The matrix \(Z=rvv^\top\) is feasible and attains the bound.
Using \eqref{eq:quadratic-mean-relaxation} in \eqref{eq:reduced-regret-proof}, the minimax regret can be written as
\[
 \min_{\pi\in\Pi_{\mathrm{lin}}}\Reg_{\mathrm{wc}}(\pi;\mathcal P)
 =\min_\Lambda\max_{(Z,\Sigma)\in\mathcal U_\delta^{\mathrm{lift}}}
       \mathcal L_T(\Lambda;Z,\Sigma).
\]
The set \(\mathcal U_\delta^{\mathrm{lift}}\) is closed and convex because
\(\Bures^2(\cdot,\hat\Sigma)\) is continuous and convex by
Lemma~\ref{lem:bures-geometry}.
It satisfies
\[
 \mathcal U_\delta^{\mathrm{lift}}
 \subseteq
 \{Z\in\mathbb S_+^d:\tr Z\le\delta^2\}
 \times
 \{\Sigma\in\mathbb S_+^d:\Bures^2(\Sigma,\hat\Sigma)\le\delta^2\}.
\]
The first factor is closed and bounded, since
\(\|Z\|_{\mathrm F}\le\tr Z\le\delta^2\) for every matrix in that factor.
The second factor is compact by Lemma~\ref{lem:bures-geometry}.
Hence \(\mathcal U_\delta^{\mathrm{lift}}\) is a closed subset of a compact
product and is compact.
The loss \(\mathcal L_T\) is continuous, convex in \(\Lambda\),
and affine in \((Z,\Sigma)\), so Sion's minimax theorem
\cite[p.~174]{sion1958} gives
\begin{equation}\label{eq:sion-minimax}
 \inf_\Lambda\sup_{(Z,\Sigma)\in\mathcal U_\delta^{\mathrm{lift}}}
       \mathcal L_T(\Lambda;Z,\Sigma)
 =\sup_{(Z,\Sigma)\in\mathcal U_\delta^{\mathrm{lift}}}\inf_\Lambda
       \mathcal L_T(\Lambda;Z,\Sigma).
\end{equation}
For fixed \((Z,\Sigma)\in\mathcal U_\delta^{\mathrm{lift}}\),
the first-order condition for minimization over \(\Lambda_t\) on the
right-hand side of \eqref{eq:sion-minimax} is
\begin{equation}\label{eq:fixed-moment-first-order}
 2M_t\left[(\Lambda_t-H_t)Z+\frac1t\Lambda_t\Sigma\right]=0.
\end{equation}
Since \(M_t\succ0\) this condition becomes
\(
 \Lambda_t(Z+\Sigma/t)=H_tZ.
\)
Since \(\ker(Z+\Sigma/t)\subseteq\ker Z\), the equation admits the
solution \(H_tZ(Z+\Sigma/t)^\dagger\).
Each stage loss is a convex quadratic, so the coefficients
\begin{equation}\label{eq:fixed-moment-response}
 \Lambda_t=H_tZ(Z+\Sigma/t)^\dagger,\qquad 1\le t<T,
\end{equation}
give a global minimizer of the inner problem on the right-hand side of
\eqref{eq:sion-minimax}. Substitution into \(\mathcal L_T\) gives
\(\min_\Lambda\mathcal L_T(\Lambda;Z,\Sigma)=\mathcal F_T(Z,\Sigma)\)
with \(\mathcal F_T\) as in
\eqref{eq:common-drro-concave-objective}.
Consequently, \eqref{eq:sion-minimax} becomes
\begin{equation}\label{eq:sion-minimax-value}
 \inf_\Lambda\sup_{(Z,\Sigma)\in\mathcal U_\delta^{\mathrm{lift}}}
       \mathcal L_T(\Lambda;Z,\Sigma)
 =\sup_{(Z,\Sigma)\in\mathcal U_\delta^{\mathrm{lift}}}\inf_\Lambda
       \mathcal L_T(\Lambda;Z,\Sigma)
 =\sup_{(Z,\Sigma)\in\mathcal U_\delta^{\mathrm{lift}}}
       \mathcal F_T(Z,\Sigma).
\end{equation}

We now show that all maximizations over \(\Sigma\) in \eqref{eq:sion-minimax-value}
can be restricted to \(\Sigma\succeq\underline\sigma I_d\) without changing their values.
It suffices to establish this for the left-hand side. Applying Sion's theorem
to the restricted moment set which remains convex and compact then yields the same conclusion for the remaining maximizations.
Fix \(\Lambda\) and \(Z\succeq0\) with \(\tr Z\le\delta^2\).
The covariance enters \(\mathcal L_T\) only through \(\tr(W\Sigma)\), where
\(
 W:=\sum_{t=1}^{T-1}\frac1t\Lambda_t^\top M_t\Lambda_t\succeq0.
\)
For fixed \(\Lambda\) and \(Z\), the covariance maximization is therefore
\(
 \max_{\Sigma\succeq0}
 \left\{\tr(W\Sigma):
 \Bures^2(\Sigma,\hat\Sigma)\le\delta^2-\tr Z\right\}.
\)
If \(W=0\), the nominal covariance \(\hat\Sigma\) is a maximizer.
If \(\tr Z=\delta^2\), it is the only feasible covariance.
In either case, the covariance maximization admits a solution satisfying
\(\Sigma\succeq\underline\sigma I_d\).
Otherwise, \(W\ne0\) and the covariance budget is positive, so
Theorem~\ref{thm:bures-linear-max} applies directly
and gives a maximizing covariance satisfying the same bound.
Thus, imposing \(\Sigma\succeq\underline\sigma I_d\) leaves the maximum
of \(\mathcal L_T(\Lambda;\cdot)\) over
\(\mathcal U_\delta^{\mathrm{lift}}\) unchanged for every \(\Lambda\).
Under this restriction, \(Z+\Sigma/t\succ0\), so the minimizing response
\eqref{eq:fixed-moment-response} is unique.

To prove minimax optimality of the response \eqref{eq:fixed-moment-response},
we first establish attainment of both the infimum over \(\Lambda\) on the left-hand side
of \eqref{eq:sion-minimax-value} and the supremum over \((Z,\Sigma)\) on its right-hand side.
The covariance bound \(\Sigma\succeq\underline\sigma I_d\) makes the response
\eqref{eq:fixed-moment-response} to a maximizing moment pair unique, which will allow us to
identify that response with a minimax optimizer.
The function
\(\Lambda\mapsto\sup_{(Z,\Sigma)\in\mathcal U_\delta^{\mathrm{lift}}}
\mathcal L_T(\Lambda;Z,\Sigma)\)
minimized on the left-hand side of \eqref{eq:sion-minimax-value} is lower
semicontinuous as a supremum of continuous functions.
Since \((0,\hat\Sigma)\in\mathcal U_\delta^{\mathrm{lift}}\),
\[
 \sup_{(Z,\Sigma)\in\mathcal U_\delta^{\mathrm{lift}}}
       \mathcal L_T(\Lambda;Z,\Sigma)
 \ge\mathcal L_T(\Lambda;0,\hat\Sigma)
 =\sum_{t=1}^{T-1}\frac1t
       \tr(M_t\Lambda_t\hat\Sigma\Lambda_t^\top).
\]
The quadratic \(\mathcal L_T(\Lambda;0,\hat\Sigma)\) is coercive in
\(\Lambda\) because \(M_t\succ0\) and \(\hat\Sigma\succ0\).
The function minimized on the left-hand side of
\eqref{eq:sion-minimax-value} therefore has compact sublevel sets and
attains its infimum.

As the infimum of continuous affine functions of \((Z,\Sigma)\),
\(\mathcal F_T\) is concave and upper semicontinuous.
It therefore attains its maximum on the nonempty compact subset of
\(\mathcal U_\delta^{\mathrm{lift}}\) satisfying
\(\Sigma\succeq\underline\sigma I_d\).
Since the covariance restriction leaves the optimal value unchanged,
choose a maximizing pair \((Z_*,\Sigma_*)\) with
\(\Sigma_*\succeq\underline\sigma I_d\).
Because \(\Sigma_*\succ0\), the first-order condition
\eqref{eq:fixed-moment-first-order} has the unique solution \(\Lambda^*\)
given by \eqref{eq:fixed-moment-response} at \((Z_*,\Sigma_*)\).

Now let \(\bar\Lambda\) attain the infimum over \(\Lambda\) on the left-hand
side of \eqref{eq:sion-minimax-value}. Then
\[
 \mathcal F_T(Z_*,\Sigma_*)
 =\min_\Lambda\mathcal L_T(\Lambda;Z_*,\Sigma_*)
 \le\mathcal L_T(\bar\Lambda;Z_*,\Sigma_*)
 \le\max_{(Z,\Sigma)\in\mathcal U_\delta^{\mathrm{lift}}}
       \mathcal L_T(\bar\Lambda;Z,\Sigma)
 =\mathcal F_T(Z_*,\Sigma_*).
\]
All inequalities are equalities, so \(\bar\Lambda\) minimizes
\(\mathcal L_T(\cdot;Z_*,\Sigma_*)\).
Uniqueness of the minimizer gives \(\bar\Lambda=\Lambda^*\).
Since \(\bar\Lambda\) was an arbitrary minimax optimizer, \(\Lambda^*\)
is the unique minimax-optimal choice of coefficients.
\end{proof}

\subsection{Proof of Theorem~\ref{thm:common-drro-sdp}}\label{app:proof-common-drro-sdp}

\begin{proof}
The semidefinite representation \eqref{eq:bures-block} shows that the
covariance block and trace inequality in \eqref{eq:common-drro-sdp}
represent the lifted Gelbrich set \(\mathcal U_\delta^{\mathrm{lift}}\).
Theorem~\ref{thm:common-drro-reduction} permits the additional covariance
lower bound $\Sigma\succeq\underline\sigma I_d$. Since \(Z+\Sigma/t\succ0\),
a Schur complement argument shows that the last constraint in
\eqref{eq:common-drro-sdp} is equivalent to
\[
 X_t\preceq Z-Z(Z+\Sigma/t)^{-1}Z,\qquad1\le t<T.
\]
Since \(H_t^\top M_tH_t\succeq0\), replacing each \(X_t\) by its upper
bound preserves feasibility and cannot decrease the objective.
For fixed \((Z,\Sigma)\), the maximum over the matrices \(X_t\) is
therefore attained at equality, yielding \(\mathcal F_T(Z,\Sigma)\).
The maximizing moment pair from
Theorem~\ref{thm:common-drro-reduction} therefore extends to an optimal SDP
solution.
\end{proof}

\subsection{Proof of Counterexample~\ref{thm:drro-example}}\label{app:proof-drro-example}

\begin{proof}
Fix a feasible common stage law \(\mathbb P\) with mean \(\mu\) and
standard deviation \(\sigma\).
Since \(x_4=u_3+w_3\), setting \(u_0,u_1,u_2\) to zero while keeping the
same final decision \(u_3(w_0,w_1,w_2)\) leaves the terminal state unchanged
and removes their squared costs.
For the fixed law, the optimal final control is \(u_3^*=-\mu/2\), giving
\(J^*(\mathbb P)=\sigma^2+\mu^2/2\).
Completing the square in \(u_3\) in the regret gives
\begin{equation}\label{eq:mean-estimation}
 \Reg(\pi;\mathbb P)=2\E(u_3+\mu/2)^2
 =\frac{1}{2}\E\bigl(d(w_0,w_1,w_2)-\mu\bigr)^2
\end{equation}
where \(d(w_0,w_1,w_2)=-2u_3(w_0,w_1,w_2)\) is the mean estimator.
Thus minimizing worst-case regret is equivalent to estimating the unknown
mean \(\mu\) from three i.i.d. observations under worst-case squared error and the
estimation risk is twice control regret.

By the row-sum reduction in the proof of
Theorem~\ref{thm:common-drro-reduction}, it suffices within the linear residual
class to take \(u_3=\alpha\bar w_{0:2}\) for some tunable parameter $\alpha$, corresponding to the estimator
\(d=-2\alpha\bar w_{0:2}\).
Its squared bias is \((2\alpha+1)^2\mu^2\), and its variance is
\(4\alpha^2\sigma^2/3\). Hence \eqref{eq:mean-estimation} gives
\begin{equation}\label{eq:linear-regret}
 \Reg(\pi;\mathbb P)
 =2\mu^2\left(\alpha+\frac{1}{2}\right)^2
      +\frac{2\sigma^2}{3}\alpha^2.
\end{equation}
The ambiguity budget \(\mu^2+(\sigma-1)^2\le1\) implies
\(\mu^2\le2\sigma-\sigma^2\) and \(\sigma\in[0,2]\).
Since \eqref{eq:linear-regret} is nondecreasing in \(\mu^2\), its maximum
over \(\mu\), for fixed \((\alpha,\sigma)\), is attained at the boundary
\(\mu=\pm\sqrt{2\sigma-\sigma^2}\). Thus the affine minimax problem reduces to
\begin{equation}\label{eq:linear-minimax}
 \min_{\alpha\in\R}\max_{\sigma\in[0,2]}
 \left\{2\left(\alpha+\frac12\right)^2(2\sigma-\sigma^2)
       +\frac{2\sigma^2}{3}\alpha^2\right\}.
\end{equation}
Setting the derivatives of the objective in \eqref{eq:linear-minimax}
with respect to \(\alpha\) and \(\sigma\) to zero, for \(0<\sigma<2\), gives
\[
\begin{aligned}
 \left(\alpha+\frac12\right)(2-\sigma)+\frac{\alpha\sigma}{3}&=0,\quad \left(\alpha+\frac12\right)^2(1-\sigma)+\frac{\alpha^2\sigma}{3}&=0.
\end{aligned}
\]
These equations imply \(\sigma=1-2\alpha\) and
\((4\alpha+1)(2\alpha+3)=0\). The only solution with \(0<\sigma<2\) is
\(\alpha^\ast=-1/4\), \(\sigma^\ast=3/2\), giving
\((\mu^\ast)^2=3/4\).
To verify that the candidate is a global saddle point, let
\(\mathbb P^\ast\) have mean \(\mu^\ast=\sqrt{3}/2\) and standard
deviation \(\sigma^\ast\). For fixed \((\mu^\ast,\sigma^\ast)\),
\eqref{eq:linear-regret} is strictly convex in \(\alpha\), so the
stationary point \(\alpha^\ast\) is its global minimizer.
Let \(\pi^\ast\) denote the corresponding policy, whose mean estimator is
\(d^\ast=\bar w_{0:2}/2\). Thus
\begin{equation}\label{eq:linear-fixed-law-minimum}
 \Reg(\pi^\ast;\mathbb P^\ast)
 =\min_{\pi\in\Pi_{\mathrm{lin}}}\Reg(\pi;\mathbb P^\ast)
 =\frac{3}{16}.
\end{equation}
Conversely, for fixed \(\alpha^\ast\), the objective in
\eqref{eq:linear-minimax} is \(\sigma/4-\sigma^2/12\), which is strictly
concave in \(\sigma\). Thus the stationary point \(\sigma^\ast\) is its
global maximizer on \([0,2]\).
Consequently,
\begin{equation}\label{eq:linear-fixed-policy-maximum}
 \Reg(\pi^\ast;\mathbb P^\ast)
 =\max_{\mathbb P\in\mathcal P}
       \Reg(\pi^\ast;\mathbb P)=\frac{3}{16}.
\end{equation}
Combining \eqref{eq:linear-fixed-law-minimum} and
\eqref{eq:linear-fixed-policy-maximum} gives, for every
\(\pi\in\Pi_{\mathrm{lin}}\),
\[
 \max_{\mathbb P\in\mathcal P}
       \Reg(\pi;\mathbb P)
 \ge\Reg(\pi;\mathbb P^\ast)
 \ge\Reg(\pi^\ast;\mathbb P^\ast)
 =\max_{\mathbb P\in\mathcal P}
       \Reg(\pi^\ast;\mathbb P).
\]
Thus \(\pi^\ast\) is minimax over \(\Pi_{\mathrm{lin}}\).

The nonlinear policy \eqref{eq:drro-cubic-policy} corresponds to the estimator
\(
 d(w_0,w_1,w_2)=\frac{\bar w_{0:2}}{2}-\frac{w_0w_1w_2}{48}.
\)
It adds an odd cubic correction to the optimal affine estimator.
Independence and finite second moments imply
\(\E(w_0w_1w_2)^2=(\mu^2+\sigma^2)^3<\infty\), so the estimator and policy
are admissible. Expanding the squared error in \eqref{eq:mean-estimation}
gives, under every feasible law,
\begin{equation}\label{eq:drro-risk}
 \Reg(\pi;\mathbb P)
 =\frac{\mu^2}{8}+\frac{\sigma^2}{24}
 +\frac{\mu^4-\mu^2\sigma^2}{96}
 +\frac{(\mu^2+\sigma^2)^3}{4608}.
\end{equation}
Fix \(\sigma\in[0,2]\). The ambiguity budget
\(\mu^2+(\sigma-1)^2\le1\) gives
\(-\sqrt{2\sigma-\sigma^2}\le\mu\le\sqrt{2\sigma-\sigma^2}\).
The right-hand side of \eqref{eq:drro-risk} is even in \(\mu\), so we may
restrict to \(0\le\mu\le\sqrt{2\sigma-\sigma^2}\).
For \(\mu\ge0\), differentiating with respect to \(\mu\) gives
\(
 \mu\left(\frac{1}{4}+\frac{\mu^2}{24}-\frac{\sigma^2}{48}
       +\frac{(\mu^2+\sigma^2)^2}{768}\right)\ge\frac{\mu}{6},
\)
since \(\sigma^2\le4\). Thus the maximum for fixed \(\sigma\) is attained
at \(\mu=\pm\sqrt{2\sigma-\sigma^2}\). Substitution in
\eqref{eq:drro-risk} gives \( \Reg(\pi;\mathbb P)=g(\sigma)/2\).
Here \(g(s)=s/2-s^2/12-35s^3/288+s^4/24\).
The polynomial identity
\[
 864\left(\frac{3}{8}-g(s)\right)
 =9+(2s-3)^2\bigl[8(s-2)^2+3\bigr]+s(2-s)(68s^2-193s+138)
\]
gives \(g(s)\le35/96\) on \([0,2]\): the quadratic
\(68s^2-193s+138\) is positive for every real \(s\), since its
leading coefficient is positive and its discriminant is \(-287\).
All terms after the constant are therefore nonnegative on \([0,2]\).
It follows that the nonlinear policy has worst-case regret at most
\(35/192<3/16\).
\end{proof}

\subsection{Proof of Theorem~\ref{thm:wc-regret-laws}}\label{app:proof-wc-regret-laws}

\begin{proof}
Fix a law with moments \((\mu,\Sigma)\in\mathcal U_\delta\).
The prediction error in \eqref{eq:prediction} has mean
\(g_t+(\Lambda_t-H_t)z\) and covariance
\(\sum_{s<t}F_{ts}\Sigma F_{ts}^\top\).
Independence and \eqref{eq:wc-regret-coefficients} therefore give
\eqref{eq:wc-fixed-regret}.
Every feasible moment pair is realized by a Gaussian law in
\(\mathcal P\). Thus worst-case regret is the maximum of
\eqref{eq:wc-fixed-regret} over \(\mathcal U_\delta\).
If \(\mathcal A=\mathcal B=0\), positive definiteness of \(M_t\) forces
\(F_{ts}=0\) and \(H_t=0\), so \(c=0\) and regret is constant.
Assume below that \(\mathcal A\ne0\) or \(\mathcal B\ne0\).

Using the representation \eqref{eq:bures-factor} of the Bures distance, the maximization of \eqref{eq:wc-fixed-regret}
over \(\mathcal U_\delta\) admits the equivalent reformulation
\begin{equation}\label{eq:wc-factor-primal}
\begin{aligned}
 \max_{z,Y}\quad&
 \kappa+2c^\top z+z^\top\mathcal Bz+\tr(Y^\top\mathcal AY)\\
 \text{s.t.}\quad&
 \|z\|^2+\|Y-\hat\Sigma^{1/2}\|_{\mathrm F}^2\le\delta^2.
\end{aligned}
\end{equation}
The feasible ball in \eqref{eq:wc-factor-primal} is compact, so the
maximum is attained. It has the strictly feasible point
\(z=0\), \(Y=\hat\Sigma^{1/2}\). Strong duality for a quadratic
problem with one quadratic constraint \cite[Appendix~B.1]{boyd2004}
therefore gives an attained scalar dual with a multiplier \(\gamma\ge0\)
for the ball constraint.
For \(\gamma\ge0\), the Lagrangian is
\[
\begin{aligned}
 \mathscr L(z,Y;\gamma)
 &=\kappa+2c^\top z+z^\top\mathcal Bz+\tr(Y^\top\mathcal AY)
 +\gamma\bigl(\delta^2-\|z\|^2-\|Y-\hat\Sigma^{1/2}\|_{\mathrm F}^2\bigr)\\
 &=\kappa+\gamma(\delta^2-\tr\hat\Sigma)
 +2c^\top z-z^\top(\gamma I_d-\mathcal B)z\\
 &\quad+\tr\!\bigl(Y^\top(\mathcal A-\gamma I_d)Y\bigr)
 +2\gamma\tr(Y^\top\hat\Sigma^{1/2}).
\end{aligned}
\]
Maximizing the Lagrangian therefore separates into maximizations over
\(z\) and \(Y\).
Because \(\mathcal A,\mathcal B\succeq0\) and at least one is nonzero,
the supremum over \(z,Y\) is infinite at \(\gamma=0\).
Thus the dual objective can be finite only for \(\gamma>0\).

The mean-dependent term is
\(2c^\top z-z^\top(\gamma I_d-\mathcal B)z\).
Its supremum is finite exactly when \(\gamma I_d\succeq\mathcal B\)
and \(c\in\operatorname{range}(\gamma I_d-\mathcal B)\).
If \(\gamma I_d-\mathcal B\) has a negative eigenvalue, choose a unit
eigenvector \(e\) corresponding to that eigenvalue. Taking \(z=re\)
gives the mean term
\[
 2r c^\top e-r^2e^\top(\gamma I_d-\mathcal B)e
 \longrightarrow+\infty\qquad(r\to+\infty).
\]
If \(\gamma I_d-\mathcal B\succeq0\) but the range condition fails,
the range and kernel of \(\gamma I_d-\mathcal B\) are orthogonal
complements, so there is a vector \(e\in\ker(\gamma I_d-\mathcal B)\) with
\(c^\top e\ne0\). Choose its sign so that \(c^\top e>0\).
Taking \(z=re\) makes the quadratic term vanish and gives the mean term
\(2r c^\top e\to+\infty\) as \(r\to+\infty\).
When the supremum is finite, completing the square writes the mean term as
\[
 c^\top(\gamma I_d-\mathcal B)^\dagger c
 -(z-z_\gamma)^\top(\gamma I_d-\mathcal B)(z-z_\gamma),
\]
where \(z_\gamma\) is given by \eqref{eq:wc-moment-maps}.
Its maximizers are therefore exactly \(z=z_\gamma+v\) with
\(v\in\ker(\gamma I_d-\mathcal B)\).

The factor-dependent term is
\(
 \tr\!\bigl(Y^\top(\mathcal A-\gamma I_d)Y\bigr)
             +2\gamma\tr(Y^\top\hat\Sigma^{1/2}).
\)
If \(\gamma I_d-\mathcal A\) is not positive definite, choose a unit
eigenvector \(e\) with eigenvalue \(\lambda\le0\).
Taking \(Y=r ee^\top\) gives the factor term
\[
 -\lambda r^2+2\gamma r e^\top\hat\Sigma^{1/2}e
 \longrightarrow+\infty\qquad(r\to+\infty).
\]
For \(\lambda<0\), the divergence is quadratic. For \(\lambda=0\),
it is linear because \(\gamma>0\) and \(\hat\Sigma^{1/2}\succ0\).
Thus finiteness requires \(\gamma I_d\succ\mathcal A\).

For \(\gamma I_d\succ\mathcal A\), set
\(Y_\gamma=\gamma(\gamma I_d-\mathcal A)^{-1}\hat\Sigma^{1/2}\).
Completing the square writes the factor term as
\[
 \gamma^2\tr\!\bigl((\gamma I_d-\mathcal A)^{-1}\hat\Sigma\bigr)
 -\bigl\|(\gamma I_d-\mathcal A)^{1/2}(Y-Y_\gamma)\bigr\|_{\mathrm F}^2.
\]
The unique maximizing factor is \(Y_\gamma\), and
\(Y_\gamma Y_\gamma^\top=\Sigma_\gamma\) from
\eqref{eq:wc-moment-maps}.
Adding the two suprema and the constant term gives
\eqref{eq:wc-dual-domain}--\eqref{eq:wc-dual-objective} and proves
\eqref{eq:wc-scalar-dual}.

The factor \(Y_\gamma\) also minimizes the distance to
\(\hat\Sigma^{1/2}\) among factors of \(\Sigma_\gamma\).
Otherwise a closer factor of the same covariance would strictly improve
the penalized covariance objective, contradicting maximality of
\(Y_\gamma\), since \(\gamma>0\). Hence
\begin{equation}\label{eq:wc-factor-expenditure}
 \|Y_\gamma-\hat\Sigma^{1/2}\|_{\mathrm F}^2
 =\Bures^2(\Sigma_\gamma,\hat\Sigma).
\end{equation}

Finally, fix a minimizer \(\gamma_*\).
A feasible pair \((z,Y)\) in \eqref{eq:wc-factor-primal} attains the dual
value if and only if it maximizes both Lagrangian terms and satisfies
complementary slackness. Since \(\gamma_*>0\), complementary slackness
is equivalent to equality in the ball constraint.
Thus \(Y=Y_{\gamma_*}\) and \(z=z_{\gamma_*}+v\) with
\(v\in\ker(\gamma_*I_d-\mathcal B)\).
The vectors \(z_{\gamma_*}\) and \(v\) are orthogonal, so
\eqref{eq:wc-factor-expenditure} turns budget exhaustion into precisely
the norm condition in \eqref{eq:wc-mean-recovery}.
The construction above yields worst-case moment pairs for a fixed dual
minimizer \(\gamma_*\). By strong duality, every worst-case moment pair
has a minimizing-factor representation that maximizes the Lagrangian and
satisfies complementary slackness for every dual minimizer.
Hence the construction characterizes all worst-case moment pairs.
\end{proof}

\section{Proofs for Section~\ref{sec:asymptotic-regret}}\label{app:asymptotic-proofs}

\subsection{Sufficient Conditions for Assumptions~\ref{ass:asymptotic-weight-convergence} and~\ref{ass:uniform-control-weight-lower-bound}}\label{app:proof-asymptotic-weight-convergence}

For the dynamics \(x_{t+1}=Ax_t+Bu_t\), the pair \((A,B)\) is
controllable if any initial state can be steered to any target state by a
finite sequence of controls. The pair \((Q^{1/2},A)\) is observable if
the initial state can be uniquely recovered from a finite sequence of
outputs \(y_t=Q^{1/2}x_t\) and the known controls.
Equivalently, controllability and observability are characterized by
\(\sum_{j=0}^{n-1}A^jBB^\top(A^\top)^j\succ0\) and
\(\sum_{j=0}^{n-1}(A^\top)^jQA^j\succ0\), respectively
\cite[Section~3]{hager1976}.

\begin{lemma}[Sufficient Conditions for the Weight Assumptions]\label{lem:weight-assumptions}
Consider time-invariant data \(A_t=A\), \(B_t=B\), \(\Xi_t=\Xi\),
\(Q_t=Q\), \(D_t=D\), and \(R_t=R\succ0\), with a fixed terminal
matrix \(Q_T\succeq0\). Set \(\widetilde A:=A-BR^{-1}D^\top\) and
\(\widetilde Q:=Q-DR^{-1}D^\top\).
If \(\widetilde Q\succeq0\), \((\widetilde A,B)\) is stabilizable,
and \((\widetilde Q^{1/2},\widetilde A)\) is detectable, then there
exist \(W_\infty\succeq0\), \(C_W<\infty\), and \(q\in(0,1)\),
independent of \(t,T\), such that
\(\|W_{t,T}-W_\infty\|_{\mathrm{op}}\le C_Wq^{T-1-t}\) and
\(M_{t,T}\succeq R\succ0\) for \(0\le t<T\).
\end{lemma}

\begin{proof}
The change of control \(v_t:=u_t+R^{-1}D^\top x_t\) gives
\(x_t^\top Qx_t+2x_t^\top Du_t+u_t^\top Ru_t
=x_t^\top\widetilde Qx_t+v_t^\top Rv_t\),
with dynamics \(x_{t+1}=\widetilde A x_t+Bv_t+\Xi w_t\).
The transformation is a bijection between admissible policies that
preserves the state trajectories and costs. Hence the value functions,
and therefore \(S_{t,T}\), coincide in the original and transformed
problems.
Since the transformed running and terminal costs are nonnegative, the
value function is nonnegative for every state. Its quadratic coefficient
therefore satisfies \(S_{t,T}\succeq0\) for \(0\le t\le T\).
Writing \(\widetilde K_{t,T}\) for the state-feedback gain of the
transformed problem, we have
\(\widetilde K_{t,T}=K_{t,T}+R^{-1}D^\top\) and
\(\widetilde A+B\widetilde K_{t,T}=A+BK_{t,T}\).
Applying \cite[Theorem~5]{hager1976} to the transformed Riccati recursion
gives the unique positive semidefinite solution \(S_\infty\) of the
algebraic Riccati equation
\(S_\infty=\widetilde Q+\widetilde A^\top S_\infty\widetilde A
-\widetilde A^\top S_\infty B(R+B^\top S_\infty B)^{-1}
B^\top S_\infty\widetilde A\).
The theorem also gives constants \(C_S<\infty\),
\(q_S\in(0,1)\), independent of \(t,T\), such that
\begin{equation}\label{eq:weight-riccati-convergence}
 \|S_{t,T}-S_\infty\|_{\mathrm{op}}
 \le C_Sq_S^{T-t},\qquad 0\le t\le T.
\end{equation}
Since \(S_{t+1,T}\succeq0\), \eqref{eq:common-lqr-gains} gives
\(M_{t,T}=R+B^\top S_{t+1,T}B\succeq R\), so
Assumption~\ref{ass:uniform-control-weight-lower-bound} holds with
\(\underline m=\lambda_{\min}(R)>0\).
The gain formulas \eqref{eq:common-lqr-gains} and \(M_{t,T}\succeq R\)
give limits \(K_\infty,M_\infty\) and a constant \(C<\infty\),
independent of \(t,T\), satisfying
\begin{equation}\label{eq:weight-gain-convergence}
 \|K_{t,T}-K_\infty\|_{\mathrm{op}}
 +\|M_{t,T}-M_\infty\|_{\mathrm{op}}
 \le Cq_S^{T-1-t},\qquad 0\le t<T.
\end{equation}
The limiting closed-loop matrix
\(\widetilde A+B\widetilde K_\infty=A+BK_\infty\) is Schur stable by
the same theorem. In particular, \(I_n-(A+BK_\infty)^\top\) is
invertible, so there is a unique matrix \(P_\infty\) satisfying
\begin{equation}\label{eq:weight-feedforward-limit}
 P_\infty=(A+BK_\infty)^\top(S_\infty\Xi+P_\infty).
\end{equation}

Subtracting \eqref{eq:weight-feedforward-limit} from the recursion for
\(P_{t,T}\) in \eqref{eq:common-bellman-coefficients} gives
\begin{equation}\label{eq:weight-feedforward-error}
 P_{t,T}-P_\infty
 =(A+BK_{t,T})^\top(P_{t+1,T}-P_\infty)+E_{t,T},
\end{equation}
where
\(E_{t,T}:=(A+BK_{t,T})^\top(S_{t+1,T}-S_\infty)\Xi
+(K_{t,T}-K_\infty)^\top B^\top(S_\infty\Xi+P_\infty)\).
The bound \eqref{eq:weight-gain-convergence} makes
\(A+BK_{t,T}\) uniformly bounded in operator norm. Consequently,
\eqref{eq:weight-riccati-convergence}--\eqref{eq:weight-gain-convergence}
give \(\|E_{t,T}\|_{\mathrm F}\le Cq_S^{T-1-t}\) for \(0\le t<T\).

To iterate \eqref{eq:weight-feedforward-error}, we use a norm in which
left multiplication by \((A+BK_\infty)^\top\) contracts errors.
Schur stability does not imply \(\|A+BK_\infty\|_{\mathrm{op}}<1\).
The discrete-time Lyapunov theorem, applied to
\((A+BK_\infty)^\top\), gives \(G\succ0\) satisfying
\((A+BK_\infty)G(A+BK_\infty)^\top=G-I_n\)
\cite[Theorem~1]{lessard2022lyapunov}.
In particular, \(G\succeq I_n\).
For \(U\in\R^{n\times d}\), define
\(\|U\|_*:=\sqrt{\tr(U^\top GU)}\).
This norm satisfies \(\|U\|_{\mathrm F}^2\le\|U\|_*^2
\le\lambda_{\max}(G)\|U\|_{\mathrm F}^2\).
Set \(r_\infty:=\sqrt{1-\lambda_{\max}(G)^{-1}}\in[0,1)\).
The Lyapunov identity gives
\begin{equation}\label{eq:weight-limit-contraction}
\begin{aligned}
 \|(A+BK_\infty)^\top U\|_*^2 =\tr\!\left[U^\top(A+BK_\infty)G(A+BK_\infty)^\top U\right]=\|U\|_*^2-\|U\|_{\mathrm F}^2
 \le r_\infty^2\|U\|_*^2.
\end{aligned}
\end{equation}
For every \(U\in\R^{n\times d}\), the triangle inequality and
\eqref{eq:weight-limit-contraction} give
\begin{equation}\label{eq:weight-finite-contraction}
\begin{aligned}
 \|(A+BK_{t,T})^\top U\|_*
 &\le\|(A+BK_\infty)^\top U\|_*
 +\|(K_{t,T}-K_\infty)^\top B^\top U\|_*\\
 &\le r_\infty\|U\|_*
 +\sqrt{\lambda_{\max}(G)}
 \|(K_{t,T}-K_\infty)^\top B^\top U\|_{\mathrm F}\\
 &\le r_\infty\|U\|_*
 +\sqrt{\lambda_{\max}(G)}\|K_{t,T}-K_\infty\|_{\mathrm{op}}
 \|B\|_{\mathrm{op}}\|U\|_{\mathrm F}\\
 &\le\left(r_\infty+\sqrt{\lambda_{\max}(G)}
 \|B\|_{\mathrm{op}}\|K_{t,T}-K_\infty\|_{\mathrm{op}}\right)\|U\|_*.
\end{aligned}
\end{equation}
Choose \(r\in(r_\infty,1)\).
By \eqref{eq:weight-gain-convergence}, an integer \(k_0\ge1\) can be
chosen so that
\(\sqrt{\lambda_{\max}(G)}\|B\|_{\mathrm{op}}
\|K_{t,T}-K_\infty\|_{\mathrm{op}}\le r-r_\infty\)
whenever \(T-t\ge k_0\). Equation~\eqref{eq:weight-finite-contraction}
then gives
\(\|(A+BK_{t,T})^\top U\|_*\le r\|U\|_*\) for every \(U\) whenever \(T-t\ge k_0\). For the additive error,
\(\|E_{t,T}\|_*\le\sqrt{\lambda_{\max}(G)}\|E_{t,T}\|_{\mathrm F}
\le Cq_S^{T-1-t}\).

Applying these two bounds to \eqref{eq:weight-feedforward-error} gives
\[
 \|P_{t,T}-P_\infty\|_*
 \le r\|P_{t+1,T}-P_\infty\|_*+Cq_S^{T-1-t},
 \qquad T-t\ge k_0.
\]
We apply this inequality repeatedly only up to stage \(T-k_0\), so
every step uses the contraction bound. For \(T\ge k_0\) and
\(0\le t\le T-k_0\), successive substitution gives
\begin{equation}\label{eq:weight-feedforward-iteration}
 \|P_{t,T}-P_\infty\|_*
 \le r^{T-k_0-t}\|P_{T-k_0,T}-P_\infty\|_*
 +C\sum_{s=t}^{T-k_0-1}r^{s-t}q_S^{T-1-s}.
\end{equation}
It remains to bound the errors within \(k_0\) steps of the terminal
stage. The backward recursions start from the same fixed terminal
matrices \(S_{T,T}=Q_T\) and \(P_{T,T}=0\) for every horizon and use
time-invariant data. Thus their values after the same number of
backward steps coincide. In particular,
\(P_{t,T}=P_{k_0-(T-t),k_0}\) whenever \(0\le T-t\le k_0\).
The finite constant
\(C_0:=\max_{0\le j\le k_0}\|P_{j,k_0}-P_\infty\|_*\)
therefore bounds all these errors, including
\(\|P_{T-k_0,T}-P_\infty\|_*\).
Choose \(q_P\in(\max\{r,q_S\},1)\). Since
\(r^{T-k_0-t}\le q_P^{-k_0}q_P^{T-t}\), we have
\(r^{T-k_0-t}\|P_{T-k_0,T}-P_\infty\|_*
\le C_0q_P^{-k_0}q_P^{T-t}\). Likewise, the sum in
\eqref{eq:weight-feedforward-iteration} can be bounded by
\(\sum_{s=t}^{T-k_0-1}r^{s-t}q_S^{T-1-s}
 \le\sum_{s=t}^{T-1}r^{s-t}q_S^{T-1-s}
 \le q_P^{T-1-t}\sum_{s=t}^{T-1}(r/q_P)^{s-t}
 \le\frac{q_P^{T-t}}{q_P-r}\).
Substituting both bounds into \eqref{eq:weight-feedforward-iteration}
gives
\[
 \|P_{t,T}-P_\infty\|_*
 \le\left(C_0q_P^{-k_0}+\frac{C}{q_P-r}\right)q_P^{T-t}
 =C_Pq_P^{T-t},\qquad T-t\ge k_0,
\]
where \(C_P:=C_0q_P^{-k_0}+C/(q_P-r)\).
For \(0\le T-t<k_0\), we have
\(\|P_{t,T}-P_\infty\|_*\le C_0
\le C_0q_P^{-k_0}q_P^{T-t}\le C_Pq_P^{T-t}\).
Consequently,
\[
 \|P_{t,T}-P_\infty\|_{\mathrm{op}}
 \le\|P_{t,T}-P_\infty\|_{\mathrm F}
 \le\|P_{t,T}-P_\infty\|_*
 \le C_Pq_P^{T-t},\qquad 0\le t\le T.
\]

Define \(H_\infty:=-M_\infty^{-1}B^\top(S_\infty\Xi+P_\infty)\).
Subtracting this formula from \eqref{eq:common-lqr-gains} gives
\[
 H_{t,T}-H_\infty
 =-M_{t,T}^{-1}\left[
 B^\top\big((S_{t+1,T}-S_\infty)\Xi+P_{t+1,T}-P_\infty\big)
 +(M_{t,T}-M_\infty)H_\infty\right].
\]
Since \(M_{t,T}\succeq R\succ0\), we have
\(\|M_{t,T}^{-1}\|_{\mathrm{op}}\le\lambda_{\min}(R)^{-1}\).
Taking norms and using \(q_S<q_P\) gives
\[
\begin{aligned}
 \|H_{t,T}-H_\infty\|_{\mathrm{op}}
 &\le\frac{1}{\lambda_{\min}(R)}\Big[
 \|B\|_{\mathrm{op}}\|\Xi\|_{\mathrm{op}}
 \|S_{t+1,T}-S_\infty\|_{\mathrm{op}}\\
 &\qquad+\|B\|_{\mathrm{op}}\|P_{t+1,T}-P_\infty\|_{\mathrm{op}}
 +\|M_{t,T}-M_\infty\|_{\mathrm{op}}\|H_\infty\|_{\mathrm{op}}\Big]\\
 &\le C_Hq_P^{T-1-t},\qquad 0\le t<T,
\end{aligned}
\]
where \(C_H<\infty\) is independent of \(t,T\).
In particular, \(\|H_{t,T}\|_{\mathrm{op}}\le\|H_\infty\|_{\mathrm{op}}+C_H\).
Similarly, \eqref{eq:weight-gain-convergence} gives
\(\|M_{t,T}\|_{\mathrm{op}}\le\|M_\infty\|_{\mathrm{op}}+C\).
Set \(W_\infty:=H_\infty^\top M_\infty H_\infty\succeq0\).
Using \(W_{t,T}=H_{t,T}^\top M_{t,T}H_{t,T}\), we obtain
\(
 W_{t,T}-W_\infty
 =(H_{t,T}-H_\infty)^\top M_{t,T}H_{t,T} +H_\infty^\top M_{t,T}(H_{t,T}-H_\infty)
 +H_\infty^\top(M_{t,T}-M_\infty)H_\infty.
\)
The bounds for \(H_{t,T}\) and \(M_{t,T}\) therefore give
\[
\begin{aligned}
 \|W_{t,T}-W_\infty\|_{\mathrm{op}}
 &\le\|M_{t,T}\|_{\mathrm{op}}
 \big(\|H_{t,T}\|_{\mathrm{op}}+\|H_\infty\|_{\mathrm{op}}\big)
 \|H_{t,T}-H_\infty\|_{\mathrm{op}}\\
 &\qquad+\|H_\infty\|_{\mathrm{op}}^2
 \|M_{t,T}-M_\infty\|_{\mathrm{op}}\\
 &\le C_Wq_P^{T-1-t},\qquad 0\le t<T,
\end{aligned}
\]
for a constant \(C_W<\infty\) independent of \(t,T\).
This proves \eqref{eq:asymptotic-weight-convergence} with \(q=q_P\).
\end{proof}

\subsection{Proof of Theorem~\ref{thm:asymptotic-empirical}}\label{app:proof-asymptotic-empirical}

\begin{proof}
Fix \((z,\Sigma)\in\mathcal U_\delta^0\) and a common stage law with
mean \(\hat\mu+z\) and covariance \(\Sigma\).
The empirical-mean controller has correction matrices
\(F_{ts}=H_{t,T}/t\).
Independence gives
\(\E\bar w_{0:t-1}=\hat\mu+z\) and
\(\operatorname{Cov}(\bar w_{0:t-1})=\Sigma/t\) for \(t\ge1\).
Substituting the empirical-mean controller into \eqref{eq:prediction}
therefore yields
\(
 \Reg(F;\hat\mu+z,\Sigma)
 =z^\top W_{0,T}z
 +\sum_{t=1}^{T-1}\frac{\tr(W_{t,T}\Sigma)}{t}.
\)

To take the supremum over laws, we replace the weights by \(W_\infty\)
and bound the resulting error uniformly over \(\mathcal U_\delta^0\).
Set \(s_T:=\sum_{t=1}^{T-1}1/t\).
Assumption~\ref{ass:asymptotic-weight-convergence}, the bound
\(\|z\|\le\delta\), and the bound from \eqref{eq:bures-trace-bound} give
\[
 \left|\Reg(F;\hat\mu+z,\Sigma)
       -z^\top W_\infty z-s_T\tr(W_\infty\Sigma)\right|
 \le C_W\delta^2q^{T-1}
 +C_W\bigl(\sqrt{\tr\hat\Sigma}+\delta\bigr)^2
       \sum_{t=1}^{T-1}\frac{q^{T-1-t}}{t}.
\]
Now split the sum at \(T/2\). Geometric convergence controls the earlier
stages, whereas \(1/t\le2/T\) controls the later stages. Thus
\(
 \sum_{t=1}^{T-1}\frac{q^{T-1-t}}{t}
 \le\frac{q^{T/2-1}}{1-q}+\frac{2}{T(1-q)}
 =O(T^{-1}).
\)
Hence replacing the weights changes the regret by \(O(T^{-1})\),
uniformly over the ambiguity set.
If \(W_\infty=0\), this proves the claim with \(c_\delta=0\), so
suppose \(W_\infty\ne0\).

It remains to maximize
\(z^\top W_\infty z+s_T\tr(W_\infty\Sigma)\).
To see why allocating uncertainty to the mean cannot improve this
expression, apply \eqref{eq:bures-support-bound} with
\(A=W_\infty\) and \(\nu_\delta=\gamma_\delta\).
Feasibility of \((z,\Sigma)\) gives
\[
 \tr(W_\infty\Sigma)
 \le c_\delta+\gamma_\delta
       \bigl(\Bures^2(\Sigma,\hat\Sigma)-\delta^2\bigr)
 \le c_\delta-\gamma_\delta\|z\|^2.
\]
Since \(s_T\ge1\) for \(T\ge2\) and
\(\gamma_\delta>\lambda_{\max}(W_\infty)\), it follows that
\[
 z^\top W_\infty z+s_T\tr(W_\infty\Sigma)
 \le s_Tc_\delta+
 \bigl(\lambda_{\max}(W_\infty)-s_T\gamma_\delta\bigr)\|z\|^2
 \le s_Tc_\delta.
\]
The feasible pair \((0,\Sigma_\delta)\), realized by the Gaussian law
\(\mathcal N(\hat\mu,\Sigma_\delta)\in\mathcal P\), attains
\(s_Tc_\delta\). Together with the uniform error bound, this yields
\(\Reg_{\mathrm{wc}}(\pi^{\mathrm{emp}};\mathcal P)
=s_Tc_\delta+O(T^{-1})\).
Finally, \(s_T=\log T+\gamma_{\mathrm E}+O(T^{-1})\) gives the stated
expansion.
\end{proof}

\subsection{Proof of Theorem~\ref{thm:asymptotic-affine}}\label{app:proof-asymptotic-affine}

\begin{proof}
If \(W_\infty=0\), Theorem~\ref{thm:asymptotic-empirical} gives
\(0\le V_T^{\mathrm{lin}}\le\Reg_{\mathrm{wc}}(\pi^{\mathrm{emp}};\mathcal P)=o(1)\).
Henceforth suppose \(W_\infty\ne0\).
By the definition of \(W_{t,T}\), the formula for \(\mathcal F_T\) in
\eqref{eq:common-drro-concave-objective} can be written as
\[
 \mathcal F_T(Z,\Sigma)
 =\tr(W_{0,T}Z)
 +\sum_{t=1}^{T-1}\tr\!\left[
 W_{t,T}\bigl(Z-Z(Z+\Sigma/t)^\dagger Z\bigr)\right].
\]
Define the function $f_T(Z,\Sigma)$ by replacing all $W_{t, T}$ by $W_\infty$:
\[
 f_T(Z,\Sigma)
 :=\tr(W_\infty Z)
 +\sum_{t=1}^{T-1}\tr\!\left[
 W_\infty\bigl(Z-Z(Z+\Sigma/t)^\dagger Z\bigr)\right].
\]
We first show that \(\mathcal F_T(Z,\Sigma)=f_T(Z,\Sigma)+o(1)\)
uniformly over \(\mathcal U_\delta^{\mathrm{lift}}\), and then derive
the upper bound for 
\(\max_{(Z,\Sigma)\in\mathcal U_\delta^{\mathrm{lift}}}f_T(Z,\Sigma)\).
To establish the \(o(1)\) difference, we first need the bounds
\begin{equation}\label{eq:asymptotic-matrix-bounds}
 0\preceq Z-Z(Z+\Sigma/t)^\dagger Z\preceq Z,\qquad
 Z-Z(Z+\Sigma/t)^\dagger Z\preceq\Sigma/t.
\end{equation}
These matrix bounds follow from the identity
\[
 v^\top\!\left[Z-Z(Z+\Sigma/t)^\dagger Z\right]v
 =\min_{y\in\R^d}
 \left\{(v-y)^\top Z(v-y)+\frac{1}{t}y^\top\Sigma y\right\}.
\]
The minimum is nonnegative giving $0\preceq Z-Z(Z+\Sigma/t)^\dagger Z$ while the two
upper bounds follow from choosing \(y=0\) and \(y=v\), respectively.

We thus obtain
\[
\begin{aligned}
 &|\mathcal F_T(Z,\Sigma)-f_T(Z,\Sigma)|\\
 &\quad\le\left|\tr\!\left[(W_{0,T}-W_\infty)Z\right]\right|
 +\sum_{t=1}^{T-1}\left|\tr\!\left[
 (W_{t,T}-W_\infty)\bigl(Z-Z(Z+\Sigma/t)^\dagger Z\bigr)
 \right]\right|\\
 &\quad\le\|W_{0,T}-W_\infty\|_{\mathrm{op}}\tr Z
 +\sum_{t=1}^{T-1}\|W_{t,T}-W_\infty\|_{\mathrm{op}}
 \tr\!\left[Z-Z(Z+\Sigma/t)^\dagger Z\right].
\end{aligned}
\]
The second inequality follows from H\"older's inequality for Schatten
norms:
\[
\begin{aligned}
 \left|\tr\!\left[
 (W_{t,T}-W_\infty)\bigl(Z-Z(Z+\Sigma/t)^\dagger Z\bigr)
 \right]\right|
 &\le\|W_{t,T}-W_\infty\|_\infty
           \|Z-Z(Z+\Sigma/t)^\dagger Z\|_1\\
 & =\|W_{t,T}-W_\infty\|_{\mathrm{op}}
           \tr\!\left[Z-Z(Z+\Sigma/t)^\dagger Z\right].
\end{aligned}
\]
Here \(\|\cdot\|_\infty=\|\cdot\|_{\mathrm{op}}\), and
\(\|A\|_1=\tr A\) for \(A\succeq0\).

We bound the summands for \(t<T/2\) and \(t\ge T/2\) in two different
ways. For \(t<T/2\), the factor
\(\|W_{t,T}-W_\infty\|_{\mathrm{op}}\) is small by the weight-convergence
bound \eqref{eq:asymptotic-weight-convergence}. Bounding
\(Z-Z(Z+\Sigma/t)^\dagger Z\) above by \(Z\) gives
\[
\begin{aligned}
 &\|W_{0,T}-W_\infty\|_{\mathrm{op}}\tr Z
 +\sum_{1\le t<T/2}\|W_{t,T}-W_\infty\|_{\mathrm{op}}
       \tr\!\left[Z-Z(Z+\Sigma/t)^\dagger Z\right]\\
 &\le C_W\tr Z\sum_{0\le t<T/2}q^{T-1-t} \le\frac{C_W\tr Z}{1-q}q^{T/2-1}
 \le\frac{C_W\delta^2}{1-q}q^{T/2-1}
 =O(q^{T/2})=o(1).
\end{aligned}
\]
The last inequality uses \(\tr Z\le\delta^2\), which follows from
\((Z,\Sigma)\in\mathcal U_\delta^{\mathrm{lift}}\).

For \(t\ge T/2\), the bound
\(\|W_{t,T}-W_\infty\|_{\mathrm{op}}\le C_W q^{T-1-t}\)
need not tend to zero. We instead bound
\(Z-Z(Z+\Sigma/t)^\dagger Z\) above by \(\Sigma/t\) and use
\(1/t\le2/T\) to obtain
\[
\begin{aligned}
 &\sum_{T/2\le t<T}\|W_{t,T}-W_\infty\|_{\mathrm{op}}
       \tr\!\left[Z-Z(Z+\Sigma/t)^\dagger Z\right]\\
 &\le C_W\tr\Sigma\sum_{T/2\le t<T}\frac{q^{T-1-t}}{t}
 \le\frac{2C_W\tr\Sigma}{T}\sum_{T/2\le t<T}q^{T-1-t}\\
 &\le\frac{2C_W\tr\Sigma}{T(1-q)}
 \le\frac{2C_W}{T(1-q)}\bigl(\sqrt{\tr\hat\Sigma}+\delta\bigr)^2
 =O(T^{-1})=o(1).
\end{aligned}
\]
Here we used \eqref{eq:bures-trace-bound}, which gives
\(\tr\Sigma\le(\sqrt{\tr\hat\Sigma}+\delta)^2\) on the lifted moment set.
Combining the two sums yields, uniformly over
\(\mathcal U_\delta^{\mathrm{lift}}\),
\begin{equation}\label{eq:asymptotic-moment-weight-error}
 \mathcal F_T(Z,\Sigma)
 =f_T(Z,\Sigma)+O(q^{T/2}+T^{-1})
 =f_T(Z,\Sigma)+o(1).
\end{equation}

It thus suffices to show the asymptotic upper bound in \eqref{eq:asymptotic-affine-expansion} for $f_T$. To do so we first reformulate and bound \(f_T\). For \(\Sigma\succ0\), write
\(X:=\Sigma^{-1/2}Z\Sigma^{-1/2}\) and
\(\mathsf W:=\Sigma^{1/2}W_\infty\Sigma^{1/2}\). Factoring
\(Z+\Sigma/t=\Sigma^{1/2}(X+I_d/t)\Sigma^{1/2}\) gives
\[
 f_T(Z,\Sigma) =\tr(W_\infty Z)+\sum_{t=1}^{T-1}
   \tr\!\left[\mathsf W\bigl(X-X(X+I_d/t)^{-1}X\bigr)\right] =\sum_{t=0}^{T-1}\tr\!\left[\mathsf W X(I_d+tX)^{-1}\right].
\]
The second equality uses
\(X-X(X+I_d/t)^{-1}X=X[I_d-(X+I_d/t)^{-1}X]
 =X(I_d+tX)^{-1}\).
Writing \(X=\sum_{i=1}^d x_iv_iv_i^\top\) in an orthonormal eigenbasis,
we obtain
\(f_T(Z,\Sigma)=\sum_{i=1}^d(v_i^\top\mathsf Wv_i)
\sum_{t=0}^{T-1}x_i/(1+tx_i)\).
For \(x\ge0\), the function \(s\mapsto x/(1+sx)\) is decreasing,
so comparison with its integral over \([0,T]\) gives
\(0\le\sum_{t=0}^{T-1}x/(1+tx)-\log(1+Tx)\le x\).
Multiplying by the nonnegative weights \(v_i^\top\mathsf Wv_i\)
and summing therefore yields
\begin{equation}\label{eq:asymptotic-matrix-log}
 f_T(Z,\Sigma)
 =\tr\!\left[\mathsf W\log(I_d+TX)\right]+r_T,
 \qquad 0\le r_T\le\tr(\mathsf WX)=\tr(W_\infty Z).
\end{equation}

We now show that a maximizing pair \((Z_T,\Sigma_T)\) of
\(f_T\) over \(\mathcal U_\delta^{\mathrm{lift}}\) satisfies
\(Z_T\to0\), so that the remainder \(r_T\) in
\eqref{eq:asymptotic-matrix-log} tends to zero at this pair.
Such a maximizing pair exists because \(f_T\) is upper
semicontinuous on the compact lifted moment set.
For this purpose, we first establish upper and lower bounds on
\(f_T(Z_T,\Sigma_T)\). The upper bound by \(\Sigma_T/t\) in
\eqref{eq:asymptotic-matrix-bounds} gives
\[
 f_T(Z_T,\Sigma_T)
 \le\tr(W_\infty Z_T)
       +\left(\sum_{t=1}^{T-1}\frac{1}{t}\right)\tr(W_\infty\Sigma_T) \le\tr\!\left[W_\infty(Z_T+\Sigma_T)\right]
       +\log T\,\tr(W_\infty\Sigma_T).
\]
Since the lifted moment set is compact and
\((Z,\Sigma)\mapsto\tr[W_\infty(Z+\Sigma)]\) is continuous, there is a
constant \(M_1<\infty\), independent of \(T\), such that
\(f_T(Z_T,\Sigma_T)\le\log T\,\tr(W_\infty\Sigma_T)+M_1\).

For the lower bound, take \(T>e\) and consider
\[
 \widetilde\Sigma_T
 :=\left(1-\frac{1}{\log T}\right)\Sigma_\delta+\frac{1}{\log T}\hat\Sigma,
 \qquad
 \widetilde Z_T
 :=\frac{\delta^2}{(\log T)\,\tr\widetilde\Sigma_T}\widetilde\Sigma_T.
\]

Theorem~\ref{thm:bures-linear-max} identifies
\(\Sigma_\delta\) as the unique maximizer of
\(\tr(W_\infty\Sigma)\) over
\(\Bures^2(\Sigma,\hat\Sigma)\le\delta^2\), with value \(c_\delta\),
and gives \(\Bures^2(\Sigma_\delta,\hat\Sigma)=\delta^2\).
Convexity of squared Bures distance from Lemma~\ref{lem:bures-geometry}
thus shows that the pair is feasible.
Because the two matrices are proportional,
\[
 f_T(\widetilde Z_T,\widetilde\Sigma_T)
 =\tr(W_\infty\widetilde\Sigma_T)
       \sum_{t=0}^{T-1}\frac{1}{t+b_T},
 \qquad b_T:=\frac{(\log T)\,\tr\widetilde\Sigma_T}{\delta^2}.
\]
Here \(\tr(W_\infty\widetilde\Sigma_T)
=c_\delta+(\log T)^{-1}\tr[W_\infty(\hat\Sigma-\Sigma_\delta)]
=c_\delta+O((\log T)^{-1})\), and
\(b_T/(\log T)\to\tr\Sigma_\delta/\delta^2>0\).
The same decreasing-function integral comparison as above gives
\(\sum_{t=0}^{T-1}(t+b_T)^{-1}
=\log(1+T/b_T)+O(b_T^{-1})
=\log T-\log\log T+O(1)\).
Consequently, there is a constant \(M_2<\infty\), independent of \(T\),
such that
\(f_T(\widetilde Z_T,\widetilde\Sigma_T)
\ge c_\delta(\log T-\log\log T)-M_2\).
Optimality of \((Z_T,\Sigma_T)\) therefore gives
\(f_T(Z_T,\Sigma_T)\ge f_T(\widetilde Z_T,\widetilde\Sigma_T)
\ge c_\delta(\log T-\log\log T)-M_2\).

Combining the upper and lower bounds on \(f_T(Z_T,\Sigma_T)\) gives
\[
 0\le c_\delta-\tr(W_\infty\Sigma_T)
 \le\frac{c_\delta\log\log T+M_1+M_2}{\log T}\longrightarrow0.
\]
The first inequality holds because \(\Sigma_T\) is feasible for the
covariance maximization defining \(c_\delta\).
Compactness and uniqueness of its maximizer imply
\(\Sigma_T\to\Sigma_\delta\succ0\), so \(\Sigma_T\succ0\) for all
sufficiently large \(T\).
Since \(\Bures^2(\Sigma_\delta,\hat\Sigma)=\delta^2\), feasibility gives
\(0\le\tr Z_T\le\delta^2-\Bures^2(\Sigma_T,\hat\Sigma)\to0\), hence
\(Z_T\to0\). The remainder bound in
\eqref{eq:asymptotic-matrix-log} now gives \(r_T=o(1)\).

We now apply the logarithmic representation
\eqref{eq:asymptotic-matrix-log} at \((Z_T,\Sigma_T)\) to finish the upper bound.
Write \(X_T,\mathsf W_T\) for the corresponding \(X,\mathsf W\).
Set \(\Omega:=(\log T)X_T\) and \(\varepsilon:=(\log T)/T\).
Using
\(\log(I_d+TX_T)=(\log T-\log\log T)I_d+\log(\Omega+\varepsilon I_d)\),
we obtain
\[
\begin{aligned}
 f_T(Z_T,\Sigma_T)-c_\delta(\log T-\log\log T)
 &=(\log T-\log\log T)\bigl(\tr(W_\infty\Sigma_T)-c_\delta\bigr)\\
 &\quad+\tr\!\left[\mathsf W_T\log(\Omega+\varepsilon I_d)\right]
       +o(1).
\end{aligned}
\]
The support bound \eqref{eq:bures-support-bound} with \(A=W_\infty\)
and feasibility of \((Z_T,\Sigma_T)\) give
\(\tr(W_\infty\Sigma_T)-c_\delta
\le\gamma_\delta[\Bures^2(\Sigma_T,\hat\Sigma)-\delta^2]
\le-\gamma_\delta\tr Z_T\).
Writing \(a:=1-\frac{\log\log T}{\log T}\), so that
\((\log T-\log\log T)\tr Z_T=a\tr(\Sigma_T\Omega)\), we obtain
\[
\begin{aligned}
 f_T(Z_T,\Sigma_T)-c_\delta(\log T-\log\log T)
 &\le\tr\!\left[\mathsf W_T\log(\Omega+\varepsilon I_d)\right]
       -a\gamma_\delta\tr(\Sigma_T\Omega)+o(1)\\
 &\le\sup_{Q\succ0}\left\{
       \tr(\mathsf W_T\log Q)-a\gamma_\delta\tr(\Sigma_T Q)\right\}
       +o(1).
\end{aligned}
\]
In the second inequality we set \(Q=\Omega+\varepsilon I_d\succ0\)
and used \(a\gamma_\delta\varepsilon\tr\Sigma_T=o(1)\).

It remains to show that this supremum tends to \(\kappa_\delta\).
To do so, we first rewrite it as a maximization over a compact set.
Diagonalize \(Q=\sum_{i=1}^d q_iv_iv_i^\top\), where \(q_i>0\) and
\(v_1,\ldots,v_d\) are orthonormal, and write
\(w_i:=v_i^\top\mathsf W_Tv_i\) and \(s_i:=v_i^\top\Sigma_T v_i\).
For a fixed basis, the objective is
\(\sum_{i=1}^d[w_i\log q_i-a\gamma_\delta s_iq_i]\).
Since \(\Sigma_T\to\Sigma_\delta\succ0\), the coefficients \(s_i\)
are bounded away from zero uniformly over all orthonormal bases.
If \(w_i>0\), the scalar maximum is attained at
\(q_i=w_i/(a\gamma_\delta s_i)\), with value
\(w_i[\log(w_i/(a\gamma_\delta s_i))-1]\).
If \(w_i=0\), the supremum is zero as \(q_i\downarrow0\), which is the
same expression interpreted by continuity. Hence
\[
 \sup_{Q\succ0}\left\{
 \tr(\mathsf W_T\log Q)-a\gamma_\delta\tr(\Sigma_T Q)\right\}
 =\max_{\{v_i\}\ \mathrm{orthonormal}}
 \sum_{i=1}^d w_i\left(\log\frac{w_i}{a\gamma_\delta s_i}-1\right).
\]
The orthonormal bases form a compact set and the objective is continuous in \((w_i,s_i,a)\), including at \(w_i=0\),
because \(w\log w\to0\) as \(w\downarrow0\) and the denominators stay
positive. Since \(\mathsf W_T\to\mathsf W_\delta\),
\(\Sigma_T\to\Sigma_\delta\), and \(a\to1\), the objective converges
uniformly over orthonormal bases. Its maximum therefore converges to
\(\sup_{Q\succ0}\{\tr(\mathsf W_\delta\log Q)
-\gamma_\delta\tr(\Sigma_\delta Q)\}=\kappa_\delta\).

Finally, the minimax formula \eqref{eq:common-drro-minimax} and the bound on
\(\mathcal F_T-f_T\) give
\[
\begin{aligned}
 V_T^{\mathrm{lin}}
 &=\max_{(Z,\Sigma)\in\mathcal U_\delta^{\mathrm{lift}}}
      \mathcal F_T(Z,\Sigma)
 =\max_{(Z,\Sigma)\in\mathcal U_\delta^{\mathrm{lift}}}
      f_T(Z,\Sigma)+o(1)\\
 &=f_T(Z_T,\Sigma_T)+o(1)
 \le c_\delta(\log T-\log\log T)+\kappa_\delta+o(1).
\end{aligned}
\]
When \(W_\infty\) and \(\hat\Sigma\) commute, both
\(\mathsf W_\delta\) and \(\Sigma_\delta\) are diagonal in a common
basis. The inequality \((\log\Omega)_{ii}\le\log\Omega_{ii}\)
in that basis reduces \eqref{eq:asymptotic-constant} to scalar
maximizations and gives the stated simplification.
\end{proof}

\subsection{Proof of Theorem~\ref{thm:asymptotic-causal}}\label{app:proof-asymptotic-causal}

The proof of Theorem~\ref{thm:asymptotic-causal} requires the multivariate
van Trees inequality, stated below in Theorem~\ref{thm:multivariate-van-trees}.
Its statement uses the notion of continuous \(L^2\) differentiability,
which is defined as follows.
For a scalar- or vector-valued function \(g\), define
\(\|g\|_{L^2(\mathfrak m)}
:=(\int\|g(y)\|^2\,d\mathfrak m(y))^{1/2}\), where
\(\mathfrak m\) is a common dominating measure for positive densities
\(f_\vartheta\), \(\vartheta\in\Theta\subset\R^k\).
Assume \(f_\vartheta(y)\) is differentiable in \(\vartheta\).
The map \(\vartheta\mapsto\sqrt{f_\vartheta}\) is
\emph{\(L^2\) differentiable} if, at every \(\vartheta\in\Theta\),
\(\|\nabla_\vartheta\sqrt{f_\vartheta}\|_{L^2(\mathfrak m)}<\infty\) and
\[
 \left\|\sqrt{f_{\vartheta+h}}-\sqrt{f_\vartheta}
       -h^\top\nabla_\vartheta\sqrt{f_\vartheta}\right\|_{L^2(\mathfrak m)}
 =o(\|h\|)\qquad\text{as }h\to0.
\]
It is \emph{continuously \(L^2\) differentiable} if it is
\(L^2\) differentiable and
\(\|\nabla_\vartheta\sqrt{f_{\vartheta+h}}
-\nabla_\vartheta\sqrt{f_\vartheta}\|_{L^2(\mathfrak m)}\to0\)
as \(h\to0\), for every \(\vartheta\in\Theta\).

\begin{theorem}[Multivariate van Trees Inequality]\label{thm:multivariate-van-trees}
Let \(\vartheta\) have a continuously differentiable prior density
\(\varrho\) on a bounded open set \(\Theta\subset\R^k\), extending
continuously by zero to \(\partial\Theta\).
Conditional on \(\vartheta\), let \(Y\) have a positive density
\(f_\vartheta\) with respect to a common dominating measure \(\mathfrak m\).
Assume \(f_\vartheta\) is differentiable in \(\vartheta\) and
\(\vartheta\mapsto\sqrt{f_\vartheta}\) is continuously differentiable
in \(L^2(\mathfrak m)\). The information matrices
\(\mathcal I_\varrho:=\E_{\vartheta\sim\varrho}[\nabla\log\varrho(\vartheta)
\nabla\log\varrho(\vartheta)^\top]\) and
\(\mathcal I_Y(\vartheta):=\E_{Y\sim f_\vartheta}[\nabla_\vartheta\log f_\vartheta(Y)
\nabla_\vartheta\log f_\vartheta(Y)^\top]\)
satisfy \(\tr\mathcal I_\varrho+
\E_{\vartheta\sim\varrho}[\tr\mathcal I_Y(\vartheta)]<\infty\).
Let \(\Phi:\Theta\to\R^m\) be continuously differentiable, with
Jacobian \(D\Phi\in\R^{m\times k}\), and suppose
\(\E_{\vartheta\sim\varrho}[\|\Phi(\vartheta)\|^2
+\|D\Phi(\vartheta)\|_{\mathrm F}]<\infty\).
For any measurable estimator \(\widehat\Phi(Y)\) with
\(\E_{\vartheta\sim\varrho}\E_{Y\sim f_\vartheta}
[\|\widehat\Phi(Y)\|^2]<\infty\),
\(\mathcal I_\varrho\succ0\) and
\[
 \E_{\vartheta\sim\varrho}\E_{Y\sim f_\vartheta}
 \bigl[\|\widehat\Phi(Y)-\Phi(\vartheta)\|^2\bigr]\ge
 \tr\!\left(
 \bigl(\mathcal I_\varrho+
 \E_{\vartheta\sim\varrho}[\mathcal I_Y(\vartheta)]\bigr)^{-1}
 \E_{\vartheta\sim\varrho}[D\Phi(\vartheta)]^\top
 \E_{\vartheta\sim\varrho}[D\Phi(\vartheta)]
 \right).
\]
\end{theorem}

The bound follows by taking traces in
\cite[Theorem~12, inequality~(vTm)]{gassiat2024}.

\begin{proof}[Proof of Theorem~\ref{thm:asymptotic-causal}]
If \(W_\infty=0\), Theorem~\ref{thm:asymptotic-affine} and
\(0\le V_T\le V_T^{\mathrm{lin}}\) prove the claim.
Henceforth suppose \(W_\infty\ne0\).
By \eqref{eq:prediction}, with \(z=\mu_{\mathbb P}-\hat\mu\), the DRRO
problem over all causal policies is
\[
 V_T
 =\inf_{a_t}\sup_{\mathbb P\in\mathcal P}
   \E_{\mathbb P^{\otimes T}}\!\left[
   \sum_{t=0}^{T-1}\normM{a_t(h_t)-H_{t,T}z}{M_{t,T}}\right] =
   \inf_{\alpha_t}\sup_{\mathbb P\in\mathcal P}
   \E_{\mathbb P^{\otimes T}}\!\left[
   \sum_{t=0}^{T-1}\|\alpha_t(h_t)-M_{t,T}^{1/2}H_{t,T}z\|^2\right].
\]
Here \(\alpha_t(h):=M_{t,T}^{1/2}a_t(h)\) is an invertible
reparameterization of the admissible residual maps in
\eqref{eq:residual-policy}, since \(M_{t,T}\succ0\).

Now let \(z\) and an auxiliary vector \(\xi\) have independent prior
densities \(\rho_T\) and \(g\), with joint density
\(\varrho(z,\xi)=\rho_T(z)g(\xi)\), and let
\(\Sigma(z,\xi)\succ0\) map them to a covariance matrix.
We will choose the prior and the covariance map so that
\((z,\Sigma(z,\xi))\in\mathcal U_\delta^0\) almost surely and the
assumptions of Theorem~\ref{thm:multivariate-van-trees} hold.
Draw \((z,\xi)\) once for the entire horizon and then conditional on the outcome draw
the disturbances independently from
\(\mathbb P_{z,\xi}:=\mathcal N(\hat\mu+z,\Sigma(z,\xi))\).
With this prior, the minimax regret is bounded below by the following
minimum Bayes risk:
\[
 V_T\ge\inf_{\alpha_t}
 \E_{(z,\xi)\sim\varrho}
 \E_{w_{0:T-1}\sim\mathbb P_{z,\xi}^{\otimes T}}\!\left[
 \sum_{t=0}^{T-1}\|\alpha_t(h_t)-M_{t,T}^{1/2}H_{t,T}z\|^2\right].
\]
Let \(\mathcal I_w(z,\xi)\) denote the Fisher information in one
observation \(w\sim\mathbb P_{z,\xi}\) about the joint parameter
\((z,\xi)\). The history \(h_t\) contains \(t\) conditionally independent
observations, so its Fisher information is \(t\mathcal I_w(z,\xi)\).
Write \((\cdot)_{zz}\) for the block corresponding to \(z\).
Applying Theorem~\ref{thm:multivariate-van-trees} to each summand with
\(\vartheta=(z,\xi)\), \(Y=h_t\),
\(\widehat\Phi(Y)=\alpha_t(h_t)\), and
\(\Phi(\vartheta)=M_{t,T}^{1/2}H_{t,T}z\) gives
\begin{equation}\label{eq:causal-generic-van-trees}
 V_T\ge\sum_{t=0}^{T-1}\tr\!\left(
 \left[\bigl(\mathcal I_\varrho+
 t\E_{(z,\xi)\sim\varrho}[\mathcal I_w(z,\xi)]\bigr)^{-1}
 \right]_{zz}W_{t,T}
 \right).
\end{equation}
We now choose the prior \(\varrho\) and the covariance map
\(\Sigma(z,\xi)\).
For \(s>0\), let \(\widetilde\Sigma(s)\) solve
\begin{equation}\label{eq:causal-covariance-maximization}
 \max_{\Sigma\succeq0}\left\{\tr(W_\infty\Sigma):
              \Bures^2(\Sigma,\hat\Sigma)\le s\right\}.
\end{equation}
By Theorem~\ref{thm:bures-linear-max}, the maximizer is unique and
\(\widetilde\Sigma(\delta^2)=\Sigma_\delta\).
The multiplier \(\gamma(s)>\lambda_{\max}(W_\infty)\) defining $\tilde \Sigma(s)$ via \eqref{eq:bures-covariance-response}
satisfies
\(\tr[\hat\Sigma W_\infty^2(\gamma(s)I_d-W_\infty)^{-2}]=s\).
The derivative with respect to \(\gamma\) is
\(-2\tr[\hat\Sigma W_\infty^2(\gamma I_d-W_\infty)^{-3}]<0\), so
the implicit function theorem and \eqref{eq:bures-covariance-response}
make \(\widetilde\Sigma\) smooth and positive definite near
\(s=\delta^2\). This allows us to choose \(0<r<\delta/\sqrt2\) sufficiently small that
\(\widetilde\Sigma(s)^{-1}\), \(\widetilde\Sigma'(s)\), and
\(\widetilde\Sigma''(s)\) are uniformly bounded for
\(\delta^2-2r^2\le s\le\delta^2\).

For the prior on \(z\), fix \(Z\succ0\), choose \(0<r_0<r\), and let
\(\chi:\R^d\to[0,1]\) be a smooth radial cutoff equal to one on
\(\|z\|\le r_0\) and zero on \(\|z\|\ge r\).
For the density \(\phi_T\) of \(\mathcal N(0,Z/(\log T))\), set
\(\rho_T(z):=\phi_T(z)\chi(z)^2/
\int_{\R^d}\phi_T(y)\chi(y)^2\,dy\).

For \(z\) in the support of \(\rho_T\), the choice
\(\Sigma=\widetilde\Sigma(\delta^2-\|z\|^2)\) would give
\((z,\Sigma)\in\mathcal U_\delta^0\), since
\(\|z\|^2+\Bures^2(\Sigma,\hat\Sigma)=\delta^2\) by construction of $\tilde\Sigma(s)$.
However, the covariance would then be deterministic given \(z\), so
the joint law of \((z,\Sigma)\) would have no density with respect to
Lebesgue measure on \(\R^d\times\mathbb S^d\).
For our later application of Theorem~\ref{thm:multivariate-van-trees}
in \((z,\Sigma)\) coordinates, we obtain such a density by adding
small independent perturbations in every covariance direction.
Take a Frobenius orthonormal basis \(E_1,\ldots,E_p\) of
\(\mathbb S^d\), where \(p=d(d+1)/2\), and independently of \(z\)
draw \(\xi\) with density
\(g(\xi):=\prod_{j=1}^p\cos^2(\pi\xi_j/2)\) on \((-1,1)^p\).
This prior has \(\E\xi=0\) and Fisher information \(\mathcal I_\xi = \pi^2I_p\),
and \(\|\sum_{j=1}^p\xi_jE_j\|_{\mathrm F}\le\sqrt p\) on its support.
Choose a compact neighborhood \(\mathcal K\subset\mathbb S_{++}^d\)
of \(\{\widetilde\Sigma(s):\delta^2-2r^2\le s\le\delta^2\}\), and set
\(L_{\mathrm B}:=\max_{\Sigma\in\mathcal K}
 \bigl\|\nabla_\Sigma\Bures^2(\Sigma,\hat\Sigma)\bigr\|_{\mathrm F}<\infty\).
To reserve enough budget for the increase in squared Bures distance
caused by every perturbation below, choose \(\beta>L_{\mathrm B}\sqrt p\).
Set \(\varepsilon_T:=(\log T)^{-5/4}\) and define
\[
 \Sigma(z,\xi):=
 \widetilde\Sigma\bigl(\delta^2-\|z\|^2-\beta\varepsilon_T\bigr)
 +\varepsilon_T\sum_{j=1}^p\xi_jE_j.
\]
For large \(T\), uniformly on the prior support,
\[
\begin{aligned}
 \Bures^2(\Sigma(z,\xi),\hat\Sigma)
 &=\Bures^2(\Sigma(z,0),\hat\Sigma)
 +\varepsilon_T\int_0^1\Bigl\langle
 \nabla_\Sigma\Bures^2(\Sigma(z,u\xi),\hat\Sigma),
 \sum_{j=1}^p\xi_jE_j\Bigr\rangle_{\mathrm F}\,du\\
 &\le\Bures^2(\Sigma(z,0),\hat\Sigma)
 +\varepsilon_T\int_0^1
 \bigl\|\nabla_\Sigma\Bures^2(\Sigma(z,u\xi),\hat\Sigma)\bigr\|_{\mathrm F}\,du
 \Bigl\|\sum_{j=1}^p\xi_jE_j\Bigr\|_{\mathrm F}\\
 &\le\delta^2-\|z\|^2-(\beta-L_{\mathrm B}\sqrt p)\varepsilon_T
 \le\delta^2-\|z\|^2.
\end{aligned}
\]
The equality follows from the chain rule, and the first inequality
is Cauchy--Schwarz. The second inequality uses
\(\|\sum_{j=1}^p\xi_jE_j\|_{\mathrm F}\le\sqrt p\) and bounds the
gradient norm by \(L_{\mathrm B}\) throughout the integral.
To justify using \(L_{\mathrm B}\) at every point of the integral, note that
\(\delta^2-\|z\|^2-\beta\varepsilon_T\ge\delta^2-2r^2\)
for sufficiently large \(T\), so \(\Sigma(z,0)\) belongs to the compact
family in the interior of \(\mathcal K\). Since
\(\|\Sigma(z,u\xi)-\Sigma(z,0)\|_{\mathrm F}
\le\varepsilon_T\sqrt p\to0\) uniformly for \(0\le u\le1\) and on
the prior support, the entire segment lies in \(\mathcal K\) for large \(T\).
Hence \(\Sigma(z,\xi)\) is uniformly positive definite and
\((z,\Sigma(z,\xi))\in\mathcal U_\delta^0\) on the prior support.

We quantify the second and fourth moments and the Fisher information
of the mean prior before using them in the stagewise bounds, showing
that they differ by \(O(T^{-a})\) for some \(a>0\) from the corresponding
quantities of the Gaussian density \(\phi_T\) used in the cutoff construction.
To bound the error introduced by the cutoff, set
\(a:=r_0^2/(4\lambda_{\max}(Z))>0\). On \(\|z\|>r_0\),
\(z^\top Z^{-1}z\ge r_0^2/\lambda_{\max}(Z)=4a\), so splitting
the Gaussian exponent into two equal parts gives
\[
 \phi_T(z)
 =\frac{(\log T)^{d/2}}{(2\pi)^{d/2}\sqrt{\det Z}}
 e^{-\frac{\log T}{4}z^\top Z^{-1}z}
 e^{-\frac{\log T}{4}z^\top Z^{-1}z}
 \le T^{-a}\frac{(\log T)^{d/2}}{(2\pi)^{d/2}\sqrt{\det Z}}
 e^{-\frac{\log T}{4}z^\top Z^{-1}z}.
\]
The factor multiplying \(T^{-a}\) is \(2^{d/2}\) times the density
of \(\mathcal N(0,2Z/(\log T))\). Hence the normalizing integral in
the definition of \(\rho_T\) satisfies
\[
\begin{aligned}
 0&\le1-\int_{\R^d}\phi_T(z)\chi(z)^2\,dz
 =\int_{\R^d}\phi_T(z)(1-\chi(z)^2)\,dz
 \le\int_{\|z\|>r_0}\phi_T(z)\,dz\\
 &\le 2^{d/2}T^{-a}\E_{z\sim\mathcal N(0,2Z/(\log T))}
 [\mathbf 1_{\{\|z\|>r_0\}}]
 \le 2^{d/2}T^{-a}=O(T^{-a}),
\end{aligned}
\]
i.e., \(\int_{\R^d}\phi_T(z)\chi(z)^2\,dz=1+O(T^{-a})\).
For the second moment, \(\|zz^\top\|_{\mathrm{op}}=\|z\|^2\)
and \(\chi=1\) on \(\|z\|\le r_0\) give
\[
\begin{aligned}
 &\Bigl\|\int_{\R^d}zz^\top(1-\chi(z)^2)\phi_T(z)\,dz\Bigr\|_{\mathrm{op}}
 \le\int_{\|z\|>r_0}\|z\|^2\phi_T(z)\,dz\\
 &\qquad\le 2^{d/2}T^{-a}\E_{z\sim\mathcal N(0,2Z/(\log T))}
 [\|z\|^2]
 =2^{d/2}T^{-a}\frac{2\tr Z}{\log T}=O(T^{-a}).
\end{aligned}
\]
Using \((1+O(T^{-a}))^{-1}=1+O(T^{-a})\), we therefore obtain
\begin{equation}\label{eq:causal-prior-second-moment}
 \E_{z\sim\rho_T}[zz^\top]
 =\frac{\int_{\R^d}zz^\top\chi(z)^2\phi_T(z)\,dz}
        {\int_{\R^d}\chi(z)^2\phi_T(z)\,dz}
 =\frac{Z/(\log T)+O(T^{-a})}{1+O(T^{-a})}
 =\frac{Z}{\log T}+O(T^{-a}).
\end{equation}
Similarly, \(\int_{\R^d}\|z\|^4(1-\chi(z)^2)\phi_T(z)\,dz
=O(T^{-a})\). Rescaling a Gaussian vector with law \(\mathcal N(0,Z)\)
by \(1/\sqrt{\log T}\) gives density \(\phi_T\), so
\(\E_{z\sim\phi_T}\|z\|^4
=\E_{z\sim\mathcal N(0,Z)}\|z\|^4/(\log T)^2
=O((\log T)^{-2})\). Thus
\begin{equation}\label{eq:causal-prior-fourth-moment}
 \E_{z\sim\rho_T}\|z\|^4
 =\frac{\E_{z\sim\phi_T}\|z\|^4+O(T^{-a})}{1+O(T^{-a})}
 =\E_{z\sim\phi_T}\|z\|^4+O(T^{-a})
 =O((\log T)^{-2}).
\end{equation}

We next compute the Fisher information
\(\mathcal I_{\rho_T}:=\E_{z\sim\rho_T}
[\nabla\log\rho_T(z)\nabla\log\rho_T(z)^\top]\)
of the prior density \(\rho_T\).
Its score on \(\{\chi>0\}\) is
\(\nabla\log\rho_T(z)=-(\log T)Z^{-1}z+2\nabla\chi(z)/\chi(z)\).
Multiplication by \(\rho_T\) cancels the divisions by \(\chi\), so
expanding the outer product gives
\[
\begin{aligned}
 \mathcal I_{\rho_T}
 &=(\log T)^2Z^{-1}\E_{z\sim\rho_T}[zz^\top]Z^{-1}\\
 &\quad-\frac{2\log T}{\int_{\R^d}\phi_T(z)\chi(z)^2\,dz}
 \int_{\R^d}\phi_T(z)\chi(z)
 \bigl[Z^{-1}z\nabla\chi(z)^\top
       +\nabla\chi(z)z^\top Z^{-1}\bigr]\,dz\\
 &\quad+\frac{4}{\int_{\R^d}\phi_T(z)\chi(z)^2\,dz}
 \int_{\R^d}\phi_T(z)\nabla\chi(z)\nabla\chi(z)^\top\,dz.
\end{aligned}
\]
Because \(\chi\) is smooth and nonnegative, \(\nabla\chi=0\) wherever
\(\chi=0\), which justifies writing the integrals over all of \(\R^d\).
Moreover, \(\nabla\chi\) is bounded and vanishes unless
\(r_0<\|z\|<r\), so each of the two integrals involving \(\nabla\chi\)
has operator norm at most \(C\int_{\|z\|>r_0}\phi_T(z)\,dz\)
for some constant \(C\) independent of \(T\).
Since the normalizing integral is \(1+O(T^{-a})\),
the sum of the terms involving \(\nabla\chi\) in the expansion of
\(\mathcal I_{\rho_T}\) is \(O((\log T)T^{-a})\) in operator norm.
By \eqref{eq:causal-prior-second-moment}, the first term in the
expansion equals \((\log T)Z^{-1}+O((\log T)^2T^{-a})\).
Since \((\log T)^2T^{-a}=O(T^{-a/2})\), decreasing \(a\) if necessary gives
\begin{equation}\label{eq:causal-prior-information}
 \mathcal I_{\rho_T}=(\log T)Z^{-1}+O(T^{-a}).
\end{equation}

We now apply the van Trees representation \eqref{eq:causal-generic-van-trees}
with the chosen prior \(\varrho\) and covariance map \(\Sigma(z,\xi)\)
in two ways. For \(t\le\tau_T:=\lceil(\log T)^2\rceil\), we retain
the prior parameters \((z,\xi)\sim\varrho\) and observations
\(w-\hat\mu\mid(z,\xi)\sim\mathcal N(z,\Sigma(z,\xi))\).
For \(t>\tau_T\), we use the same bound in \((z,\Sigma)\) coordinates,
with the prior given by the distribution of \((z,\Sigma(z,\xi))\)
under \(\varrho\) and observations
\(w-\hat\mu\mid(z,\Sigma)\sim\mathcal N(z,\Sigma)\).

We begin with $t\le\tau_T$. We first verify the conditions
of Theorem~\ref{thm:multivariate-van-trees} for the chosen prior
\(\varrho\) and covariance map \(\Sigma(z,\xi)\), and then substitute
into \eqref{eq:causal-generic-van-trees}. The prior \(\varrho\) is smooth on
\(\{\|z\|<r\}\times(-1,1)^p\), vanishes at its boundary, and satisfies
\(\tr\mathcal I_\varrho=\tr\mathcal I_{\rho_T}+\pi^2p<\infty\).
For each fixed \(T,t\), a direct derivative computation for the
conditional Gaussian density \(f_\vartheta\) of the centered history
\(h_t\) given \(\vartheta=(z,\xi)\) gives
\(\nabla_\vartheta\sqrt{f_\vartheta(h_t)}
=\sqrt{f_\vartheta(h_t)}P_\vartheta(h_t)\), where
\(P_\vartheta\) is a vector of polynomials of degree at most two in
\(h_t\) whose coefficients vary continuously with \(\vartheta\) and
are uniformly bounded on the prior support.
Since \(\|z\|\le r\), the conditional history mean satisfies
\(\|\E[h_t\mid\vartheta]\|=\sqrt t\,\|z\|\le\sqrt t\,r\).
Moreover, \(\Sigma(z,\xi)\in\mathcal K\), with
\(\mathcal K\subset\mathbb S_{++}^d\) compact, gives
\(
 \underline\sigma_{\mathcal K}I_d\preceq\Sigma(z,\xi)
 \preceq\overline\sigma_{\mathcal K}I_d\) with \(0<\underline\sigma_{\mathcal K}
 \le\overline\sigma_{\mathcal K}<\infty\)
uniformly on the prior support for all sufficiently large \(T\).
These bounds on the mean and covariance give
\(\sqrt{f_\vartheta(h_t)}\le C_0e^{-c_0\|h_t\|^2}\)
for some \(C_0,c_0>0\), uniformly in \(\vartheta\) on the prior support.
Combining this bound with the bounded coefficients of \(P_\vartheta\) gives
\(\|\nabla_\vartheta\sqrt{f_\vartheta(h_t)}\|^2
 =f_\vartheta(h_t)\|P_\vartheta(h_t)\|^2
 \le C(1+\|h_t\|^4)e^{-c\|h_t\|^2}\),
for some \(C,c>0\) independent of \(\vartheta\) on the prior support.
The right-hand side is integrable over \(\R^{dt}\), so pointwise
continuity of the derivatives and dominated convergence give
\(\|\nabla_\vartheta\sqrt{f_{\vartheta+\eta}}
-\nabla_\vartheta\sqrt{f_\vartheta}\|_{L^2}\to0\) as \(\eta\to0\).
Furthermore,
\[
\begin{aligned}
 \left\|\sqrt{f_{\vartheta+\eta}}-\sqrt{f_\vartheta}
 -\eta^\top\nabla_\vartheta\sqrt{f_\vartheta}\right\|_{L^2}
 &\le\|\eta\|\int_0^1
 \left\|\nabla_\vartheta\sqrt{f_{\vartheta+u\eta}}
 -\nabla_\vartheta\sqrt{f_\vartheta}\right\|_{L^2}\,du\\
 &\le\|\eta\|\sup_{0\le u\le1}
 \left\|\nabla_\vartheta\sqrt{f_{\vartheta+u\eta}}
 -\nabla_\vartheta\sqrt{f_\vartheta}\right\|_{L^2}.
\end{aligned}
\]
Since \(\|u\eta\|\le\|\eta\|\) throughout the segment, the
\(L^2\) continuity of the gradient makes the supremum tend to zero
as \(\eta\to0\). The first-order remainder is therefore
\(o(\|\eta\|)\) in \(L^2\), establishing continuous \(L^2\)
differentiability.
To verify the integrability condition for the observation Fisher information,
note that
\(\nabla_\vartheta\sqrt{f_\vartheta}
=\frac{1}{2}\sqrt{f_\vartheta}\nabla_\vartheta\log f_\vartheta\)
since \(f_\vartheta>0\). Using \(\tr(vv^\top)=\|v\|^2\) in the
definition of Fisher information gives
\(\tr\mathcal I_{h_t}(\vartheta)
=\int_{\R^{dt}}\|\nabla_\vartheta\log f_\vartheta(h_t)\|^2
 f_\vartheta(h_t)\,dh_t
=4\int_{\R^{dt}}\|\nabla_\vartheta\sqrt{f_\vartheta(h_t)}\|^2\,dh_t\).
Averaging this identity over \(\vartheta\sim\varrho\) gives
\(\E_{\vartheta\sim\varrho}[\tr\mathcal I_{h_t}(\vartheta)]<\infty\),
since the earlier bound on
\(\|\nabla_\vartheta\sqrt{f_\vartheta(h_t)}\|^2\) is integrable in
\(h_t\) and uniform in \(\vartheta\).
The bounded support of \(z\) makes the target
\(\Phi(\vartheta)=M_{t,T}^{1/2}H_{t,T}z\) bounded and its Jacobian is constant so \(
\mathbb E_{\vartheta\sim\varrho}
\left[\|\Phi(\vartheta)\|^2+\|D\Phi(\vartheta)\|_{\mathrm F}\right]<\infty
\).
For a policy of finite Bayes risk,
\(\E\|\alpha_t(h_t)\|^2
\le2\E\|\alpha_t(h_t)-\Phi(\vartheta)\|^2
+2\E\|\Phi(\vartheta)\|^2<\infty\), with expectation over the prior
and disturbances. A policy of infinite Bayes risk already satisfies
the lower bound.

We now substitute the information matrices into
\eqref{eq:causal-generic-van-trees}. The product structure of the prior gives the following prior 
Fisher information matrix:
\[
 \mathcal I_\varrho=
 \begin{pmatrix}\mathcal I_{\rho_T}&0\\0&\mathcal I_\xi\end{pmatrix}=
 \begin{pmatrix}(\log T)Z^{-1}+O(T^{-a})&0\\0&\pi^2I_p\end{pmatrix}.
\]
For one observation \(w\sim\mathbb P_{z,\xi}\), let \(p_\vartheta\)
denote its density and temporarily use the shorthands \(\Sigma:=\Sigma(z,\xi)\),
\(X:=w-\hat\mu-z\), and
\(s:=\delta^2-\|z\|^2-\beta\varepsilon_T\) to simplify notation.
Using \(\partial\Sigma/\partial z_j=-2z_j\widetilde\Sigma'(s)\)
and \(\partial\Sigma/\partial\xi_k=\varepsilon_TE_k\), the scores are
\[
 \begin{aligned}
 \nabla_z\log p_\vartheta(w)
 &=\Sigma^{-1}X-z\left[
 X^\top\Sigma^{-1}\widetilde\Sigma'(s)\Sigma^{-1}X
 -\tr(\Sigma^{-1}\widetilde\Sigma'(s))\right],\\
 \partial_{\xi_k}\log p_\vartheta(w)
 &=\frac{\varepsilon_T}{2}\left[
 X^\top\Sigma^{-1}E_k\Sigma^{-1}X
 -\tr(\Sigma^{-1}E_k)\right],\qquad 1\le k\le p.
 \end{aligned}
\]
Taking outer products of the scores and integrating first over
\(X\sim\mathcal N(0,\Sigma)\) and then over
\((z,\xi)\sim\varrho\) shows that
\(\E_{(z,\xi)\sim\varrho}[\mathcal I_w(z,\xi)]\) is block diagonal
with respect to \((z,\xi)\). Since \(\mathcal I_\varrho\) is also
block diagonal, the inverse in \eqref{eq:causal-generic-van-trees}
requires only the \((z,z)\) observation information block:
\[
 \left[\bigl(\mathcal I_\varrho+
 t\E_{(z,\xi)\sim\varrho}[\mathcal I_w(z,\xi)]\bigr)^{-1}\right]_{zz}
 =\left(\mathcal I_{\rho_T}
 +t\bigl[\E_{(z,\xi)\sim\varrho}[\mathcal I_w(z,\xi)]\bigr]_{zz}
 \right)^{-1}.
\]
The \((z,z)\) observation information block is
\begin{equation}\label{eq:causal-averaged-information}
 \bigl[\E_{(z,\xi)\sim\varrho}[\mathcal I_w(z,\xi)]\bigr]_{zz}
 =\E_{(z,\xi)\sim\varrho}\!\left[
 \Sigma^{-1}+2\tr(\Sigma^{-1}\widetilde\Sigma'(s)\Sigma^{-1}
 \widetilde\Sigma'(s))zz^\top\right].
\end{equation}
To expand \eqref{eq:causal-averaged-information}, note that
\(\delta^2-s=\|z\|^2+\beta\varepsilon_T\).
For sufficiently large \(T\), \(s\in[\delta^2-2r^2,\delta^2]\),
so the derivative bound and
\(\|\sum_{k=1}^p\xi_kE_k\|_{\mathrm{op}}\le\sqrt p\) give
\[
 \|\Sigma(z,\xi)-\Sigma_\delta\|_{\mathrm{op}}
 \le(\delta^2-s)\int_0^1
 \|\widetilde\Sigma'(s+u(\delta^2-s))\|_{\mathrm{op}}\,du
 +\varepsilon_T\sqrt p
 \le C(\|z\|^2+\varepsilon_T).
\]
The identity \(\Sigma^{-1}-\Sigma_\delta^{-1}
=\Sigma^{-1}(\Sigma_\delta-\Sigma)\Sigma_\delta^{-1}\) and the
uniformly bounded covariance inverses therefore imply
\(\|\Sigma^{-1}-\Sigma_\delta^{-1}\|_{\mathrm{op}}
\le C(\|z\|^2+\varepsilon_T)\) with an adjusted $C$.
Taking expectations and applying Jensen's inequality, we obtain
\(
 \|\E_{(z,\xi)\sim\varrho}[\Sigma^{-1}]
 -\Sigma_\delta^{-1}\|_{\mathrm{op}}
 \le C(\E_{z\sim\rho_T}\|z\|^2+\varepsilon_T)
 =O((\log T)^{-1}),
\)
where we used that \eqref{eq:causal-prior-second-moment} gives
\(\E_{z\sim\rho_T}\|z\|^2=\tr Z/(\log T)+O(T^{-a})\)
and \(\varepsilon_T=(\log T)^{-5/4}\).
For the other term in \eqref{eq:causal-averaged-information}, the
bounded covariance inverses and \(\widetilde\Sigma'(s)\) bound the
absolute trace factor uniformly, so
\(
 \left\|\E_{(z,\xi)\sim\varrho}\!\left[
 \tr(\Sigma^{-1}\widetilde\Sigma'(s)\Sigma^{-1}
 \widetilde\Sigma'(s))zz^\top\right]\right\|_{\mathrm{op}}
 \le C\E_{z\sim\rho_T}\|z\|^2=O((\log T)^{-1}).
\)
Combining the two estimates in \eqref{eq:causal-averaged-information}
gives the following expansion in operator norm:
\begin{equation}\label{eq:causal-information-expansions}
 \bigl[\E_{(z,\xi)\sim\varrho}[\mathcal I_w(z,\xi)]\bigr]_{zz}
 =\Sigma_\delta^{-1}+O((\log T)^{-1}).
\end{equation}

Substituting \eqref{eq:causal-prior-information} and
\eqref{eq:causal-information-expansions} into the inverse in
\eqref{eq:causal-generic-van-trees} gives, for \(t\le\tau_T\),
\[
 \left[\bigl(\mathcal I_\varrho+
 t\E_{(z,\xi)\sim\varrho}[\mathcal I_w(z,\xi)]\bigr)^{-1}\right]_{zz}
 =((\log T)Z^{-1}+t\Sigma_\delta^{-1})^{-1}
 +O\!\left(\frac{T^{-a}+t/(\log T)}{(\log T+t)^2}\right).
\]
The remainder follows from
\(A^{-1}-B^{-1}=A^{-1}(B-A)B^{-1}\): the information matrices
differ by \(O(T^{-a}+t/(\log T))\), while both inverses have
operator norm \(O((\log T+t)^{-1})\).
Since \(W_{t,T}\) is uniformly bounded, summing the terms
\(t\le\tau_T\) in the van Trees lower bound
\eqref{eq:causal-generic-van-trees} gives
\[
\begin{aligned}
 &\sum_{t=0}^{\tau_T}\tr\!\left(
 \left[\bigl(\mathcal I_\varrho+
 t\E_{(z,\xi)\sim\varrho}[\mathcal I_w(z,\xi)]\bigr)^{-1}\right]_{zz}
 W_{t,T}\right)\\
 &\quad=\sum_{t=0}^{\tau_T}\tr\!\left[
 W_{t,T}((\log T)Z^{-1}+t\Sigma_\delta^{-1})^{-1}\right]
 +O\!\left(\sum_{t=0}^{\tau_T}
 \frac{T^{-a}+t/(\log T)}{(\log T+t)^2}\right).
\end{aligned}
\]
To bound the summed remainder, first note that
\(T^{-a}\sum_{t=0}^{\tau_T}(\log T+t)^{-2}
\le T^{-a}(\tau_T+1)/(\log T)^2=O(T^{-a})\).
For the other contribution, the \(t=0\) term is zero, so
\(t/(\log T+t)^2\le1/(\log T+t)\) and comparison with the integral
of the decreasing function \(u\mapsto1/(\log T+u)\) give
\[
 \frac{1}{\log T}\sum_{t=0}^{\tau_T}\frac{t}{(\log T+t)^2}
 \le\frac{1}{\log T}\int_0^{\tau_T}\frac{du}{\log T+u}
 =\frac{\log(1+\tau_T/(\log T))}{\log T}.
\]
Since \(\tau_T=\lceil(\log T)^2\rceil\), the logarithm is
\(O(\log\log T)\). The accumulated error is therefore at most
\(C\sum_{t=0}^{\tau_T}(T^{-a}+t/(\log T))/(\log T+t)^2
=O(\log\log T/(\log T))=o(1)\).
The same weight-convergence argument as in the proof of
Theorem~\ref{thm:asymptotic-affine} permits replacing \(W_{t,T}\) by
\(W_\infty\) in the contribution of \(t\le\tau_T\), with error
\(O(q^{T/2}/(\log T))=o(1)\), since \(\tau_T<T/2\) for large \(T\)
and the inverse matrices have operator norm \(O((\log T)^{-1})\).
The sum of the terms with \(t\le\tau_T\) in the lower bound
\eqref{eq:causal-generic-van-trees} is therefore bounded below by
\[
 \sum_{t=0}^{\tau_T}\tr\!\left[
 W_\infty((\log T)Z^{-1}+t\Sigma_\delta^{-1})^{-1}\right]+o(1).
\]
To evaluate this sum, set
\(\Omega:=\Sigma_\delta^{-1/2}Z\Sigma_\delta^{-1/2}\succ0\).
The identity
\[
 ((\log T)Z^{-1}+t\Sigma_\delta^{-1})^{-1}
 =\Sigma_\delta^{1/2}\Omega((\log T)I_d+t\Omega)^{-1}\Sigma_\delta^{1/2}
\]
and cyclicity of the trace allow us to rewrite each summand as
\(\tr[\mathsf W_\delta\Omega((\log T)I_d+t\Omega)^{-1}]\) where
\(\mathsf W_\delta=\Sigma_\delta^{1/2}W_\infty\Sigma_\delta^{1/2}\).
For each eigenvalue \(\lambda>0\) of \(\Omega\), the function
\(u\mapsto\lambda/(\log T+u\lambda)\) is decreasing, and its
integral over \([0,\tau_T+1]\) is
\(\log(1+(\tau_T+1)\lambda/(\log T))\).
The sum over \(0\le t\le\tau_T\) exceeds this integral by a
quantity between zero and \(\lambda/(\log T)\).
Multiplying by the nonnegative diagonal entries of
\(\mathsf W_\delta\) in an eigenbasis of \(\Omega\) and summing,
as in \eqref{eq:asymptotic-matrix-log}, bounds the total error by
\(\tr(\mathsf W_\delta\Omega)/(\log T)
=\tr(W_\infty Z)/(\log T)=O((\log T)^{-1})\).
Thus
\[
 \sum_{t=0}^{\tau_T}\tr[\mathsf W_\delta\Omega((\log T)I_d+t\Omega)^{-1}]
 =\tr[\mathsf W_\delta\log(I_d+(\tau_T+1)\Omega/(\log T))]
 +O((\log T)^{-1}).
\]
To expand the matrix logarithm, factor \((\tau_T+1)/(\log T)\)
out of its argument to obtain
\[
 \log\!\left(I_d+\frac{\tau_T+1}{\log T}\Omega\right)
 =\log\!\left(\frac{\tau_T+1}{\log T}\right)I_d
 +\log\!\left(\Omega+\frac{\log T}{\tau_T+1}I_d\right).
\]
Since \(\tau_T=\lceil(\log T)^2\rceil\), the scalar logarithm is
\(\log\log T+o(1)\), while the second matrix logarithm tends to
\(\log\Omega\) by continuity on the positive definite matrices.
Together with \(\tr\mathsf W_\delta=c_\delta\) and the preceding
\(o(1)\) errors, this gives the completed early-stage bound
\begin{equation}\label{eq:causal-early-expansion}
 \sum_{t=0}^{\tau_T}\tr\!\left(
 \left[\bigl(\mathcal I_\varrho+
 t\E_{(z,\xi)\sim\varrho}[\mathcal I_w(z,\xi)]\bigr)^{-1}\right]_{zz}
 W_{t,T}\right)
 =c_\delta\log\log T+\tr(\mathsf W_\delta\log\Omega)+o(1).
\end{equation}

For \(t>\tau_T\), we use \(\vartheta=(z,\Sigma)\) as coordinates.
The prior is now the joint law of \((z,\Sigma(z,\xi))\) induced by
\((z,\xi)\sim\varrho\), under which \(z\) and \(\Sigma\) are generally
dependent. The conditional observation law is
\(w-\hat\mu\mid(z,\Sigma)\sim\mathcal N(z,\Sigma)\), so \(z\) enters
the likelihood only through the mean.
We first verify the conditions of
Theorem~\ref{thm:multivariate-van-trees} in these coordinates and then
compute the information blocks needed in
\eqref{eq:causal-generic-van-trees}.
We identify \(\Sigma\) with its coefficients
\((\langle\Sigma,E_k\rangle_{\mathrm F})_{k=1}^p\) in the Frobenius
orthonormal basis \(E_1,\ldots,E_p\), so \((z,\Sigma)\) is treated
as a vector in \(\R^{d+p}\) when computing scores and Fisher
information. The map
\((z,\xi)\mapsto(z,\Sigma(z,\xi))\) is smoothly invertible, with
Jacobian determinant \(\varepsilon_T^p\) and inverse
\(\xi_k(z,\Sigma)=\langle\Sigma-\widetilde\Sigma(s),E_k\rangle_{\mathrm F}/\varepsilon_T\).
Thus the joint prior density in these coordinates is
\(\widetilde\varrho(z,\Sigma)
=\rho_T(z)g(\xi(z,\Sigma))/\varepsilon_T^p\).
It is smooth on the bounded open image of
\(\{\|z\|<r\}\times(-1,1)^p\) and vanishes at its boundary.
Because the Jacobian determinant is constant, the transformed prior
score is the original score multiplied by the transpose of the
derivative of the inverse map. That derivative is bounded for each
fixed \(T\), giving
\(\tr\mathcal I_{\widetilde\varrho}\le C_T\tr\mathcal I_\varrho<\infty\).
The observation mean and covariance are affine in \((z,\Sigma)\),
so derivatives of the square root of the conditional history density
are again that square root times polynomials of degree at most two
in \(h_t\), with coefficients bounded on the prior support.
The unchanged bounds on the mean and covariance therefore give the
same integrable Gaussian bound as for \((z,\xi)\), establishing
continuous \(L^2\) differentiability and finite averaged observation
information by the same argument.
The target remains \(M_{t,T}^{1/2}H_{t,T}z\), with the same constant
Jacobian and bounded support, and the joint law of the target and
observations is unchanged. The earlier integrability argument for
policies of finite Bayes risk therefore applies as well.

We now compute the prior information, differentiating its density
with respect to \(z\) at fixed \(\Sigma\).
With \(\xi=\xi(z,\Sigma)\), the chain rule gives
\[
 \nabla_z\log\widetilde\varrho(z,\Sigma)
 =\nabla\log\rho_T(z)
 +\frac{2z}{\varepsilon_T}\sum_{k=1}^p
 \partial_{\xi_k}\log g(\xi)
 \langle\widetilde\Sigma'(s),E_k\rangle_{\mathrm F}.
\]
Using \(\E_{\xi\sim g}[\nabla_\xi\log g]=0\),
\(\mathcal I_\xi=\pi^2I_p\), and independence of \(z,\xi\) in
the original coordinates gives
\[
 (\mathcal I_{\widetilde\varrho})_{zz}
 =\mathcal I_{\rho_T}
 +\frac{4\pi^2}{\varepsilon_T^2}
 \E_{z\sim\rho_T}[\|\widetilde\Sigma'(s)\|_{\mathrm F}^2zz^\top].
\]
Since \(\widetilde\Sigma'\) is uniformly bounded,
\eqref{eq:causal-prior-second-moment} and
\eqref{eq:causal-prior-information} imply
\(\|(\mathcal I_{\widetilde\varrho})_{zz}\|_{\mathrm{op}}
\le C(\log T+\varepsilon_T^{-2}\E_{z\sim\rho_T}\|z\|^2)
=O((\log T)^{3/2})\).
Moreover, \(\xi(-z,\Sigma)=\xi(z,\Sigma)\) and the evenness of
\(\rho_T\) imply
\(\widetilde\varrho(-z,\Sigma)=\widetilde\varrho(z,\Sigma)\).
The \(z\)-score is odd in \(z\), while the evenness of
\(\widetilde\varrho\) makes its covariance score even.
Hence \((\mathcal I_{\widetilde\varrho})_{z\Sigma}=0\), so the prior
information is block diagonal.

For one observation, \(p_\vartheta\) and \(\mathcal I_w(z,\Sigma)\)
now denote the density and Fisher information of
\(w\sim\mathcal N(\hat\mu+z,\Sigma)\) with respect to \((z,\Sigma)\).
The scores are
\(\nabla_z\log p_\vartheta(w)=\Sigma^{-1}X\) and
\(\bigl[\nabla_\vartheta\log p_\vartheta(w)\bigr]_{d+k}
=\frac{1}{2}[X^\top\Sigma^{-1}E_k\Sigma^{-1}X
-\tr(\Sigma^{-1}E_k)]\) for covariance coordinate \(k\), where
\(X=w-\hat\mu-z\sim\mathcal N(0,\Sigma)\) conditional on \((z,\Sigma)\).
Their mixed products vanish under \(X\sim\mathcal N(0,\Sigma)\)
because they are odd in \(X\). The observation information is
therefore also block diagonal, with
\(\bigl[\E_{(z,\Sigma)\sim\widetilde\varrho}
[\mathcal I_w(z,\Sigma)]\bigr]_{zz}
=\E_{(z,\Sigma)\sim\widetilde\varrho}[\Sigma^{-1}]\).

We now derive an expansion of
\(\E_{(z,\Sigma)\sim\widetilde\varrho}[\Sigma^{-1}]\).
For the earlier stages, the argument leading to
\eqref{eq:causal-information-expansions} already gave
\(\E_{(z,\Sigma)\sim\widetilde\varrho}[\Sigma^{-1}]
=\Sigma_\delta^{-1}+O((\log T)^{-1})\).
To obtain the lower bound stated in
Theorem~\ref{thm:asymptotic-causal}, we need a sharper expansion
for use in the sum over \(t>\tau_T\).
The bounded second derivative gives
\(\widetilde\Sigma(s)-\Sigma_\delta
=\widetilde\Sigma'(\delta^2)(s-\delta^2)+O((s-\delta^2)^2)\).
Using \(s-\delta^2=-\|z\|^2-\beta\varepsilon_T\),
\(\E_{\xi\sim g}\xi=0\),
\eqref{eq:causal-prior-second-moment}--\eqref{eq:causal-prior-fourth-moment},
and \(\varepsilon_T=o((\log T)^{-1})\), we obtain
\[
 \E_{(z,\Sigma)\sim\widetilde\varrho}[\Sigma-\Sigma_\delta]
 =-\frac{\tr Z}{\log T}\widetilde\Sigma'(\delta^2)+o((\log T)^{-1}),\quad \E_{(z,\Sigma)\sim\widetilde\varrho}
 [\|\Sigma-\Sigma_\delta\|_{\mathrm F}^2]
 =O((\log T)^{-2}).
\]
To justify the second estimate, use
\(\|\Sigma-\Sigma_\delta\|_{\mathrm F}^2
\le d\|\Sigma-\Sigma_\delta\|_{\mathrm{op}}^2\)
and the earlier bound
\(\|\Sigma(z,\xi)-\Sigma_\delta\|_{\mathrm{op}}
\le C(\|z\|^2+\varepsilon_T)\) to obtain
\(
 \E_{(z,\Sigma)\sim\widetilde\varrho}
 [\|\Sigma-\Sigma_\delta\|_{\mathrm F}^2]
 \le C(\E_{z\sim\rho_T}\|z\|^4+\varepsilon_T^2)
 =O((\log T)^{-2}),
\)
where \eqref{eq:causal-prior-fourth-moment} gives
\(\E_{z\sim\rho_T}\|z\|^4=O((\log T)^{-2})\) and
\(\varepsilon_T^2=(\log T)^{-5/2}\).
Applying \(A^{-1}-B^{-1}=A^{-1}(B-A)B^{-1}\) twice gives the exact
identity
\[
 \Sigma^{-1}
 =\Sigma_\delta^{-1}
 -\Sigma_\delta^{-1}(\Sigma-\Sigma_\delta)\Sigma_\delta^{-1}
 +\Sigma_\delta^{-1}(\Sigma-\Sigma_\delta)\Sigma^{-1}
 (\Sigma-\Sigma_\delta)\Sigma_\delta^{-1}.
\]
The term containing two factors of \(\Sigma-\Sigma_\delta\) has
operator norm at most \(C\|\Sigma-\Sigma_\delta\|_{\mathrm F}^2\),
because the covariance inverses are uniformly bounded.
Jensen's inequality therefore bounds the operator norm of its
expectation by
\(C\E_{(z,\Sigma)\sim\widetilde\varrho}
[\|\Sigma-\Sigma_\delta\|_{\mathrm F}^2]=O((\log T)^{-2})\).
Since \(\Sigma_\delta\) is deterministic, taking expectations gives
\[
 \E_{(z,\Sigma)\sim\widetilde\varrho}[\Sigma^{-1}]
 =\Sigma_\delta^{-1}
 -\Sigma_\delta^{-1}\E_{(z,\Sigma)\sim\widetilde\varrho}
 [\Sigma-\Sigma_\delta]\Sigma_\delta^{-1}
 +O((\log T)^{-2}).
\]
Substituting the expansion of
\(\E_{(z,\Sigma)\sim\widetilde\varrho}[\Sigma-\Sigma_\delta]\)
yields
\begin{equation}\label{eq:causal-late-precision}
 \E_{(z,\Sigma)\sim\widetilde\varrho}[\Sigma^{-1}]
 =\Sigma_\delta^{-1}
 +\frac{\tr Z}{\log T}\Sigma_\delta^{-1}\widetilde\Sigma'(\delta^2)\Sigma_\delta^{-1}
 +o((\log T)^{-1}).
\end{equation}
Since both information matrices are block diagonal, substituting
the bound \(\|(\mathcal I_{\widetilde\varrho})_{zz}\|_{\mathrm{op}}
=O((\log T)^{3/2})\) from above and \eqref{eq:causal-late-precision}
into the inverse in \eqref{eq:causal-generic-van-trees}, now in
\((z,\Sigma)\) coordinates, gives, uniformly for \(t>\tau_T\),
\begin{equation}\label{eq:causal-late-inverse-expansion}
 \left((\mathcal I_{\widetilde\varrho})_{zz}
 +t\E_{(z,\Sigma)\sim\widetilde\varrho}
 [\Sigma^{-1}]\right)^{-1}
 =\frac{\Sigma_\delta}{t}
 -\frac{\tr Z}{t\log T}\widetilde\Sigma'(\delta^2)
 +o\!\left(\frac{1}{t\log T}\right)
 +O\!\left(\frac{(\log T)^{3/2}}{t^2}\right).
\end{equation}
To verify the expansion, fix \(t>\tau_T\) and apply
\(A^{-1}-B^{-1}=A^{-1}(B-A)B^{-1}\) twice to obtain
\[
 A^{-1}=B^{-1}-B^{-1}(A-B)B^{-1}
 +B^{-1}(A-B)A^{-1}(A-B)B^{-1},
\]
with \(A=(\mathcal I_{\widetilde\varrho})_{zz}
+t\E_{(z,\Sigma)\sim\widetilde\varrho}[\Sigma^{-1}]\)
and \(B=t\Sigma_\delta^{-1}\).
Here \(B^{-1}=\Sigma_\delta/t\), while positivity of the prior
information and
\(\E_{(z,\Sigma)\sim\widetilde\varrho}[\Sigma^{-1}]
\succeq\overline\sigma_{\mathcal K}^{-1}I_d\) give
\(A\succeq t\overline\sigma_{\mathcal K}^{-1}I_d\).
Thus \(\|A^{-1}\|_{\mathrm{op}}\le\overline\sigma_{\mathcal K}/t\)
and \(\|B^{-1}\|_{\mathrm{op}}=\|\Sigma_\delta\|_{\mathrm{op}}/t\).
Substituting \eqref{eq:causal-late-precision} into the linear term
gives
\[
 B^{-1}(A-B)B^{-1}
 =\frac{\Sigma_\delta(\mathcal I_{\widetilde\varrho})_{zz}\Sigma_\delta}{t^2}
 +\frac{\tr Z}{t\log T}\widetilde\Sigma'(\delta^2)
 +o\!\left(\frac{1}{t\log T}\right).
\]
The first term has operator norm \(O((\log T)^{3/2}/t^2)\).
By the definitions of \(A\) and \(B\), the expansion
\eqref{eq:causal-late-precision}, whose second term on the right has
operator norm \(O((\log T)^{-1})\), and the bound
\(\|(\mathcal I_{\widetilde\varrho})_{zz}\|_{\mathrm{op}}
=O((\log T)^{3/2})\) give
\(\|A-B\|_{\mathrm{op}}=O((\log T)^{3/2}+t/(\log T))\)
by the triangle inequality.
Submultiplicativity therefore bounds the quadratic term by
\(Ct^{-3}\|A-B\|_{\mathrm{op}}^2
=O((\log T)^3/t^3+1/(t(\log T)^2))\).
Since \(t>\tau_T\ge(\log T)^2\),
dividing the two quadratic contributions by
\((\log T)^{3/2}/t^2\) and \(1/(t\log T)\), respectively, gives
ratios \((\log T)^{3/2}/t\le(\log T)^{-1/2}\) and \(1/(\log T)\).
Both ratios tend to zero uniformly for \(t>\tau_T\), which
justifies absorbing the quadratic term into the stated remainders.
Since \(W_{t,T}\) is uniformly bounded, summing the terms with
\(t>\tau_T\) in \eqref{eq:causal-generic-van-trees} gives
\begin{equation}\label{eq:causal-late-stage-bound}
\begin{aligned}
 &\sum_{t=\tau_T+1}^{T-1}\tr\!\left(
 \left[\bigl(\mathcal I_{\widetilde\varrho}
 +t\E_{(z,\Sigma)\sim\widetilde\varrho}
 [\mathcal I_w(z,\Sigma)]\bigr)^{-1}\right]_{zz}W_{t,T}\right)\\
 &\quad=\sum_{t=\tau_T+1}^{T-1}\frac{1}{t}\tr\!\left[
 W_{t,T}\left(\Sigma_\delta
 -\frac{\tr Z}{\log T}\widetilde\Sigma'(\delta^2)\right)\right]
 +o(1)+O\!\left((\log T)^{3/2}
 \sum_{t=\tau_T+1}^{T-1}\frac{1}{t^2}\right).
\end{aligned}
\end{equation}
The \(o(1)\) term in \eqref{eq:causal-late-stage-bound} comes from
summing the uniform \(o(1/(t\log T))\) remainders in
\eqref{eq:causal-late-inverse-expansion}, since
\((\log T)^{-1}\sum_{t=\tau_T+1}^{T-1}1/t\le1\).
For the prior remainder in \eqref{eq:causal-late-stage-bound},
comparison with the integral of \(u^{-2}\) gives
\[
 (\log T)^{3/2}\sum_{t=\tau_T+1}^{T-1}\frac{1}{t^2}
 \le(\log T)^{3/2}\int_{\tau_T}^\infty\frac{du}{u^2}
 =\frac{(\log T)^{3/2}}{\tau_T}
 =O((\log T)^{-1/2})=o(1).
\]
Since \(\Sigma_\delta\) and \(\widetilde\Sigma'(\delta^2)\) are fixed,
the same weight-convergence argument as in the proof of
Theorem~\ref{thm:asymptotic-affine} permits replacing \(W_{t,T}\) by
\(W_\infty\), with error at most
\(C\sum_{t=\tau_T+1}^{T-1}q^{T-1-t}/t
\le C/(\tau_T(1-q))=o(1)\).
The sum of the terms with \(t>\tau_T\) in the lower bound
\eqref{eq:causal-generic-van-trees}, in \((z,\Sigma)\) coordinates,
is therefore bounded below by
\[
 \sum_{t=\tau_T+1}^{T-1}\frac{1}{t}\tr\!\left[
 W_\infty\left(\Sigma_\delta
 -\frac{\tr Z}{\log T}\widetilde\Sigma'(\delta^2)\right)\right]+o(1).
\]

For the later stages, integral comparison for the decreasing function
\(u^{-1}\) gives
\(\sum_{t=\tau_T+1}^{T-1}1/t
=\log(T/\tau_T)+O(\tau_T^{-1})
=\log T-2\log\log T+o(1)\).
To evaluate \(\tr(W_\infty\widetilde\Sigma'(\delta^2))\), recall that
\(\Sigma_\delta\) solves the covariance maximization
\eqref{eq:causal-covariance-maximization} with \(s=\delta^2\) and
Lagrange multiplier \(\gamma_\delta\) for the squared Bures constraint.
Since \(\Sigma_\delta\succ0\), the derivative with respect to
\(\Sigma\) of the Lagrangian
\(\tr(W_\infty\Sigma)-\gamma_\delta
(\Bures^2(\Sigma,\hat\Sigma)-\delta^2)\)
vanishes at \(\Sigma_\delta\), giving
\(W_\infty=\gamma_\delta\nabla_\Sigma\Bures^2(\Sigma_\delta,\hat\Sigma)\).
Differentiating \(\Bures^2(\widetilde\Sigma(s),\hat\Sigma)=s\) at
\(s=\delta^2\) by the chain rule therefore yields
\[
 \tr(W_\infty\widetilde\Sigma'(\delta^2))
 =\gamma_\delta\tr\!\left[
 \nabla_\Sigma\Bures^2(\Sigma_\delta,\hat\Sigma)
 \widetilde\Sigma'(\delta^2)\right]
 =\gamma_\delta\left.\frac{d}{ds}
 \Bures^2(\widetilde\Sigma(s),\hat\Sigma)\right|_{s=\delta^2}
 =\gamma_\delta.
\]
Together with \(\tr(W_\infty\Sigma_\delta)=c_\delta\) and the harmonic-sum
estimate from above this gives the completed later-stage bound
\begin{equation}\label{eq:causal-late-expansion}
 \sum_{t=\tau_T+1}^{T-1}\tr\!\left(
 \left[\bigl(\mathcal I_{\widetilde\varrho}
 +t\E_{(z,\Sigma)\sim\widetilde\varrho}
 [\mathcal I_w(z,\Sigma)]\bigr)^{-1}\right]_{zz}W_{t,T}\right)
 =c_\delta(\log T-2\log\log T)-\gamma_\delta\tr Z+o(1).
\end{equation}

Combining \eqref{eq:causal-early-expansion} and
\eqref{eq:causal-late-expansion} in the van Trees lower bound, and
using \(\tr Z=\tr(\Sigma_\delta\Omega)\) gives the following lower bound for every fixed
\(Z\succ0\),
\begin{equation}\label{eq:causal-van-trees}
 \liminf_{T\to\infty}\bigl[V_T-c_\delta(\log T-\log\log T)\bigr]
 \ge\tr(\mathsf W_\delta\log\Omega)
       -\gamma_\delta\tr(\Sigma_\delta\Omega).
\end{equation}
As \(Z\) ranges over the positive definite matrices, so does
\(\Omega=\Sigma_\delta^{-1/2}Z\Sigma_\delta^{-1/2}\).
Taking the supremum on the right-hand side of
\eqref{eq:causal-van-trees} therefore yields \(\kappa_\delta\) by
\eqref{eq:asymptotic-constant}.
The matching upper bound from Theorem~\ref{thm:asymptotic-affine} and
\(V_T\le V_T^{\mathrm{lin}}\) give
\(V_T=c_\delta(\log T-\log\log T)+\kappa_\delta+o(1)\)
and \(V_T^{\mathrm{lin}}-V_T=o(1)\).
\end{proof}

\subsection{Proof of Theorem~\ref{thm:coefficient-convergence}}\label{app:proof-coefficient-convergence}

\begin{proof}
Using the formula for $\Lambda^*_t$ in Theorem~\ref{thm:common-drro-reduction}, the coefficient difference
\(\Delta_{t,T}:=H_{t,T}-\Lambda_{t,T}^*\) satisfies
\[
\begin{aligned}
 \Delta_{t,T}
 &=H_{t,T}\bigl[I_d-tZ_{*,T}(\Sigma_{*,T}+tZ_{*,T})^{-1}\bigr]
 =H_{t,T}\Sigma_{*,T}(\Sigma_{*,T}+tZ_{*,T})^{-1}\\
 &=H_{t,T}\Sigma_{*,T}^{1/2}(I_d+t\Sigma_{*,T}^{-1/2}Z_{*,T}\Sigma_{*,T}^{-1/2})^{-1}\Sigma_{*,T}^{-1/2}.
\end{aligned}
\]
Here \((Z_{*,T},\Sigma_{*,T})\) is a maximizing pair in
\eqref{eq:common-drro-minimax}, chosen with
\(\Sigma_{*,T}\succeq\underline\sigma I_d\) which implies
$\Vert \Sigma_{*,T}^{-1/2}\Vert_{\mathrm{op}}\leq \underline{\sigma}^{-1/2}$. 
By feasibility of \((Z_{*,T},\Sigma_{*,T})\) and \eqref{eq:bures-trace-bound}
also $\Vert \Sigma_{*, T}^{1/2}\Vert_{\mathrm{op}}\leq \sqrt{\tr\Sigma_{*,T}}\leq \sqrt{\tr\hat\Sigma}+\delta$.
Also, since $\Sigma_{*,T}^{-1/2}Z_{*,T}\Sigma_{*,T}^{-1/2}\succeq 0$ clearly $(I_d+t\Sigma_{*,T}^{-1/2}Z_{*,T}\Sigma_{*,T}^{-1/2})^{-1}\preceq I_d$
so that by submultiplicativity
\[
\Vert\Delta_{t, T}\Vert_{\mathrm{op}} \leq \underline{\sigma}^{-1/2}(\sqrt{\tr\hat\Sigma}+\delta)\Vert H_{t, T}\Vert_{\mathrm{op}}
\]

Since \(M_{t,T}\succeq\underline m I_m\), we have
\(\underline m H_{t,T}^\top H_{t,T}\preceq
H_{t,T}^\top M_{t,T}H_{t,T}=W_{t,T}\).
Assumption~\ref{ass:asymptotic-weight-convergence} therefore gives
\(\|H_{t,T}\|_{\mathrm{op}}^2 = \|H_{t, T}^\top H_{t, T}\|_{\mathrm{op}}
 \le\frac{\|W_{t,T}\|_{\mathrm{op}}}{\underline m}
 \le\frac{\|W_\infty\|_{\mathrm{op}}+C_W}{\underline m}\).
Thus the gains \(\Lambda_{t,T}^*=H_{t,T}-\Delta_{t,T}\) are uniformly
bounded.

To bound the coefficient bias, we start by deriving a bound on the sum $\sum_{t=1}^{T-1}
 \tr(\Delta_{t,T}^\top M_{t,T}\Delta_{t,T})$.
To do so we test the DRRO controller on the
\(d\) feasible laws
\(\mathcal N(\hat\mu+\delta e_j,\hat\Sigma)\), where \(e_j\) are the
standard basis vectors of \(\R^d\).
With the DRRO optimal choice \(F_{ts}=\Lambda_{t,T}^*/t\), the regret formula
\eqref{eq:reduced-regret-proof} at \(z=\delta e_j\) and
\(\Sigma=\hat\Sigma\) becomes
\[
 \Reg(F;\hat\mu+\delta e_j,\hat\Sigma)
 =\delta^2e_j^\top W_{0,T}e_j
 +\delta^2\sum_{t=1}^{T-1}
 e_j^\top\Delta_{t,T}^\top M_{t,T}\Delta_{t,T}e_j
 +\sum_{t=1}^{T-1}\frac1t\tr\!\left(
 M_{t,T}\Lambda_{t,T}^*\hat\Sigma(\Lambda_{t,T}^*)^\top\right).
\]
The first and last terms are nonnegative, so
\(\Reg(F;\hat\mu+\delta e_j,\hat\Sigma)
\ge\delta^2\sum_{t=1}^{T-1}
e_j^\top\Delta_{t,T}^\top M_{t,T}\Delta_{t,T}e_j\).
Summing over \(j\), invoking optimality of \(F\), and using \(V_T^{\mathrm{lin}}=O(\log T)\)
by Theorem~\ref{thm:asymptotic-affine} gives
\begin{equation}\label{eq:bound_on_trace_sum}
 \delta^2\sum_{t=1}^{T-1}
 \tr(\Delta_{t,T}^\top M_{t,T}\Delta_{t,T})
 \le\sum_{j=1}^d
 \Reg(F;\hat\mu+\delta e_j,\hat\Sigma)
 \le dV_T^{\mathrm{lin}}=O(\log T).
\end{equation}

We now turn the cumulative bound above into a bound on $\Vert \Delta_{t, T}\Vert$
at an individual stage. Define the shorthand
\(\Psi_{t,T}:=(I_d+t\Sigma_{*,T}^{-1/2}Z_{*,T}\Sigma_{*,T}^{-1/2})^{-1}\) with which
$\Delta_{t, T} = H_{t, T}\Sigma_{*,T}^{1/2}\Psi_{t,T}\Sigma_{*,T}^{-1/2}$
and the scalar quantity \(E_{t,T}:=\tr(\Delta_{t,T}^\top M_{t,T}\Delta_{t,T}\Sigma_{*,T}) =\tr[\Sigma_{*,T}^{1/2}W_{t,T}\Sigma_{*,T}^{1/2}\Psi_{t,T}^2]\).
The uniform bound on $\|\Sigma_{*,T}\|$ and the cumulative coefficient bound \eqref{eq:bound_on_trace_sum} imply
\begin{equation}\label{eq:bound_on_E}
       \sum_{s=1}^{T-1}E_{s,T}
\le\|\Sigma_{*,T}\|_{\mathrm{op}}
\sum_{s=1}^{T-1}\tr(\Delta_{s,T}^\top M_{s,T}\Delta_{s,T})
=O(\log T).
\end{equation}

For fixed \(T\), it holds that
\(\Psi_{t,T}^2\preceq\Psi_{s,T}^2\preceq I_d\) for
\(1\le s\le t<T\).
Moreover, the triangle inequality and
Assumption~\ref{ass:asymptotic-weight-convergence} give
\(\|W_{t,T}-W_{s,T}\|_{\mathrm{op}}
\le C_W(q^{T-1-t}+q^{T-1-s})\le2C_Wq^{T-1-t}\).
Since \(W_{t,T}\succeq0\), replacing \(\Psi_{t,T}^2\) by
\(\Psi_{s,T}^2\) in the trace can only increase its value, so
\[
 E_{t,T}\le E_{s,T}
 +\tr\!\left[(W_{t,T}-W_{s,T})
 \Sigma_{*,T}^{1/2}\Psi_{s,T}^2\Sigma_{*,T}^{1/2}\right]
 \le E_{s,T}+2C_W\tr(\Sigma_{*,T})q^{T-1-t}.
\]
The second inequality uses
\(\tr(\Sigma_{*,T}^{1/2}\Psi_{s,T}^2\Sigma_{*,T}^{1/2})
\le\tr\Sigma_{*,T}\) since $\Psi_{s, T}^2\preceq I_d$.
Averaging over \(1\le s\le t\), using
\(\sum_{s=1}^{T-1}E_{s,T}=O(\log T)\) from \eqref{eq:bound_on_E}, and applying the lower bounds
on \(M_{t,T}\) and \(\Sigma_{*,T}\) gives
\[
 \underline m\,\underline\sigma\|\Delta_{t,T}\|_{\mathrm F}^2
 \le E_{t,T}
 \le\frac1t\sum_{s=1}^tE_{s,T}
 +2C_W\tr(\Sigma_{*,T})q^{T-1-t}
 \le C\left(\frac{\log T}{t}+q^{T-1-t}\right),
\]
where \(C\) is independent of \(t,T\).
At \(t=t_T=\lfloor\rho T\rfloor\), both terms tend to zero,
proving the coefficient convergence.

Finally, fix an admissible law with moments \((\mu,\Sigma)\).
The action decomposition in Remark~\ref{rem:nominal-empirical}, uniform
boundedness of \(\Lambda_{t,T}^*\), and the strong law of large numbers
give almost-sure convergence at the same state.
The sampling error is centered, so its cross term with the deterministic
bias vanishes and
\[
 \E\|u_{t_T,T}^{\mathrm{DRRO}}(x)-u_{t_T,T}^*(x)\|^2
 =\frac1{t_T}\tr\!\left(
 \Lambda_{t_T,T}^*\Sigma(\Lambda_{t_T,T}^*)^\top\right)
 +\|\Delta_{t_T,T}(\mu-\hat\mu)\|^2\longrightarrow0.
\]
\end{proof}

\subsection{Proof of Counterexample~\ref{thm:dro-coefficient-nonconvergence}}\label{app:proof-dro-coefficient-nonconvergence}

\begin{proof}
Write \(\Sigma=\sigma^2\) for the stage variance, so feasibility is
\(\mu^2+(\sigma-1)^2\le1\), with \(\sigma\ge0\).
Since \(x_{t+1}=u_t+w_t\) and \(x_0=0\), completing the square gives
\begin{equation}\label{eq:dro-example-cost-regret}
 J(\pi;\mu,\sigma^2)
 =T\left(\sigma^2+\frac{\mu^2}{2}\right)
   +2\sum_{t=0}^{T-1}\E\left(u_t+\frac{\mu}{2}\right)^2.
\end{equation}
For a known law, every nonnegative square is minimized by
\(u_t^*=-\mu/2\). Thus the first term is the oracle cost and the
sum of squares is regret, for every causal policy.

To prove DRO optimality over all causal policies, consider the feasible
law \(\mathcal N(0,4)\). Equation~\eqref{eq:dro-example-cost-regret}
gives the lower bound on the worst-case cost \(\mathcal C_{\mathrm{wc}}(\pi;\mathcal P)\geq J(\pi;0,4)=4T+2\sum_t\E u_t^2\ge4T\) for any policy $\pi$.
The zero policy attains this lower bound over the entire ambiguity set:
feasibility implies \(0\le\sigma\le2\) and
\(\mu^2+\sigma^2\le2\sigma\le4\), so its worst-case cost is
\(4T\). Any optimal affine policy must have \(\E u_t^2=0\) under
\(\mathcal N(0,4)\) at every stage. Because the Gaussian history has
full support, an affine control can vanish almost surely only if all its
coefficients vanish. This proves uniqueness in the affine class.
The regret of the zero policy is \(T\mu^2/2\), whose maximum is
\(T/2\), attained at \((\mu,\sigma)=(1,1)\).
Its distance from the oracle policy is \(|\mu|/2\) at every stage.

For DRRO, the Riccati gains are \(K_{t,T}=0\),
\(H_{t,T}=-1/2\), and \(M_{t,T}=2\), so \(W_{t,T}=W_\infty=1/2\).
Theorem~\ref{thm:common-drro-reduction} supplies an optimal moment pair
with \(\Sigma_{*,T}\ge1\) and recovers exactly the policy in the
statement. The covariance and control-weight lower bounds in
Theorem~\ref{thm:coefficient-convergence} hold with
\(\underline\sigma=1\) and \(\underline m=2\), giving the claimed
almost-sure action convergence.
The covariance support problem \eqref{eq:asymptotic-covariance-support} has \(\Sigma_\delta=4\),
\(c_\delta=2\), and \(\gamma_\delta=1\).
The scalar formula following \eqref{eq:asymptotic-constant} gives
\(\kappa_\delta=-2\log2-2\), so
Theorems~\ref{thm:asymptotic-affine} and~\ref{thm:asymptotic-causal}
give the stated DRRO regret expansion.

It remains to relate worst-case cost to worst-case regret, because the
two criteria may be maximized at different laws.
Write \(\mathcal A_T,\mathcal B_T\) for the coefficients in
\eqref{eq:wc-regret-coefficients} at the recovered DRRO policy and
horizon \(T\), with \(F_{ts}=\Lambda_{t,T}^*/t\).
With \(H_{t,T}=-1/2\), Theorem~\ref{thm:common-drro-reduction} gives
\(\Lambda_{t,T}^*=-\frac{1}{2}\frac{tZ_{*,T}}{tZ_{*,T}+\Sigma_{*,T}}\),
where \(Z_{*,T}\ge0\) and \(\Sigma_{*,T}\ge1\).
Thus, \(-1/2\le\Lambda_{t,T}^*\le0\) and so \(\mathcal A_T\ge0\) and \(0<\mathcal B_T\le T/2\).
Equation~\eqref{eq:wc-fixed-regret} for the regret specializes to
\(\Reg(F;\mu,\sigma^2)=\mathcal B_T\mu^2+\mathcal A_T\sigma^2\).
Adding the oracle cost from \eqref{eq:dro-example-cost-regret} gives
\(J(\pi^{\mathrm{DRRO}};\mu,\sigma^2)
 =\left(\frac T2+\mathcal B_T\right)\mu^2
   +(T+\mathcal A_T)\sigma^2.\)
The coefficient of \(\mu^2\) in $ J(\pi^{\mathrm{DRRO}};\mu,\sigma^2)$ is no larger than that of
\(\sigma^2\). The bound \(\mu^2+\sigma^2\le4\) therefore shows that
cost is maximized at \((\mu,\sigma)=(0,2)\), giving the exact identity
\(\mathcal C_{\mathrm{wc}}(\pi^{\mathrm{DRRO}};\mathcal P)
=4T+4\mathcal A_T\).
To obtain the stated worst-case cost expansion from the regret expansion,
it remains to show that \(V_T^{\mathrm{lin}}-4\mathcal A_T=o(1)\),
which gives \(\mathcal C_{\mathrm{wc}}(\pi^{\mathrm{DRRO}};\mathcal P)
=4T+V_T^{\mathrm{lin}}+o(1)\).

The lifting in Theorem~\ref{thm:common-drro-reduction} applied to the regret 
formula  \(\Reg(F;\mu,\sigma^2)=\mathcal B_T\mu^2+\mathcal A_T\sigma^2\) replaces
\(\mu^2\) by \(Z\) and \(\sigma^2\) by \(\Sigma\), giving
\(\mathcal L_T(\Lambda^*;Z,\Sigma)=\mathcal B_TZ+\mathcal A_T\Sigma\).
By the minimax identity \eqref{eq:common-drro-minimax} and optimality
of \(\Lambda^*\), the pair \((Z_{*,T},\Sigma_{*,T})\) maximizes
this expression over \(Z,\Sigma\ge0\) subject to
\(Z+(\sqrt\Sigma-1)^2\le1\), with value \(V_T^{\mathrm{lin}}\).
Moreover, \(Z_{*,T}>0\), because \(\mathcal F_T(0,\Sigma)=0\), whereas
\((Z,\Sigma)=(1,1)\) is feasible and has positive value.
Set \(\sigma_{*,T}:=\sqrt{\Sigma_{*,T}}\in[1,2)\).
Since \(\mathcal B_T>0\), maximizing over \(Z\) gives
\(Z=1-(\sigma-1)^2\), so
\(\sigma_{*,T}\) maximizes
\(2\mathcal B_T\sigma+(\mathcal A_T-\mathcal B_T)\sigma^2\) on
\([0,2]\). It lies in the interior of this interval. The first-order optimality condition
gives \(\mathcal B_T=(\mathcal B_T-\mathcal A_T)\sigma_{*,T}\).
Evaluating the quadratic at its maximizer and using the first-order
condition gives \(V_T^{\mathrm{lin}}=(\mathcal B_T-\mathcal A_T)\sigma_{*,T}^2\).
The same condition gives
\(\mathcal A_T=(\mathcal B_T-\mathcal A_T)(\sigma_{*,T}-1)\).
Subtracting four times the second identity from the first and factoring yields
\(V_T^{\mathrm{lin}}-4\mathcal A_T
 =(\mathcal B_T-\mathcal A_T)(2-\sigma_{*,T})^2\).
To bound the right-hand side, the feasible law with
\((\mu,\sigma)=(1,1)\) gives
\(\mathcal B_T\le\mathcal A_T+\mathcal B_T
\le V_T^{\mathrm{lin}}=O(\log T)\).
Evaluating \eqref{eq:common-drro-concave-objective} at the optimal pair
gives the exact expression
\(V_T^{\mathrm{lin}}=Z_{*,T}/2+\frac{1}{2}\sum_{t=1}^{T-1}
\frac{Z_{*,T}\Sigma_{*,T}}{tZ_{*,T}+\Sigma_{*,T}}\).
To upper bound this expression, we use
\(tZ_{*,T}/(tZ_{*,T}+\Sigma_{*,T})\le1\), so each fraction in the sum
is at most \(\Sigma_{*,T}/t\).
Thus, the expansion of \(V_T^{\mathrm{lin}}\) from
Theorem~\ref{thm:asymptotic-causal} together with this upper bound gives
\[
 2(\log T-\log\log T)-2\log2-2+o(1)=V_T^{\mathrm{lin}}
 \le\frac{Z_{*,T}}2+
       \frac{\Sigma_{*,T}}2\sum_{t=1}^{T-1}\frac1t
 =\frac{\Sigma_{*,T}}2\log T+O(1).
\]
Comparing the terms proportional to \(\log T\) gives
\(4-\Sigma_{*,T}=O(\log\log T/\log T)\), with
\(4-\Sigma_{*,T}\ge0\) by feasibility.
Since \(2-\sigma_{*,T}=(4-\Sigma_{*,T})/(2+\sigma_{*,T})\), we obtain
\(2-\sigma_{*,T}=O(\log\log T/\log T)\).
Together with \(\mathcal B_T=O(\log T)\), this gives
\(0\le V_T^{\mathrm{lin}}-4\mathcal A_T
=O((\log\log T)^2/\log T)=o(1)\).
Substituting into
\(\mathcal C_{\mathrm{wc}}(\pi^{\mathrm{DRRO}};\mathcal P)=4T+4\mathcal A_T\)
proves the stated worst-case cost expansion.
\end{proof}

\section{Proofs for Section~\ref{sec:frank-wolfe}}\label{app:fw-proofs}

\subsection{Proof of Theorem~\ref{thm:fw-oracle}}\label{app:proof-fw-oracle}

\begin{proof}
Introducing a multiplier \(\nu\ge0\) for the uncertainty budget in
\eqref{eq:fw-oracle} gives the dual function
\begin{equation}\label{eq:fw-dual-function}
 \varphi(\nu):=\nu\delta^2+
 \sup_{Z,\Sigma\succeq0}\left\{\tr((U-\nu I_d)Z)
       +\tr(W\Sigma)-\nu\Bures^2(\Sigma,\hat\Sigma)\right\}.
\end{equation}
Problem~\eqref{eq:fw-oracle} is convex and admits the strictly feasible point
\((Z,\Sigma)=(\delta^2I_d/(2d),\hat\Sigma)\). Slater's condition
therefore gives strong duality \(p=\min_{\nu\ge0}\varphi(\nu)\).

For fixed \(\nu\), the terms involving \(Z\) and \(\Sigma\) can be
maximized separately. The maximization over \(Z\) gives
\begin{equation*}
 \sup_{Z\succeq0}\tr((U-\nu I_d)Z)
 =\begin{cases}
 0,&\nu I_d\succeq U,\\
 +\infty,&\text{otherwise}.
 \end{cases}
\end{equation*}
When the supremum is finite, its maximizers are exactly the matrices
\(Z\succeq0\) satisfying \((\nu I_d-U)Z=0\).

For the covariance term, \(W=0\) gives
\(\sup_{\Sigma\succeq0}-\nu\Bures^2(\Sigma,\hat\Sigma)=0\),
with unique maximizer \(\Sigma=\hat\Sigma\) for \(\nu>0\).
For \(\nu=0\), every \(\Sigma\succeq0\) is a maximizer.
If \(W\ne0\), Theorem~\ref{thm:bures-linear-max} applied to
\eqref{eq:bures-penalized} with \(A=W\) gives a finite value if and only if
\(\nu>\lambda_{\max}(W)\), with unique maximizer
\(\Sigma_\nu\) from \eqref{eq:fw-oracle-covariance}.
Thus, for \(W=0\), the dual objective \(\nu\delta^2\) is minimized
at \(\nu=\lambda_{\max}(U)\), giving
\eqref{eq:fw-zero-covariance-gradient}.
For \(W\ne0\), the dual problem is \eqref{eq:fw-scalar-dual}, with
the objective function \eqref{eq:fw-scalar-function}.
Here, by abuse of notation, we denote by \(\varphi\) the finite function
that agrees with the dual function defined in \eqref{eq:fw-dual-function}
on its effective domain, given by \(\nu\ge\lambda_{\max}(U)\) and
\(\nu>\lambda_{\max}(W)\).
Except for clipping the minimizer at \(\lambda_{\max}(U)\), the scalar
minimization coincides with that in
\cite[Supplement, Section~A.3]{shafieezadeh2018kalman}.
Using the eigenbasis in the theorem, the function and its first two derivatives
simplify to
\begin{equation*}
\begin{aligned}
 \varphi(\nu)&=\nu\delta^2+
       \sum_{i=1}^d\frac{\nu w_i}{\nu-w_i}v_i^\top\hat\Sigma v_i,\\
 \varphi'(\nu)&=\delta^2-
       \sum_{i=1}^d\frac{w_i^2}{(\nu-w_i)^2}v_i^\top\hat\Sigma v_i,
       \qquad \varphi''(\nu)=2\sum_{i=1}^d\frac{w_i^2}{(\nu-w_i)^3}
       v_i^\top\hat\Sigma v_i>0.
\end{aligned}
\end{equation*}
The derivative in \eqref{eq:fw-root-equation} increases strictly from
\(-\infty\) to \(\delta^2\) on \((w_1,\infty)\), so it has the unique zero
\(\nu_\delta\). Enforcing \(\nu\ge\lambda_{\max}(U)\) gives
\begin{equation}\label{eq:fw-clipped-multiplier}
 \nu_*=\max\{\lambda_{\max}(U),\nu_\delta\},\qquad
 p=\varphi(\nu_*).
\end{equation}

The optimal \(Z\) and \(\Sigma\) from \(\nu_*\) can then be recovered using the
Lagrangian maximizers and complementary slackness.
For \(W\ne0\), the optimal covariance is \(\Sigma=\Sigma_{\nu_*}\) from
\eqref{eq:fw-oracle-covariance}. Because \(\nu_*>\lambda_{\max}(W)>0\), complementary
slackness requires an optimal \(Z\succeq0\) to satisfy
\[
 (\nu_*I_d-U)Z=0,\qquad
 \tr Z+\Bures^2(\Sigma_{\nu_*},\hat\Sigma)=\delta^2.
\]
Substituting the covariance \eqref{eq:fw-oracle-covariance} into the
squared Bures distance gives
\begin{equation}\label{eq:fw-oracle-bures}
\begin{aligned}
 \Bures^2(\Sigma_\nu,\hat\Sigma)
 &=\tr\bigl((\nu(\nu I_d-W)^{-1}-I_d)\hat\Sigma(\nu(\nu I_d-W)^{-1}-I_d)\bigr)\\
 &=\sum_{i=1}^d\frac{w_i^2}{(\nu-w_i)^2}v_i^\top\hat\Sigma v_i
 =\delta^2-\varphi'(\nu).
\end{aligned}
\end{equation}
The second equality expands the trace in the eigenbasis of \(W\).
The last equality uses the expression for \(\varphi'(\nu)\).
The second complementary-slackness condition therefore becomes
\(\tr Z=\varphi'(\nu_*)\).
The matrices \(Z_\nu\) in \eqref{eq:fw-oracle-mean} are positive semidefinite
for \(\nu\ge\nu_*\) because \(\varphi'(\nu)\ge0\).
It remains to verify the first complementary-slackness condition for \(Z=Z_{\nu_*}\).
If \(\nu_*>\lambda_{\max}(U)\), it is an interior minimizer of
\(\varphi\), so \(\varphi'(\nu_*)=0\) and \(Z_{\nu_*}=0\).
If \(\nu_*=\lambda_{\max}(U)\), optimality at the left endpoint gives
\(\varphi'(\nu_*)\ge0\), and \((\nu_*I_d-U)v=0\) because \(v\) is a top
eigenvector of \(U\). For \(W=0\), the pair in
\eqref{eq:fw-zero-covariance-gradient} is feasible and has objective value
\(\delta^2\lambda_{\max}(U)\), so it is optimal.
The maximizing matrix \(Z_{\nu_*}\) has rank at most one, whereas the outer iterate
\(Z_k\) need not.
The spectral bound in \eqref{eq:bures-response-radius} gives
\(\Sigma_\nu\succeq\underline\sigma I_d\) for \(W\ne0\) and
\(\nu\ge\nu_*\). For \(W=0\), the same bound follows from
\(\Sigma_\nu=\hat\Sigma\).
For \(W\ne0\), \cite[Supplement, Lemma~A.3]{shafieezadeh2018kalman}
gives
\begin{equation*}
 w_1\left(1+\frac{\sqrt{v_1^\top\hat\Sigma v_1}}{\delta}\right)
 \le\nu_\delta\le
 w_1\left(1+\frac{\sqrt{\tr\hat\Sigma}}{\delta}\right).
\end{equation*}
Clipping the endpoints using \eqref{eq:fw-clipped-multiplier} yields
\eqref{eq:fw-root-bracket}. Since \(\varphi'\) is strictly increasing,
the minimizer is the left endpoint when its derivative is nonnegative
there, and otherwise the unique zero within the interval.
\end{proof}

\subsection{Proof of Lemma~\ref{lem:fw-oracle-bisection}}\label{app:proof-fw-oracle-bisection}

\begin{proof}
Suppose \(W\ne0\). If \(\varphi'\) is nonnegative at the left
endpoint, Theorem~\ref{thm:fw-oracle} shows that the left endpoint is optimal
and the claims hold without bisection.
Otherwise, bisection preserves \(\bar\nu_N\ge\nu_*\) and
\(\varphi'(\bar\nu_N)\ge0\), so \(\bar\nu_N\) is dual feasible.
By \eqref{eq:fw-oracle-bures}, the corresponding pair
\((Z_{\bar\nu_N},\Sigma_{\bar\nu_N})\) belongs to \(\mathcal U_\delta^{\mathrm{lift}}\).
The spectral bound in \eqref{eq:bures-response-radius} gives
\(\Sigma_{\bar\nu_N}\succeq\underline\sigma I_d\).
We next express the gap \(\overline p_N-\underline p_N\).
The primal value can be written as
\[
 \underline p_N=\tr(UZ_{\bar\nu_N})+\tr(W\Sigma_{\bar\nu_N})
 =\tr(W\Sigma_{\bar\nu_N})+\lambda_{\max}(U)\varphi'(\bar\nu_N)\le p,
\]
where the second equality uses \(Z_{\bar\nu_N}=\varphi'(\bar\nu_N)vv^\top\).
Further, the dual feasible value can be written as
\[
\begin{aligned}
 \overline p_N&=\varphi(\bar\nu_N)=\bar\nu_N\delta^2+\tr(W\Sigma_{\bar\nu_N})
       -\bar\nu_N\Bures^2(\Sigma_{\bar\nu_N},\hat\Sigma)
       =\tr(W\Sigma_{\bar\nu_N})+\bar\nu_N\varphi'(\bar\nu_N)\ge p,
\end{aligned}
\]
where the second equality uses \(\bar\nu_N I_d\succeq U\) and that
\(\Sigma_{\bar\nu_N}\) maximizes the covariance term over \(\Sigma\succeq0\) in
\eqref{eq:fw-dual-function}. The third equality uses
\eqref{eq:fw-oracle-bures} at \(\bar\nu_N\).
Subtracting the primal value from the dual value gives \eqref{eq:fw-oracle-gap}.

Write \([\ell_0,b_0]\) for the initial interval in
\eqref{eq:fw-root-bracket}, and \([\ell_N,b_N]\) for the interval after
\(N\) halvings, so \(\bar\nu_N=b_N\). If \(\ell_0=b_0\), then
\(\bar\nu_N=\nu_*\) and \eqref{eq:fw-oracle-gap} is zero.
Suppose \(\ell_0<b_0\). Then
\[
 b_0=w_1\left(1+\frac{\sqrt{\tr\hat\Sigma}}{\delta}\right),\qquad 0<b_0-\ell_0
 \le\frac{w_1}{\delta}
 \left(\sqrt{\tr\hat\Sigma}-\sqrt{v_1^\top\hat\Sigma v_1}\right)
 \le\frac{w_1\sqrt{\tr\hat\Sigma}}{\delta}.
\]
The first equality holds because otherwise both clipped endpoints would
equal \(\lambda_{\max}(U)\). The interval width bound holds because
clipping both endpoints cannot increase their difference.

By definition, \(\varphi'(\nu_\delta)=0\). Thus
\eqref{eq:fw-root-equation} gives
\[
 \delta^2
 =\sum_{i=1}^d\frac{w_i^2}{(\nu_\delta-w_i)^2}
        v_i^\top\hat\Sigma v_i
 \ge\frac{w_1^2v_1^\top\hat\Sigma v_1}{(\nu_\delta-w_1)^2}
 \ge\frac{w_1^2\underline\sigma}{(\nu_\delta-w_1)^2}.
\]
Taking square roots gives
\(\nu_\delta-w_1\ge w_1\sqrt{\underline\sigma}/\delta\).
Since \(\nu_\delta-w_i\ge\nu_\delta-w_1\), again using \(\varphi'(\nu_\delta)=0\) and \eqref{eq:fw-root-equation} gives
\[
 \varphi''(\nu_\delta)
 =2\sum_{i=1}^d\frac{w_i^2v_i^\top\hat\Sigma v_i}
                         {(\nu_\delta-w_i)^3} \le\frac{2}{\nu_\delta-w_1}
       \sum_{i=1}^d\frac{w_i^2v_i^\top\hat\Sigma v_i}
                         {(\nu_\delta-w_i)^2}
 =\frac{2\delta^2}{\nu_\delta-w_1}.
\]
Every summand in \(\varphi''\) decreases with \(\nu\), so
\(\varphi''(\nu)\le\varphi''(\nu_\delta)\) for
\(\nu\ge\nu_*\ge\nu_\delta\). For \(\nu_*\le\nu\le b_0\),
monotonicity gives \(\varphi'(\nu)\ge\varphi'(\nu_*)\ge0\).
Equation \eqref{eq:fw-root-equation} gives \(\varphi'(\nu)\le\delta^2\)
because every term subtracted from \(\delta^2\) is nonnegative.
Since \(\nu\ge\nu_*\ge\lambda_{\max}(U)\ge0\), we also have
\(0\le\nu-\lambda_{\max}(U)\le\nu\le b_0\). Therefore, combining all of the above bounds gives
\[
\begin{aligned}
 0\le\frac{d}{d\nu}
   \bigl[(\nu-\lambda_{\max}(U))\varphi'(\nu)\bigr]
 &=\varphi'(\nu)+(\nu-\lambda_{\max}(U))\varphi''(\nu) \le\delta^2+\frac{2\delta^2b_0}{\nu_\delta-w_1}\\
 &\le\delta^2\left(1+
       2\frac{\delta+\sqrt{\tr\hat\Sigma}}{\sqrt{\underline\sigma}}
       \right).
\end{aligned}
\]
The first inequality holds because the expanded derivative is nonnegative because \(\varphi'(\nu)\ge0\),
\(\nu-\lambda_{\max}(U)\ge0\), and \(\varphi''(\nu)\ge0\) by convexity.
The product \((\nu_*-\lambda_{\max}(U))\varphi'(\nu_*)\) is zero.
Using \eqref{eq:fw-oracle-gap} and \(\bar\nu_N=b_N\), integrating the derivative
bound from \(\nu_*\) to \(b_N\), and using \(\nu_*\in[\ell_N,b_N]\), gives
\begin{equation}\label{eq:fw-integrated-gap-bound}
\begin{aligned}
 \overline p_N-\underline p_N
 &=(b_N-\lambda_{\max}(U))\varphi'(b_N)\\
 &=\int_{\nu_*}^{b_N}\bigl[\varphi'(\nu)+(\nu-\lambda_{\max}(U))\varphi''(\nu)\bigr]\,d\nu\\
 &\le\delta^2\left(1+
       2\frac{\delta+\sqrt{\tr\hat\Sigma}}{\sqrt{\underline\sigma}}
       \right)(b_N-\nu_*) \le\delta^2\left(1+
       2\frac{\delta+\sqrt{\tr\hat\Sigma}}{\sqrt{\underline\sigma}}
       \right)(b_0-\ell_0)2^{-N}\\
 &\le w_1\delta\sqrt{\tr\hat\Sigma}\left(1+
       2\frac{\delta+\sqrt{\tr\hat\Sigma}}{\sqrt{\underline\sigma}}
       \right)2^{-N}.
\end{aligned}
\end{equation}

Feasibility gives
\(\|Z_k\|_{\mathrm{op}}\le\tr Z_k\le\delta^2\), and the covariance
floor gives \(Z_k+\Sigma_k/t\succeq(\underline\sigma/t)I_d\).
Consequently,
\(\|(Z_k+\Sigma_k/t)^{-1}\|_{\mathrm{op}}\le t/\underline\sigma\).
Using the covariance-gradient formula \eqref{eq:fw-covariance-gradient},
\[
 w_1\le\tr W_k
 =\sum_{t=1}^{T-1}\frac1t
   \left\|M_t^{1/2}H_tZ_k(Z_k+\Sigma_k/t)^{-1}\right\|_{\mathrm F}^2 \le\frac{\delta^4}{\underline\sigma^2}
       \sum_{t=1}^{T-1}t\,\tr(H_t^\top M_tH_t).
\]
Substituting this bound for \(w_1\) in \eqref{eq:fw-integrated-gap-bound} proves
\eqref{eq:fw-bisection-gap-bound}. Since \(W\ne0\), \(D_{\mathrm{bis}}>0\).
For \(\rho>0\), solving
\(D_{\mathrm{bis}}\,2^{-N}\le\rho\)
for the smallest nonnegative integer \(N\) gives
\eqref{eq:fw-bisection-count}.
For \(W=0\), the explicit pair in
\eqref{eq:fw-zero-covariance-gradient} has
\(\overline p_0=\underline p_0=p\), so no bisection is needed.
\end{proof}

\subsection{Proof of Theorem~\ref{thm:fw-convergence}}\label{app:proof-fw-convergence}\label{app:fw-proof}

The curvature constant of a differentiable convex function \(f\) over a
compact convex set \(D\) is \cite[Eq.~(3)]{jaggi2013}
\[
 C_f:=\sup_{\substack{x,s\in D\\0<\theta\le1}}\frac{2}{\theta^2}
 \Bigl[f(x+\theta(s-x))-f(x)
       -\theta\langle\nabla f(x),s-x\rangle\Bigr].
\]

\begin{lemma}[Curvature Bound]\label{lem:fw-curvature}
Suppose \(\hat\Sigma\succ0\) and \(\delta>0\).
The constant \(\mathcal C\) from \eqref{eq:fw-curvature-bound} is an
upper bound on the curvature of \(-\mathcal F_T\) over
\(\{(Z,\Sigma)\in\mathcal U_\delta^{\mathrm{lift}}:
\Sigma\succeq\underline\sigma I_d\}\).
\end{lemma}

\begin{proof}
The trace bound \eqref{eq:bures-trace-bound} gives
\(\tr\Sigma\le\overline\sigma\) for every feasible covariance.
Every \((Z,\Sigma)\in\mathcal U_\delta^{\mathrm{lift}}\) with
\(\Sigma\succeq\underline\sigma I_d\) satisfies
\(0\preceq Z\preceq\delta^2I_d\) and
\(\underline\sigma I_d\preceq\Sigma\preceq\overline\sigma I_d\).
For a segment \((Z_\theta,\Sigma_\theta)
=(Z,\Sigma)+\theta(\Delta Z,\Delta\Sigma)\), \(0\le\theta\le1\),
between feasible endpoints satisfying the covariance lower bound,
applying the upper bound at one endpoint and the lower bound at the other gives
\(-\delta^2I_d\preceq\Delta Z\preceq\delta^2I_d\) and
\(-(\overline\sigma-\underline\sigma)I_d
\preceq\Delta\Sigma\preceq(\overline\sigma-\underline\sigma)I_d\).
Since \(\Delta Z\) and \(\Delta\Sigma\) are symmetric, their operator norms
are their largest absolute eigenvalues. Hence
\begin{equation}\label{eq:fw-difference-bounds}
 \|\Delta Z\|_{\mathrm{op}}\le\delta^2,\qquad
 \|\Delta\Sigma\|_{\mathrm{op}}\le\overline\sigma-\underline\sigma.
\end{equation}

Along the segment, define
\(\Theta_t:=Z_\theta(Z_\theta+\Sigma_\theta/t)^{-1}\).
Applying the factorization from \eqref{eq:fw-shared-factorization} to \((Z_\theta,\Sigma_\theta)\)
gives \(\Theta_t=\mathsf P\,tE(I_d+tE)^{-1}\mathsf P^{-1}\) and
\(I_d-\Theta_t=\mathsf P(I_d+tE)^{-1}\mathsf P^{-1}\).
The diagonal matrices \(tE(I_d+tE)^{-1}\) and \((I_d+tE)^{-1}\)
have entries \(te_i/(1+te_i)\) and \(1/(1+te_i)\), respectively,
which lie in \([0,1]\) because \(e_i\ge0\).
Both diagonal matrices therefore have operator norm at most one.
Since \(\mathsf P\mathsf P^\top=\Sigma_\theta\), the squared singular values
of \(\mathsf P\) are the eigenvalues of \(\Sigma_\theta\). Hence
\(\|\mathsf P\|_{\mathrm{op}}^2=\lambda_{\max}(\Sigma_\theta)\le\overline\sigma\)
and
\(\|\mathsf P^{-1}\|_{\mathrm{op}}^2=1/\lambda_{\min}(\Sigma_\theta)\le1/\underline\sigma\).
Submultiplicativity bounds the operator norms of \(\Theta_t\) and
\(I_d-\Theta_t\) by
\(\|\mathsf P\|_{\mathrm{op}}\|\mathsf P^{-1}\|_{\mathrm{op}}\).
The preceding eigenvalue bounds therefore give
\begin{equation}\label{eq:fw-theta-bounds}
 \|\Theta_t\|_{\mathrm{op}}\le\sqrt{\overline\sigma/\underline\sigma},\qquad
 \|I_d-\Theta_t\|_{\mathrm{op}}\le\sqrt{\overline\sigma/\underline\sigma}.
\end{equation}
The covariance floor also gives
\begin{equation}\label{eq:fw-inverse-bound}
 \|(Z_\theta+\Sigma_\theta/t)^{-1}\|_{\mathrm{op}}\le t/\underline\sigma.
\end{equation}
Twice differentiating \eqref{eq:common-drro-concave-objective} gives
\begin{equation}\label{eq:fw-second-derivative}
 -\frac{d^2}{d\theta^2}\mathcal F_T(Z_\theta,\Sigma_\theta)
 =2\sum_{t=1}^{T-1}\left\|
 M_t^{1/2}H_t\bigl[(I_d-\Theta_t)\Delta Z
              -\Theta_t\Delta\Sigma/t\bigr]
 (Z_\theta+\Sigma_\theta/t)^{-1/2}\right\|_{\mathrm F}^2.
\end{equation}
Using submultiplicativity, the triangle inequality, equations \eqref{eq:fw-difference-bounds}, \eqref{eq:fw-theta-bounds}, and
\eqref{eq:fw-inverse-bound}, 
and \(\|M_t^{1/2}H_t\|_{\mathrm F}^2=\tr(H_t^\top M_tH_t)\), we obtain
\[
\begin{aligned}
 &2\left\|M_t^{1/2}H_t\bigl[(I_d-\Theta_t)\Delta Z
              -\Theta_t\Delta\Sigma/t\bigr]
 (Z_\theta+\Sigma_\theta/t)^{-1/2}\right\|_{\mathrm F}^2\le\frac{2\overline\sigma t}{\underline\sigma^2}
 \tr(H_t^\top M_tH_t)
 \left(\delta^2+\frac{\overline\sigma-\underline\sigma}{t}\right)^2.
\end{aligned}
\]
Summing over \(t\) in \eqref{eq:fw-second-derivative} shows that
\(0\le-\frac{d^2}{d\theta^2}\mathcal F_T(Z_\theta,\Sigma_\theta)\le\mathcal C\)
with $\mathcal{C}$ as in \eqref{eq:fw-curvature-bound} throughout every feasible segment satisfying the covariance lower bound.
Taylor's theorem applied to \(\theta\mapsto\mathcal F_T(Z_\theta,\Sigma_\theta)\)
therefore gives
\[
\begin{aligned}
 0\le{}&\mathcal F_T(Z,\Sigma)
 +\theta\tr\!\left(\nabla_Z\mathcal F_T(Z,\Sigma)\Delta Z
                  +\nabla_\Sigma\mathcal F_T(Z,\Sigma)\Delta\Sigma\right)-\mathcal F_T(Z_\theta,\Sigma_\theta)
 \le\frac{\mathcal C\theta^2}{2}.
\end{aligned}
\]
For \(\theta>0\), multiplying by \(2/\theta^2\) and taking the supremum
over feasible endpoints satisfying the covariance lower bound and
\(0<\theta\le1\) proves the stated curvature bound.
\end{proof}

\begin{proof}[Proof of Theorem~\ref{thm:fw-convergence}]
Since the pair \((Z_{\bar\nu},\Sigma_{\bar\nu})\) from the approximate
linearization solve is feasible with
\(\Sigma_{\bar\nu}\succeq\underline\sigma I_d\), the initialization
\((Z_0,\Sigma_0)=(0,\hat\Sigma)\) and convex updates preserve feasibility
and \(\Sigma_k\succeq\underline\sigma I_d\) for all \(k\ge0\).
The constant \(\mathcal C\) is an upper bound on the curvature of
\(-\mathcal F_T\), with
curvature understood in the sense of \cite[Eq.~(3)]{jaggi2013}, over
feasible pairs satisfying \(\Sigma\succeq\underline\sigma I_d\), 
by Lemma~\ref{lem:fw-curvature}.
The Frank--Wolfe gap is
\[
 g_k:=\max_{(Z,\Sigma)\in\mathcal U_\delta^{\mathrm{lift}}}
 \left\{\tr(U_k(Z-Z_k))+\tr(W_k(\Sigma-\Sigma_k))\right\}
 =p_k-\tr(U_kZ_k)-\tr(W_k\Sigma_k)=p_k-F_k,
\]
where the last equality uses that \(\mathcal F_T\) is positively
homogeneous of degree one.
The covariance bound established in the proof of Theorem~\ref{thm:fw-oracle}
ensures that restricting to \(\Sigma\succeq\underline\sigma I_d\)
does not change the linearized maxima.
Since \(\rho_k\le\mathcal C/(k+2)\),
\cite[Theorem~2]{jaggi2013} for approximate linear subproblems gives
\begin{equation}\label{eq:fw-convergence}
 \min_{1\le j\le K}g_j\le\frac{27\mathcal C}{2(K+2)}\qquad(K\ge2).
\end{equation}

Using the definitions of \(U_k\) and
\(W_k\) gives, for every \((Z,\Sigma)\in\mathcal U_\delta^{\mathrm{lift}}\),
\(\mathcal L_T(\Lambda^{(k)};Z,\Sigma)
 =\tr(U_kZ)+\tr(W_k\Sigma)\).
Thus, maximizing over \(\mathcal U_\delta^{\mathrm{lift}}\) gives
\[
 p_k=\sup_{(Z,\Sigma)\in\mathcal U_\delta^{\mathrm{lift}}}
       \{\tr(U_kZ)+\tr(W_k\Sigma)\}
       =\max_{(Z,\Sigma)\in\mathcal U_\delta^{\mathrm{lift}}}
       \mathcal L_T(\Lambda^{(k)};Z,\Sigma)
       =\Reg_{\mathrm{wc}}(\pi_k;\mathcal P).
\]
Feasibility of \((Z_k,\Sigma_k)\) in \eqref{eq:common-drro-minimax}
makes \(F_k\) a lower bound on the unknown optimum \(V_T^{\mathrm{lin}}\).
Let \(\overline p_k\) denote the dual feasible value returned at iteration \(k\).
Since \(\pi_k\in\Pi_{\mathrm{lin}}\), the minimum worst-case regret cannot
exceed the value achieved by \(\pi_k\) and so
\[
 F_k\le V_T^{\mathrm{lin}}
 =\min_{\pi\in\Pi_{\mathrm{lin}}}\Reg_{\mathrm{wc}}(\pi;\mathcal P)
 \le\Reg_{\mathrm{wc}}(\pi_k;\mathcal P)=p_k\le\overline p_k.
\]
Thus, the method can stop once \eqref{eq:fw-stopping-criterion} holds,
since the recovered controller satisfies
\[
 0\le\Reg_{\mathrm{wc}}(\pi_k;\mathcal P)
                  -V_T^{\mathrm{lin}}\le\overline p_k-F_k.
\]
Since \(\overline p_k-F_k\le p_k-F_k+\rho_k\) and
\(\rho_k\le\varepsilon/2\), \eqref{eq:fw-convergence} guarantees an
iterate satisfying \eqref{eq:fw-stopping-criterion} whenever
\(K\ge2\) and \(K+2\ge27\mathcal C/\varepsilon\).
Taking \(K=\max\{2,\lceil27\mathcal C/\varepsilon\rceil-2\}\)
therefore proves the stated \(O(1/\varepsilon)\) iteration bound.
\end{proof}

\section{DRO for Common Stage-Law Ambiguity Sets}\label{app:dro}

We consider the DRO version of \eqref{eq:drro-objective} over the same
common stage-law uncertainty set \(\mathcal P\):
\begin{equation*}
 \mathrm{DRO}:\quad\inf_{\pi\in\Pi_{\mathrm c}}
       \sup_{\mathbb P\in\mathcal P}J(\pi;\mathbb P).
\end{equation*}
For policies \(\pi\in\Pi_{\mathrm{aff}}\) of the form
\eqref{eq:affine-residual}, expected cost depends only on the mean
\(\mu\) and covariance \(\Sigma\), so we write \(J(\pi;\mu,\Sigma)\).

\subsection{Affine Reduction}

\begin{theorem}[Common Stage-Law DRO Reduction]\label{thm:common-dro-reduction}
Suppose \(\hat\Sigma\succ0\), \(\Gamma_0\succeq0\), and \(\delta>0\). Set
\(a:=x_0^\top S_0x_0+2x_0^\top P_0\hat\mu+\hat\mu^\top N_0\hat\mu\)
and \(b:=P_0^\top x_0+N_0\hat\mu\), and define
\begin{equation*}
 \mathcal U_\delta^{\mathrm{DRO}}
 :=\left\{(z,Z,\Sigma)\in\R^d\times\mathbb S_+^d\times\mathbb S_+^d:
 Z\succeq zz^\top,\quad
 \tr Z+\Bures^2(\Sigma,\hat\Sigma)\le\delta^2\right\}.
\end{equation*}
The affine DRO value satisfies
\begin{equation}\label{eq:common-dro-minimax}
 \min_{\pi\in\Pi_{\mathrm{aff}}}\sup_{\mathbb P\in\mathcal P}J(\pi;\mathbb P)
 =\max_{(z,Z,\Sigma)\in\mathcal U_\delta^{\mathrm{DRO}}}
       \mathcal F_T^{\mathrm{DRO}}(z,Z,\Sigma),
\end{equation}
where
\begin{equation*}
 \mathcal F_T^{\mathrm{DRO}}(z,Z,\Sigma)
 :=a+2b^\top z+\tr(N_0Z)+\tr(\Gamma_0\Sigma)
       +\mathcal F_T(Z-zz^\top,\Sigma).
\end{equation*}
The objective is concave and admits a maximizer.
A maximizing triple \((z_*,Z_*,\Sigma_*)\) can
be chosen with \(\Sigma_*\succeq\underline\sigma I_d\).
For any such triple, set \(\theta:=\hat\mu+z_*\) and
\begin{equation}\label{eq:common-dro-gains}
 \Lambda_t=H_t(Z_*-z_*z_*^\top)
       (Z_*-z_*z_*^\top+\Sigma_*/t)^{-1},\qquad1\le t<T.
\end{equation}
An optimal affine controller is
\begin{equation}\label{eq:common-dro-controller}
 u_0=K_0x_0+H_0\theta,\qquad
 u_t=K_tx_t+H_t\theta+\Lambda_t(\bar w_{0:t-1}-\theta),\quad1\le t<T.
\end{equation}
At \(\delta=0\), the nominal policy \eqref{eq:common-nominal} is optimal.
\end{theorem}

\begin{proof}
By the definition of regret,
\(J(\pi;\mu,\Sigma)=J^*(\mu,\Sigma)+\Reg(g,F;\mu,\Sigma).\)
The policy parameters \(g,F\) enter \(J\) only through \(\Reg\).
Thus, with \(g\) fixed, the same argument as in the
proof of Theorem~\ref{thm:common-drro-reduction} permits the restriction
\(F_{ts}=\Lambda_t/t\) for \(t\ge1\), where
\(\Lambda_t=\sum_{s<t}F_{ts}\) and \(\Lambda_0=0\).
For \(z=\mu-\hat\mu\), stage-wise independence and the value function representation from
\eqref{eq:common-value} give
\begin{align}
 J(\pi;\mu,\Sigma)
 &=J^*(\hat\mu+z,\Sigma)
 +\sum_{t=0}^{T-1}\normM{g_t+(\Lambda_t-H_t)z}{M_t}
 +\sum_{t=1}^{T-1}\frac1t\tr(M_t\Lambda_t\Sigma\Lambda_t^\top)
 \label{eq:common-dro-fixed-cost}\\
 &=a+2b^\top z+z^\top N_0z+\tr(\Gamma_0\Sigma)
 +\sum_{t=1}^{T-1}\frac1t\tr(M_t\Lambda_t\Sigma\Lambda_t^\top)\notag\\
 &\quad+\sum_{t=0}^{T-1}\Bigl[g_t^\top M_tg_t
 +2g_t^\top M_t(\Lambda_t-H_t)z
 +z^\top(\Lambda_t-H_t)^\top M_t(\Lambda_t-H_t)z\Bigr].
 \label{eq:common-dro-expanded-cost}
\end{align}
We now write \(J(g,\Lambda;z,\Sigma)\) to make the policy dependence explicit.
The affine DRO problem is
\(
 \inf_{g,\Lambda}\max_{(z,\Sigma)\in\mathcal U_\delta^0}
 J(g,\Lambda;z,\Sigma).
\)
For fixed \((g,\Lambda,\Sigma)\), the inner mean problem maximizes a
quadratic over \(\|z\|^2\le\delta^2-\Bures^2(\Sigma,\hat\Sigma)\).
The S-lemma \cite[Appendices~B.1--B.2]{boyd2004} makes the relaxation
obtained by replacing \(zz^\top\) with \(Z\succeq zz^\top\) exact
when the remaining mean budget is positive. At zero budget, the
relaxed constraints force \(z=0\) and \(Z=0\).
Thus the affine DRO value equals
\[
 \inf_{g,\Lambda}
 \max_{(z,Z,\Sigma)\in\mathcal U_\delta^{\mathrm{DRO}}}
 \mathcal L_T^{\mathrm{DRO}}(g,\Lambda;z,Z,\Sigma),
\]
where
\begin{multline*}
 \mathcal L_T^{\mathrm{DRO}}(g,\Lambda;z,Z,\Sigma)
 =a+2b^\top z+\tr(N_0Z)+\tr(\Gamma_0\Sigma)
 +\sum_{t=1}^{T-1}\frac1t\tr(M_t\Lambda_t\Sigma\Lambda_t^\top)\\
 +\sum_{t=0}^{T-1}\Bigl[g_t^\top M_tg_t
 +2g_t^\top M_t(\Lambda_t-H_t)z
 +\tr\bigl(M_t(\Lambda_t-H_t)Z(\Lambda_t-H_t)^\top\bigr)\Bigr]
\end{multline*}
and
\[
 \mathcal U_\delta^{\mathrm{DRO}}
 =\left\{(z,Z,\Sigma)\in\R^d\times\mathbb S_+^d\times\mathbb S_+^d:
 Z\succeq zz^\top,\quad
 \tr Z+\Bures^2(\Sigma,\hat\Sigma)\le\delta^2\right\}.
\]
The set \(\mathcal U_\delta^{\mathrm{DRO}}\) is convex by the Schur
complement and convexity of the squared Bures distance from
Lemma~\ref{lem:bures-geometry}. It is compact
because it is closed, \(\|z\|^2\le\tr Z\le\delta^2\), and its
covariance projection is compact by Lemma~\ref{lem:bures-geometry}. The loss \(\mathcal L_T^{\mathrm{DRO}}\) is continuous,
jointly convex in \((g,\Lambda)\) since \(Z\succeq zz^\top\), and affine in
\((z,Z,\Sigma)\). Sion's theorem \cite[p.~174]{sion1958} gives
\begin{equation}\label{eq:common-dro-sion}
 \inf_{g,\Lambda}\max_{\mathcal U_\delta^{\mathrm{DRO}}}
 \mathcal L_T^{\mathrm{DRO}}
 =\max_{\mathcal U_\delta^{\mathrm{DRO}}}\inf_{g,\Lambda}
 \mathcal L_T^{\mathrm{DRO}}.
\end{equation}
Completing the square in \(g\) gives
\begin{equation}\label{eq:common-dro-g-response}
 g_t=(H_t-\Lambda_t)z
\end{equation}
and
\[
\begin{aligned}
 \inf_g\mathcal L_T^{\mathrm{DRO}}
 ={}&a+2b^\top z+\tr(N_0Z)+\tr(\Gamma_0\Sigma)
 +\sum_{t=1}^{T-1}\frac1t\tr(M_t\Lambda_t\Sigma\Lambda_t^\top)\\
 &+\sum_{t=0}^{T-1}
 \tr\bigl(M_t(\Lambda_t-H_t)(Z-zz^\top)(\Lambda_t-H_t)^\top\bigr)\\
 ={}&a+2b^\top z+\tr(N_0Z)+\tr(\Gamma_0\Sigma)
 +\mathcal L_T(\Lambda;Z-zz^\top,\Sigma).
\end{aligned}
\]
Minimizing over \(\Lambda\) as in \eqref{eq:fixed-moment-response},
with \(Z-zz^\top\) in place of \(Z\), gives a minimizer
\begin{equation}\label{eq:common-dro-lambda-response}
 \Lambda_t=H_t(Z-zz^\top)
 (Z-zz^\top+\Sigma/t)^\dagger,\qquad 1\le t<T,
\end{equation}
and the value
\[
 \inf_{g,\Lambda}\mathcal L_T^{\mathrm{DRO}}
=a+2b^\top z+\tr(N_0Z)+\tr(\Gamma_0\Sigma)
 +\mathcal F_T(Z-zz^\top,\Sigma)=\mathcal F_T^{\mathrm{DRO}}(z,Z,\Sigma),
\]
proving \eqref{eq:common-dro-minimax}.
As an infimum of continuous affine functions of the moments,
\(\mathcal F_T^{\mathrm{DRO}}\) is concave and upper semicontinuous,
so it attains its maximum on the compact moment set.

For fixed \((g,\Lambda,z,Z)\), the maximization over \(\Sigma\succeq0\)
has objective \(\tr((W+\Gamma_0)\Sigma)\) and constraint
\(\Bures^2(\Sigma,\hat\Sigma)\le\delta^2-\tr Z\), where
\(W=\sum_{t=1}^{T-1}\Lambda_t^\top M_t\Lambda_t/t\succeq0\).
If \(\Gamma_0\succeq0\), then \(W+\Gamma_0\succeq0\), so
Theorem~\ref{thm:bures-linear-max}, including the zero-objective and
zero-radius cases, gives a maximizing
\(\Sigma\succeq\underline\sigma I_d\). Thus imposing
\(\Sigma\succeq\underline\sigma I_d\) leaves both sides of
\eqref{eq:common-dro-sion} unchanged.
Also, the same coercivity and lower-semicontinuity argument as in the proof of Theorem~\ref{thm:common-drro-reduction} gives a minimizer \((g^*,\Lambda^*)\)
on the left-hand side of \eqref{eq:common-dro-sion}.
On the right-hand side, upper semicontinuity and compactness of the
restricted moment set give a maximizing triple
\((z_*,Z_*,\Sigma_*)\) with \(\Sigma_*\succeq\underline\sigma I_d\).
By \eqref{eq:common-dro-sion}, the two optimizers form a saddle point
of the lifted problem. Since \(\Sigma_*\succ0\), the minimizer over
\(g,\Lambda\) with \((z,Z,\Sigma)=(z_*,Z_*,\Sigma_*)\) held fixed
is unique, so the same argument in the proof of
Theorem~\ref{thm:common-drro-reduction} identifies the optimal coefficients
\[
\begin{aligned}
 g_t^*&=(H_t-\Lambda_t^*)z_*,\qquad 0\le t<T,\\
 \Lambda_t^*&=H_t(Z_*-z_*z_*^\top)
 (Z_*-z_*z_*^\top+\Sigma_*/t)^{-1},\qquad 1\le t<T.
\end{aligned}
\]
Substitution of \eqref{eq:common-dro-g-response} and
\eqref{eq:common-dro-lambda-response} at \((z_*,Z_*,\Sigma_*)\) into
\eqref{eq:affine-residual} gives
\eqref{eq:common-dro-controller}.
For \(\delta=0\), the only admissible moments are
\((\hat\mu,\hat\Sigma)\), and \eqref{eq:common-optimal-policy} gives
the nominal controller.
\end{proof}

\subsection{SDP Formulation}

The moment maximization \eqref{eq:common-dro-minimax} admits an SDP given
in the following theorem which is
analogous to \eqref{eq:common-drro-sdp}.
It is a different SDP reformulation and controller
construction from \cite[Theorem~2]{fiechtner2026common}.

\begin{theorem}[Common Stage-Law DRO SDP]\label{thm:common-dro-sdp}
Under the assumptions of Theorem~\ref{thm:common-dro-reduction}, the
affine DRO value equals the optimal value of the following SDP over
\(z\in\R^d\), \(Z,\Sigma,X_t\in\mathbb S^d\), and
\(\mathsf C\in\R^{d\times d}\):
\begin{equation}\label{eq:common-dro-sdp}
\begin{aligned}
 \max_{z,Z,\Sigma,\mathsf C,X_t}\quad&
 a+2b^\top z+\tr(N_0Z)+\tr(\Gamma_0\Sigma)
       +\sum_{t=0}^{T-1}\tr(H_t^\top M_tH_tX_t)\\
 \text{s.t.}\quad&Z\succeq0,\quad\Sigma\succeq0,\quad
                         X_t\succeq0\quad(0\le t<T),\\
 &\tr Z+\tr\Sigma+\tr\hat\Sigma-2\tr\mathsf C\le\delta^2,\\
 &\begin{pmatrix}\Sigma&\mathsf C\\
                  \mathsf C^\top&\hat\Sigma\end{pmatrix}\succeq0,\\
 &\begin{pmatrix}Z-X_0&z\\z^\top&1\end{pmatrix}\succeq0,\\
 &\begin{pmatrix}Z-X_t&Z&z\\
                  Z&Z+\Sigma/t&z\\
                  z^\top&z^\top&1\end{pmatrix}\succeq0,
                         \qquad1\le t<T.
\end{aligned}
\end{equation}
The SDP admits an optimal solution.
If \(\Gamma_0\succeq0\), imposing
\(\Sigma\succeq\underline\sigma I_d\) preserves its value, and any
optimizer then gives an optimal affine controller through
\eqref{eq:common-dro-gains}--\eqref{eq:common-dro-controller}.
\end{theorem}

\begin{proof}
Taking Schur complements of the bottom-right scalar \(1\) in the last
two constraints of \eqref{eq:common-dro-sdp} gives
\(X_0\preceq Z-zz^\top\) and, for \(t\ge1\), the constraints on
\(X_t\) in \eqref{eq:common-drro-sdp} with \(Z\) replaced by
\(Z-zz^\top\).
The same argument as in the proof of Theorem~\ref{thm:common-drro-sdp}
therefore yields \(\mathcal F_T(Z-zz^\top,\Sigma)\) after maximizing
over \(X_t\), so the objective equals
\[
 \mathcal F_T^{\mathrm{DRO}}(z,Z,\Sigma)
 =a+2b^\top z+\tr(N_0Z)+\tr(\Gamma_0\Sigma)
 +\mathcal F_T(Z-zz^\top,\Sigma).
\]
This proves exactness.
\end{proof}

\begin{remark}[SDP Complexity]
The SDP in \cite[Theorem~2]{fiechtner2026common} has
\(2+(T-1)md+(2T-1)\frac{d(d+1)}{2}\) independent scalar variables,
one semidefinite block each of sizes \(d\times d\), \(2d\times2d\),
and \((d+1)\times(d+1)\), \(2(T-1)\) blocks of size
\((m+d)\times(m+d)\), and one scalar inequality.
The SDP \eqref{eq:common-dro-sdp} has
\(d+d^2+(T+2)\frac{d(d+1)}{2}\) independent scalar variables,
\(T+2\) semidefinite blocks of size \(d\times d\), one of size
\(2d\times2d\), one of size \((d+1)\times(d+1)\),
\(T-1\) of size \((2d+1)\times(2d+1)\), and one scalar inequality.
For \(T\ge2\), the same dense interior-point analysis as
\cite[Section~3.4]{fiechtner2026common}, starting from suitably centered,
strictly feasible primal and dual points, gives the arithmetic bounds
\[
\begin{aligned}
 \text{SDP in \cite{fiechtner2026common}:}\quad&
 O\!\left(T^{7/2}d^2(m+d)^{9/2}\log(1/\varepsilon)\right),\\
 \text{SDP in this paper:}\quad&
 O\!\left(T^{7/2}d^{13/2}\log(1/\varepsilon)\right)
\end{aligned}
\]
for reducing the duality gap by a factor \(\varepsilon\in(0,1)\).
The new formulation removes the control dimension \(m\) from the SDP
solve, with the same dependence on \(T\). Policy recovery from the
maximizing moments uses the additional assumption
\(\Gamma_0\succeq0\), which is not required in
\cite[Theorem~2]{fiechtner2026common}.
Both bounds exclude the cost of solving the Riccati recursion
\eqref{eq:common-bellman-coefficients}--\eqref{eq:common-lqr-gains}
and of constructing the SDP coefficient matrices.
\end{remark}

We omit the derivation of a first-order method for DRO and use
\eqref{eq:common-dro-sdp}, since DRO is not the focus of this paper.

\subsection{Suboptimality of Affine Policies}

Sch\"obi et al.~\cite{schoebi2026} establish optimality of linear policies for
partially observed distributionally robust LQG control with stationary,
zero-mean noise laws in Gaussian-centered Wasserstein balls.
In Section~II-D, they leave open whether affine policies remain optimal
when the means are uncertain.
The following counterexample shows that optimality of affine policies fails in general,
even under full state observation.

\begin{counterexample}[Suboptimality of Affine Policies in DRO]\label{thm:dro-example}
Consider \(T=4\), scalar dynamics \(x_{t+1}=x_t+B_tu_t+w_t\) with
\(x_0=0\), \(B_0=B_1=B_2=0\), \(B_3=1\), cost
\(L=\frac14\sum_{t=0}^3u_t^2+x_4^2\), and
\(\hat\mu=0\), \(\hat\Sigma=36/169\), and \(\delta=\sqrt{218}/13\)
in \eqref{eq:ambiguity}.
The DRO problem restricted to affine policies has optimal value \(5\),
attained by
\[
 u_0=u_1=u_2=0,\qquad
 u_3=-(w_0+w_1+w_2).
\]
For every sufficiently small \(\eta>0\), the admissible nonlinear policy
\[
 u_0=u_1=u_2=0,\qquad
 u_3=-(w_0+w_1+w_2)+\eta w_0w_1w_2
\]
has worst-case expected cost strictly less than \(5\).
\end{counterexample}

\begin{proof}
Let \(\mu\) and \(\sigma\) denote the mean
and standard deviation of a feasible common stage law.
Setting \(u_0,u_1,u_2\) to zero while holding the final decision map
fixed leaves all states and observations unchanged and removes their
squared costs. It therefore suffices to consider the final control.
For an affine control \(u_3=c+\sum_{i=0}^2 f_iw_i\), independence gives
\[
\begin{aligned}
 J(\pi;\mu,\sigma^2)
 ={}&\frac14\left(c+\mu\sum_{i=0}^2 f_i\right)^2
 +\left(c+\mu\left(4+\sum_{i=0}^2 f_i\right)\right)^2+\sigma^2\left[1+\sum_{i=0}^2
 \left((f_i+1)^2+\frac14 f_i^2\right)\right].
\end{aligned}
\]
Averaging its expected costs under the two feasible Gaussian laws
\(\mathbb P_\pm=\mathcal N(\pm1,1)\) gives
\[
 \sup_{\mathbb P\in\mathcal P}J(\pi;\mathbb P)
 \ge
 \frac{J(\pi;\mathbb P_+)+J(\pi;\mathbb P_-)}{2}
 =5+\frac54\left[c^2+\left(\sum_{i=0}^2(f_i+1)\right)^2
                         +\sum_{i=0}^2(f_i+1)^2\right]\ge5.
\]
Thus every affine policy has worst-case cost at least \(5\).

Let \(\pi_\eta\) denote the proposed policy, including the affine
policy \(\pi_0\). Since
\(\E(w_0w_1w_2)^2=(\mu^2+\sigma^2)^3<\infty\), it is admissible
under every law in \(\mathcal P\).
Expanding its expected cost gives
\begin{equation}\label{eq:dro-risk}
 J(\pi_\eta;\mu,\sigma^2)
 =\frac{13\mu^2+7\sigma^2}{4}
 +\frac{\eta\mu^2(\mu^2-3\sigma^2)}{2}
 +\frac{5\eta^2(\mu^2+\sigma^2)^3}{4}.
\end{equation}
For every \(\mathbb P\in\mathcal P\),
\(\mu^2+(\sigma-6/13)^2\le218/169\), which gives
\(\mu^2\le14/13+12\sigma/13-\sigma^2\), so
\[
\begin{aligned}
 J(\pi_0;\mu,\sigma^2)
 &=\frac{13}{4}\mu^2+\frac{7}{4}\sigma^2
 \le\frac{13}{4}\left(\frac{14}{13}+\frac{12}{13}\sigma-\sigma^2\right)
       +\frac{7}{4}\sigma^2\\
 &=\frac{7}{2}+3\sigma-\frac{3}{2}\sigma^2
 =5-\frac{3}{2}(\sigma-1)^2\le5.
\end{aligned}
\]
Equality holds exactly at \((\mu,\sigma)=(\pm1,1)\), so \(\pi_0\)
attains the lower bound \(5\) and is optimal within the affine class.

The coefficient of \(\eta\) in \eqref{eq:dro-risk} equals \(-1\) at
both worst-case pairs for \(\pi_0\). By continuity, there is a relatively
open neighborhood \(U\subset\mathcal U_\delta\) of
\((\mu,\sigma^2)=(\pm1,1)\) on which the coefficient is at most \(-1/2\).
The set \(\mathcal U_\delta\setminus U\) is compact and contains no maximizer of the
cost of \(\pi_0\), so there is \(b>0\) such that
\(J(\pi_0;\mu,\sigma^2)\le5-b\) throughout \(\mathcal U_\delta\setminus U\).
By continuity and compactness, choose \(C_1,C_2>0\) bounding the
absolute value of the coefficient of \(\eta\) and the coefficient of
\(\eta^2\), respectively, in \eqref{eq:dro-risk} on \(\mathcal U_\delta\).
For all sufficiently small \(\eta>0\), we have \(C_2\eta\le1/4\) and
\(C_1\eta+C_2\eta^2\le b/2\), so \eqref{eq:dro-risk} gives
\[
\begin{aligned}
 \sup_{\mathbb P\in\mathcal P}J(\pi_\eta;\mathbb P)
 &\le\max\left\{5-\frac{\eta}{2}+C_2\eta^2,\,
                 5-b+C_1\eta+C_2\eta^2\right\} \le\max\left\{5-\frac{\eta}{4},\,5-\frac{b}{2}\right\}<5.
\end{aligned}
\]
\end{proof}

\section{Additional Results Concerning Optimal Liquidation}\label{app:liquidation-checks}

\subsection{Verification of the Assumptions}\label{app:liquidation-well-posedness}

For the \(d\)-asset model \eqref{eq:liquidation-lq}, write
\(\widetilde R:=R-G/2\succ0\). We verify
Assumption~\ref{ass:uniform-control-weight-lower-bound}, which implies
Assumption~\ref{ass:positive-control-weights}. When \(\hat\Sigma\succ0\),
we also verify Assumption~\ref{ass:asymptotic-weight-convergence}.

\paragraph{Assumption~\ref{ass:uniform-control-weight-lower-bound}.}
We solve the Bellman recursion
\eqref{eq:common-bellman-coefficients} using the ansatz
\[
 S_{t,T}=\begin{pmatrix}
 G/2+\alpha_{t,T}&-I_d/2\\-I_d/2&0
 \end{pmatrix},\qquad
 P_{t,T}=\begin{pmatrix}-\beta_{t,T}/2\\0\end{pmatrix},
\]
where \(\alpha_{t,T}\in\mathbb S^d\),
\(\beta_{t,T}\in\R^{d\times d}\),
\(\alpha_{T-1,T}=\lambda\hat\Sigma+\widetilde R\), and
\(\beta_{T-1,T}=0\). The gain formulas \eqref{eq:common-lqr-gains} give
\begin{equation}\label{eq:liquidation-control-weights}
 M_{t,T}=\widetilde R+\alpha_{t+1,T},\qquad
 K_{t,T}=\begin{pmatrix}M_{t,T}^{-1}\alpha_{t+1,T}&0\end{pmatrix},\qquad
 H_{t,T}=-\frac{1}{2}M_{t,T}^{-1}(I_d+\beta_{t+1,T}).
\end{equation}
Substitution into \eqref{eq:common-bellman-coefficients} yields, for
\(0\le t<T-1\),
\begin{equation}\label{eq:liquidation-value-coefficients}
\begin{aligned}
 \alpha_{t,T}&=\lambda\hat\Sigma+\alpha_{t+1,T}
 -\alpha_{t+1,T}M_{t,T}^{-1}\alpha_{t+1,T},\\
 \beta_{t,T}&=\widetilde R M_{t,T}^{-1}(I_d+\beta_{t+1,T}).
\end{aligned}
\end{equation}
For \(\alpha_{t+1,T}\succeq0\), the Schur complement gives
\(\alpha_{t,T}\succeq\lambda\hat\Sigma\). Backward induction therefore
gives \(M_{t,T}\succeq\widetilde R\succ0\), uniformly in \(t,T\).

\paragraph{Assumption~\ref{ass:asymptotic-weight-convergence}.}
Suppose \(\hat\Sigma\succ0\). Simultaneous diagonalization by congruence
gives an invertible matrix \(U\) such that
\(U^\top\widetilde R U=I_d\) and
\(U^\top(\lambda\hat\Sigma)U=\diag(\nu_1,\ldots,\nu_d)\), where
\(\nu_i>0\). By \eqref{eq:liquidation-value-coefficients}, the matrices
\(U^\top\alpha_{t,T}U\) and \(U^\top\beta_{t,T}U^{-\top}\)
remain diagonal. Their respective diagonal entries
\(\alpha_{i,t,T}\) and \(\beta_{i,t,T}\) satisfy
\[
 \alpha_{i,t,T}=\nu_i+\frac{\alpha_{i,t+1,T}}{1+\alpha_{i,t+1,T}},
 \qquad
 \beta_{i,t,T}=\frac{1+\beta_{i,t+1,T}}{1+\alpha_{i,t+1,T}},
\]
with terminal values \(\alpha_{i,T-1,T}=\nu_i+1\) and
\(\beta_{i,T-1,T}=0\).
Set \(\rho:=\max_i(1+\nu_i)^{-1}\in(0,1)\).
The map \(a\mapsto\nu_i+a/(1+a)\) preserves
\([\nu_i,\nu_i+1]\) and has derivative at most \(\rho^2\) there.
Its unique fixed point in \([\nu_i,\nu_i+1]\), denoted by
\(\alpha_{i,\infty}\), satisfies
\(\alpha_{i,\infty}^2=\nu_i(1+\alpha_{i,\infty})\).
Set \(\beta_{i,\infty}:=1/\alpha_{i,\infty}\).
Contraction of the \(\alpha\)-recursion and subtraction of the
fixed-point relation for \(\beta\) give
\[
\begin{aligned}
 |\alpha_{i,t,T}-\alpha_{i,\infty}|
 &\le C\rho^{2(T-1-t)},\\
 |\beta_{i,t,T}-\beta_{i,\infty}|
 &\le\rho|\beta_{i,t+1,T}-\beta_{i,\infty}|
 +C\rho^{2(T-2-t)},
\end{aligned}
\]
where \(C<\infty\) is independent of \(i,t,T\). Iterating the second
inequality gives
\(|\beta_{i,t,T}-\beta_{i,\infty}|\le C'\rho^{T-1-t}\)
for a constant \(C'<\infty\) independent of \(i,t,T\).
By \eqref{eq:liquidation-control-weights},
\[
 W_{t,T}=\frac{1}{4}U\diag\left(
 \frac{(1+\beta_{i,t+1,T})^2}{1+\alpha_{i,t+1,T}}
 \right)_{i=1}^d U^\top.
\]
The coefficient bounds and the fixed-point identities imply
\[
 \left\|W_{t,T}-W_\infty\right\|_{\mathrm{op}}
 \le C_W\rho^{T-2-t},\qquad
 W_\infty=\frac{1}{4}U\diag(\nu_1^{-1},\ldots,\nu_d^{-1})U^\top
 =\frac{1}{4\lambda}\hat\Sigma^{-1},
\]
with \(C_W<\infty\) independent of \(t,T\). This verifies
Assumption~\ref{ass:asymptotic-weight-convergence} for the reduced horizon
\(T-1\).

\subsection{Deterministic Optimality in DRO}\label{app:liquidation-dro}

For the \(d\)-asset model in Section~\ref{sec:liquidation}, minimization
of the worst-case expected cost over all admissible causal policies
\(\pi\in\Pi_{\mathrm c}\) admits a deterministic optimal policy,
which is unique if \(\hat\Sigma\succ0\).
Here uniqueness means that, for the prescribed initial state, any two
optimal causal policies choose the same trade at every disturbance history.
In particular, the affine DRO policy \eqref{eq:affine-dro-controller}
can be chosen with \(\Lambda_t=0\) at every free decision stage.

\begin{proof}
The oracle inventory schedule \(q_t^*(\mu)\) is deterministic by
\eqref{eq:common-optimal-policy} and
\eqref{eq:liquidation-control-weights}.
For deterministic trades, \eqref{eq:liquidation-midprice} gives
\(\E[p_t]=-G\sum_{s=0}^{t-1}u_s+t\mu\).
Substitution into \eqref{eq:liquidation-cost} gives
\[
 J(\pi;\mu,\Sigma)=\E[L]=\sum_{t=0}^{T-1}
 \left(\lambda q_t^\top\hat\Sigma q_t+u_t^\top Ru_t
 +u_t^\top G\sum_{s=0}^{t-1}u_s-t\mu^\top u_t\right).
\]
The expected cost is affine in \(\mu\) and independent of
\(\Sigma\), with
\(\nabla_\mu J(\pi;\mu,\Sigma)
=-\sum_{t=0}^{T-1}tu_t=-\sum_{t=0}^{T-2}q_{t+1}\).
By the envelope theorem,
\(\nabla_\mu J^*(\mu,\hat\Sigma)
=-\sum_{t=0}^{T-2}q_{t+1}^*(\mu)\).
Choose \(\mu_*\) maximizing \(J^*(\mu,\hat\Sigma)\) over
\(\|\mu-\hat\mu\|\le\delta\), and denote its oracle policy by \(\pi_*\).
The first-order optimality of \(\mu_*\) for \(J^*(\cdot,\hat\Sigma)\)
and the envelope identity just derived give
\begin{equation}\label{eq:liquidation-dro-upper-bound}
\begin{aligned}
 J(\pi_*;\mu,\Sigma)-J^*(\mu_*,\hat\Sigma)
 &=J(\pi_*;\mu,\hat\Sigma)-J(\pi_*;\mu_*,\hat\Sigma)
 =-(\mu-\mu_*)^\top\sum_{t=0}^{T-1}t\,u_t^*(\mu_*)\\
 &=-(\mu-\mu_*)^\top\sum_{t=0}^{T-2}q_{t+1}^*(\mu_*)
 =(\mu-\mu_*)^\top\nabla_\mu J^*(\mu_*,\hat\Sigma)\le0
\end{aligned}
\end{equation}
for every admissible moment pair.

\begin{samepage}
Since \((\mu_*,\hat\Sigma)\) is admissible, every causal policy's
worst-case expected cost is at least the law-aware minimum
\(J^*(\mu_*,\hat\Sigma)\). Hence
\begin{equation}\label{eq:liquidation-dro-value}
 J^*(\mu_*,\hat\Sigma)
 \le\inf_{\pi\in\Pi_{\mathrm c}}
 \mathcal C_{\mathrm{wc}}(\pi;\mathcal P)
 \le\mathcal C_{\mathrm{wc}}(\pi_*;\mathcal P)
 =\sup_{(\mu,\Sigma)\in\mathcal U_\delta}
 J(\pi_*;\mu,\Sigma)
 \le J^*(\mu_*,\hat\Sigma),
\end{equation}
where the last inequality follows from
\eqref{eq:liquidation-dro-upper-bound}.
Thus all inequalities are equalities, so \(\pi_*\) is DRO-optimal
with worst-case expected cost \(J^*(\mu_*,\hat\Sigma)\).
\end{samepage}

Suppose \(\hat\Sigma\succ0\), and let \(\pi\) be any DRO-optimal
policy. Recall from \eqref{eq:liquidation-dro-value} that the optimal
worst-case expected cost is \(J^*(\mu_*,\hat\Sigma)\).
Every law \(\mathbb P\) with moments \((\mu_*,\hat\Sigma)\)
is admissible, and
\[
 J^*(\mu_*,\hat\Sigma)
 =\inf_{\pi'\in\Pi_{\mathrm c}}J(\pi';\mathbb P)
 \le J(\pi;\mathbb P)
 \le\sup_{\mathbb Q\in\mathcal P}J(\pi;\mathbb Q)
 =J^*(\mu_*,\hat\Sigma),
\]
where the last equality uses the DRO optimality of \(\pi\).
Hence \(J(\pi;\mathbb P)=J^*(\mu_*,\hat\Sigma)\) for every such law.
The performance-difference lemma in
Section~\ref{sec:regret_representation} expresses this zero excess cost
as a sum of nonnegative expected quadratic terms with matrices
\(M_{t,T}\succ0\). Each term vanishes only if
\(u_t=K_{t,T}x_t+H_{t,T}\mu_*\) almost surely at the corresponding
free stage. Starting from the prescribed initial inventory, these
Bellman actions produce the deterministic oracle trades
\(\mathbb P^{\otimes T}\)-almost surely under every such law.
To extend this almost-sure agreement to every history, fix any free
stage \(0\le t<T-1\) and any history
\((w_0,\ldots,w_{t-1})\in(\mathbb R^d)^t\).
Since \(\hat\Sigma\succ0\), sufficiently small positive masses at
the disturbance values in this history leave a positive definite
residual covariance. The remaining moments can be matched with
finitely many additional values, yielding iid disturbances with mean
\(\mu_*\) and covariance \(\hat\Sigma\) for which the prescribed history
has positive probability. The almost-sure agreement under this
particular choice of disturbances therefore forces equality of the
trades at the prescribed history.
Writing \(\pi_t\) for the stage-\(t\) control map, we have
\[
 \pi_t(w_0,\ldots,w_{t-1})=u_t^*(\mu_*),\qquad
 (w_0,\ldots,w_{t-1})\in(\mathbb R^d)^t,\quad 0\le t<T-1.
\]
The forced terminal trade also agrees, proving uniqueness for the
prescribed initial state.
Since the price block of \(K_{t,T}\) vanishes by
\eqref{eq:liquidation-control-weights} and \(q_t\) is deterministic,
the only history-dependent term in \eqref{eq:affine-dro-controller}
is \(\Lambda_t(\bar w_{0:t-1}-\theta)\).
Constancy of the trade over all disturbance histories therefore forces
\(\Lambda_t=0\) at every free stage \(t\ge1\).
\end{proof}

\end{document}